\documentclass[11pt]{amsart}
\usepackage[T1]{fontenc}
\usepackage[utf8]{inputenc}
\usepackage{amsmath,amssymb,amsthm,mathtools}
\usepackage{booktabs}
\usepackage{enumitem}
\usepackage{tikz}
\usepackage[protrusion=true,expansion=false]{microtype}
\usepackage[colorlinks=true,linkcolor=blue,citecolor=blue,urlcolor=blue]{hyperref}
\hypersetup{pdftitle={Boundary Coverings, Fiber Relations, and a Gap
  Conjecture in Pentagonal Kempe Dynamics},
  pdfauthor={Shinnosuke Ueno}}
\numberwithin{equation}{section}
\theoremstyle{plain}
\newtheorem{theorem}{Theorem}[section]
\newtheorem{lemma}[theorem]{Lemma}
\newtheorem{proposition}[theorem]{Proposition}
\newtheorem{corollary}[theorem]{Corollary}
\newtheorem{conjecture}[theorem]{Conjecture}
\theoremstyle{definition}
\newtheorem{definition}[theorem]{Definition}
\newtheorem{example}[theorem]{Example}
\newtheorem{question}[theorem]{Question}
\newtheorem{computation}[theorem]{Computation}
\theoremstyle{remark}
\newtheorem{remark}[theorem]{Remark}
\title[Pentagonal Kempe Dynamics]{Boundary Coverings, Fiber Relations, and a Gap Conjecture in Pentagonal Kempe Dynamics}
\author{Shinnosuke Ueno}
\email{shinueno14@gmail.com}
\begin{document}
\begin{abstract}
Let $G$ be a pentagonal disk graph: a finite simple graph embedded
in a closed disk whose boundary is the induced cycle
$B=b_0b_1b_2b_3b_4b_0$ (Definition~\ref{def:disk-graphs}). A coloring is \emph{full} if it uses all four colors on $B$, and a
Kempe class is \emph{persistent} if every coloring in it is full. We study the boundary dynamics of a persistent class, the
boundary fibers of arbitrary Kempe classes, and a quantitative form
of the persistence question. Persistent classes do exist: explicit
examples were given by Righi in independent concurrent work, and we
report a direct computational verification of their properties in
the present terminology. The boundary restriction of a persistent
class is a covering of an explicit connected
$8$-regular graph on the $120$ full boundary words; for triangulated
pentagonal disks (induced boundary), Tutte's component-count parity
refines this to a covering of a connected graph on $240$ states, and
the normalized return permutation reverses this parity. We prove
necessary conditions for a smallest persistent example. For
near-triangulations (pentagonal outer face, every other face a
triangle, boundary chords allowed) we prove a fiber relation (FK-C)
for individual Kempe classes, a correspondence between joint
signature types and exit degrees, and qualitative sector purity; a
side identity, which needs no triangulation, implies $48\mid F_2$ for
the number of full colorings of exit degree $2$. These results show that a gap conjecture
---that the full-coloring ratio of a Kempe class is $1$ or at most
$3/4$---is equivalent to a single inequality (GAP), and would follow
from a stronger charging inequality (CHARGE) for non-persistent
classes.  The gap conjecture is false: a counterexample due to
Saahir Vazirani (Princeton University; personal communication), verified computationally
here, is a triangulated pentagonal disk with induced boundary
carrying a non-persistent Kempe class of $1728$ labelled colorings,
$1536$ of them full, a full fraction of $8/9$; consequently GAP,
CHARGE, and the stronger $\mathrm{capAdj}_2$ candidate are also
false as stated for non-persistent classes. Flatness, the assertion
that the fourth power of the normalized return permutation is the
identity for every persistent class, is false: a further example
given by Righi in version~3 of his preprint, verified
computationally here, has
normalized return of cycle type $(8,8)$. Exhaustive
computation, reported as computation and not as proof, finds no
persistent class with at most nine interior vertices, while the
smallest of Righi's examples has $61$; Righi has moreover
communicated a computational lower bound of $16$ interior vertices,
so that, on that communicated bound, a smallest example has
between $16$ and $61$ interior vertices.
\end{abstract}
\maketitle

\section{Introduction}
\label{sec:introduction}

Let $G$ be a pentagonal disk graph in the sense of
Definition~\ref{def:disk-graphs}: embedded in a closed disk with
induced boundary pentagon $B=b_0b_1b_2b_3b_4b_0$.  A proper
four-coloring of $G$ extends to a new cone vertex adjacent to all five
boundary vertices if and only if the boundary omits a color.  We ask
the following stronger, class-by-class question: does every Kempe
class of $G$ contain a coloring whose boundary omits a color?  Adding
the new vertex produces a planar graph, so the Four-Color Theorem
\cite{rsst1997} supplies an extendable coloring, but it does not place
that coloring in a prescribed Kempe class.  A Kempe class all of whose
colorings use all four colors on $B$ is called \emph{persistent}
(Definition~\ref{def:kempe}).  Persistent classes do exist:
explicit triangulated pentagonal disks with persistent classes were
given by Righi \cite{righi2026} in work concurrent with and
independent of this paper, so the answer to the class-by-class
question above is no in general.  This paper studies the boundary
dynamics of such a class, the structure of boundary fibers of
arbitrary classes, and a quantitative form of the question---how
large the proportion of full-boundary colorings in a non-persistent
class can be.  The gap conjecture of Section~\ref{sec:gap}, stated
in version~1 of this paper, is false: after version~1 appeared,
Saahir Vazirani (Princeton University) communicated a counterexample
\cite{vazirani2026}, which we have verified by direct computation
(Remark~\ref{rem:vazirani-counterexample}); this version records
that refutation and its consequences for the inequalities studied
in Section~\ref{sec:gap}.  The
flatness identity $M^{4}=1$ for the normalized return permutation
$M$ defined below does not hold in general: a $99$-vertex example
in version~3 of Righi's preprint \cite{righi2026} has $M$ of cycle
type $(8,8)$, as verified by a direct computation reported here
(Remark~\ref{rem:righi-examples}).  The examples of
\cite{righi2026} and the $99$-vertex example are not ours: we cite
the former for existence and the latter for the failure of
flatness, and the properties of those examples stated in this
paper were checked by the computation reported here, not taken
from \cite{righi2026} or from his communication of further data.

\subsection*{Classical background}

Kempe exchanges themselves go back to Kempe \cite{kempe1879}.
The boundary operations studied here are classical.  Kittell's
\emph{A group of operations on a partially colored map}
\cite{kittell1935} is an early study of Kempe exchanges around a
pentagonal region whose boundary uses all four colors, in the
tradition of Errera's thesis \cite{errera1921}, an early example in
which Kempe exchanges around a pentagon fail to reach an extendable
coloring in the naive way.  We do not claim the eight boundary
operations, or the twenty boundary words in a rotation orbit, as new,
and we do not assert an exact correspondence between
the table in \eqref{eq:operations} and Kittell's list: the table is derived
here from the forced traces (Lemma~\ref{lem:forced-traces}), the
connectedness of the boundary graph $\Gamma$ is proved in
Theorem~\ref{thm:boundary-covering}, and Kittell is cited as the
classical antecedent for the operations themselves.
Tutte's \emph{On the four-color conjecture} \cite{tutte1948} studies
exactly a pentagonal region whose exterior has a color-system
consisting entirely of colorings using all four neighboring colors;
his color-systems are Kempe classes with color names suppressed.  His
component-count parity and his restrictions on pentagonal
$\lambda$-circuits are essential antecedents of
Sections~\ref{sec:coverings} and~\ref{sec:sign-commutation}.  Tilley's
$D$-resolvability \cite{tilley2017} expresses the same obstruction as
a component of a coloring state graph containing no extendable state;
his formulation differs from ours in that it permits simultaneous
exchange of several components, uses unlabeled colorings, and is
phrased for an induced pentagonal neighborhood, so the correspondence
with persistent classes is at the level of the obstruction, not of the
state graphs.  Spencer-Brown's parity pass (Appendix~5 of later
editions of \cite{spencer-brown1969}; not part of the 1969 first
edition), discussed by Kauffman
\cite[Section~5]{kauffman2005}, is a conceptually related cyclic
procedure, but it operates on partial edge-colorings of the dual with
one boundary edge uncolored, whereas our rotation $\varphi$ operates on
full boundary words of vertex colorings (its lift $F$ acts on the
colorings themselves); we do not identify the two
procedures, and nothing below depends on the parity pass or on its
conjectured termination (the polar conjecture), for which a
counterexample has recently been reported in a preprint
\cite{baldridge-kauffman-mccarty2026}.

Known connectivity theorems exclude persistence for certain graph
families.  Mohar \cite{mohar2006} proved that all
four-colorings of a $3$-colorable planar graph are Kempe equivalent;
since a $3$-coloring omits a boundary color, an immediate consequence
(not a statement of Mohar's in this form) is that such a graph has no
persistent class.  Feghali \cite{feghali2023} proved the analogous
single-class theorem for a $4$-critical planar graph, with the same
consequence for persistence, where $4$-critical
means not $3$-colorable but with every proper subgraph $3$-colorable
(in the planar case this agrees, via the Four-Color Theorem, with
the edge-deletion formulation): the single Kempe class contains the
restriction of a four-coloring of the graph obtained by adding a cone
vertex adjacent to all of $B$, and that restriction is non-full.  Fisk's theorem \cite{fisk1977} that
the four-colorings of a planar Eulerian triangulation form a single
Kempe class, and Meyniel's theorem \cite{meyniel1978} that the
five-colorings of a planar graph form a single Kempe class, are
further connectivity results in neighboring settings.  The Kempe
invariant of Mohar and Salas \cite{mohar-salas2009} concerns
$3$-colorable triangulations, a setting disjoint from the persistent
case by Mohar's theorem.  None of these results covers arbitrary
triangulated pentagonal disks.

\subsection*{Results}

We distinguish throughout between proved results, exact computations
(which are evidence, not proofs, and whose code is not formally
verified), one consequence of a cited external theorem of Tutte
(whose translation to the present setting is proved in
Lemma~\ref{lem:tutte-translation}), and conjectures.  The main contents are as follows.

\emph{Boundary coverings (Section~\ref{sec:coverings}, proved;
induced boundary).}
At every coloring of a persistent class there are exactly eight Kempe
exchanges meeting the boundary, with supports determined by the
boundary word (Lemma~\ref{lem:forced-traces}).  Hence boundary
restriction is a covering of an explicit connected $8$-regular graph
$\Gamma$ on the $120$ full boundary words
(Theorem~\ref{thm:boundary-covering}).  A boundary rotation $\varphi$
of period $20$ on words lifts to a permutation $F$ of the class; the
normalized return $M=\pi^{-1}F^{5}$ on a fixed boundary fiber
$Q$ (with $\pi$ the color permutation induced by five rotation
steps) satisfies $|C|=120|Q|$, $F^{20}|_{Q}=M^{4}$, and
$\operatorname{sgn}(F|_{C})=1$
(Theorem~\ref{thm:normalized-return}).  For triangulated disks,
Tutte's component-count parity refines the covering to a connected
graph $\widehat\Gamma$ on $240$ states, and $M$ reverses this parity,
so every $M$-cycle is even (Theorem~\ref{thm:parity-covering}).
A stronger conclusion---every $M$-cycle has even length at least
four, $|C|\ge480$, and $240$ divides $|C|$ in the ordinary sense---is
a consequence of Tutte's $\lambda$-circuit theorem
\cite[Theorems~IV--V]{tutte1948}, cited as an external input and not
reproved here, together with the translation to the present setting
proved in Lemma~\ref{lem:tutte-translation}
(Corollary~\ref{cor:tutte-consequence}).

\emph{Sign factorization and commutation complex
(Section~\ref{sec:sign-commutation}, proved, with one exact
computation).}  For every triangulated disk, boundary chords allowed
and with no persistence assumption, a Penrose-type sign
$\sigma_{G}(c)$ factors through the boundary word:
$\sigma_{G}(c)=(-1)^{n+m-3}s_{m}(c|_{B})$
(Theorem~\ref{thm:sign-factorization}).  Thus this sign is constant
on each boundary fiber and carries no information about monodromy
within a fiber.  Our sign convention is not identified with
Penrose's tensor evaluation, Kauffman's planar evaluation
\cite[Section~6]{kauffman2005}, or the relative sign of Norine and
Thomas \cite{norine-thomas2008}; see
Remark~\ref{rem:sign-conventions}.  Attaching to $\Gamma$ only the
squares coming from two components of one color pair or from disjoint
color pairs gives a two-dimensional complex $K$ in which the
twenty-step rotation loop has infinite order in $H_{1}(K;\mathbb{Z})$
(Theorem~\ref{thm:nonflatness}).  An exact Smith-normal-form
computation gives $H_{1}(K;\mathbb{Z})\cong\mathbb{Z}^{181}$ and
$H_{2}(K;\mathbb{Z})\cong\mathbb{Z}^{30}$, with no torsion
(Computation~\ref{prop:homology-computation}); this is a computation,
not a theoretical derivation.  For every even $\ell\ge4$ there is a
finite abstract covering $D_{\ell}$ of $\Gamma$, extending over $K$,
with color symmetry, the parity rule, normalized return a single
$\ell$-cycle, and $\lambda$-orbit length exactly $5\ell$, hence
satisfying Tutte's numerical $\lambda$-circuit length restrictions
(Theorem~\ref{thm:finite-models}).  Consequently these relations
together do not force $M^{4}=1$ (take $\ell=6$).  The $D_{\ell}$ are
abstract models; we do not claim that any of them is the coloring
space of a plane graph.

\emph{Reduction and minimal examples (Section~\ref{sec:reduction}, proved;
Theorem~\ref{thm:minimal-example};
triangulated, induced boundary).}
Capping a separating triangle, and deleting an interior vertex of
degree three, preserve the existence of a persistent class in the
precise senses stated there.  A smallest persistent example has no
separating triangle, minimum degree at least four,
cone-capped sphere triangulation with no separating triangle (hence
$4$-connected), and is neither
$3$-colorable nor $4$-critical; internal $6$-connectivity is not
forced.

\emph{Boundary fibers (Section~\ref{sec:boundary-fibers}; the results
listed here are proved; both forms of the quantitative
sector-purity strengthening in that section are false).}  For
near-triangulations, boundary chords allowed, the boundary fiber counts
of each individual Kempe class satisfy linear relations (FK-C)
refining the signature decomposition of Dvo\v{r}\'ak and Lidick\'y
\cite{dvorak-lidicky2022} from total counts to individual classes;
the signature decomposition itself is theirs; the contribution
claimed here, subject to the attribution paragraph below, is the
per-class refinement (Theorem~\ref{thm:fkc}).
Consequences include an exact description
of exit degrees, a side-equidistribution identity valid for arbitrary
classes (Theorem~\ref{thm:side-bijection}), the statement that a
certain composition $\sigma_{i}$ is a
fixed-point-free involution, and the absolute bound $Y_{A}\ge8$ in
mixed classes, where $Y_A$ is the $A$-type signature sum of
Section~\ref{sec:boundary-fibers}.  No relative (quantitative) lower
bound for $Y_A$ is proved.

\emph{The gap conjecture and its reduction (Section~\ref{sec:gap};
conjecture refuted).}  Version~1 conjectured
(Conjecture~\ref{conj:gap}) that the proportion of full
colorings in a Kempe class of a near-triangulation is either $1$
(persistent) or at most $3/4$.  This is false, by a counterexample
due to Vazirani \cite{vazirani2026}, verified computationally here
(Remark~\ref{rem:vazirani-counterexample}): a triangulated
pentagonal disk with induced boundary on $69$ vertices carries a
non-persistent class with full fraction $8/9$, and a family of
such examples, checked computationally for the first several
members, has full fractions approaching $1$.  Under FK-C the
conjecture is equivalent to a single inequality (the GAP
inequality), and a charging inequality (CHARGE,
Conjecture~\ref{conj:charge}) would have implied it; both
inequalities, and the stronger $\mathrm{capAdj}_2$ candidate
(Conjecture~\ref{conj:capadj}), are therefore false as stated for
non-persistent classes.  The reduction, the partial results of
Section~\ref{sec:gap}, and the proved results of
Section~\ref{sec:boundary-fibers} are unaffected.  Section~\ref{sec:limitations} records
which related strengthenings remain unproved and which are
computationally false subject to the reported enumerations.

\emph{Computation (Section~\ref{sec:computation}; computational evidence only).}
Exhaustive enumeration (Computation~\ref{comp:n9}) of chord-free
triangulated pentagonal disks
with $1\le n\le9$ interior vertices ($1{,}691{,}049$ isomorphism types at
$n=9$) found no persistent class; hence a smallest persistent
example has $n\ge10$, as a computational conclusion.  Righi has
communicated a stronger computational lower bound,
$n\ge16$ interior vertices (at least $22$ vertices in the
triangulation),
obtained from the separating-triangle reduction of
Section~\ref{sec:reduction} together with an exhaustive census of
$4$-connected triangulations through order $21$; we report it as a
communicated result and have not independently reproduced the
census (Remark~\ref{rem:righi-examples}).
The gap phenomenon held throughout this range, and CHARGE held in
the range $7\le n\le9$ in which its slack was computed.  The code
is not formally verified, and no computational assertion is used as a
step in a proof.

\emph{Existence and failure of flatness (independent concurrent
work of Righi \cite{righi2026}; verified computationally here).}  Righi gave
explicit planar triangulations on $67$, $81$, and $87$ vertices,
each with a vertex $v$ of degree five such that $G-v$ is a
triangulated pentagonal disk with induced boundary carrying a
persistent class; the $87$-vertex example is internally
$6$-connected.  We verified these examples directly from the graph
data of \cite{righi2026} by enumerating the Kempe class from a seed
coloring: in each case the class has exactly $480$ labelled
colorings, all full, so the bound $|C|\ge480$ of
Corollary~\ref{cor:tutte-consequence} is attained; the normalized
return $M$ is a single $4$-cycle, so $M^{4}=1$ in these examples;
the boundary covering is connected with monodromy group of order
$8$, hence non-regular and not one of the abstract models
$D_{\ell}$; and the candidate inequality \eqref{eq:star} fails,
as it must.  In the three examples of \cite{righi2026} flatness
holds, but it fails in general: the $99$-vertex triangulation
of \cite{righi2026} has a persistent class of $1920$ labelled
colorings, all full, with fiber size $16$ and normalized return
$M$ of cycle type $(8,8)$, so $M^{4}\ne1$; its monodromy group has
order $2048$ and its deck group is
$\mathbb{Z}/2\times\mathbb{Z}/2$, with quotient the twisted
$4$-sheeted model $E_{4}$ of Remark~\ref{rem:righi-examples}
(the monodromy, deck-group, and $E_{4}$ data are from Righi's
private communication).
See that remark for the precise statements and their computational
status.  Computation~\ref{comp:n9} gives $n\ge10$ for a smallest
persistent example, and Righi's communicated census bound raises
this to $n\ge16$; with the $61$-interior-vertex example, a smallest
example therefore has between $16$ and $61$ interior vertices on
the communicated bound.

\emph{Attribution and status.}  We record the provenance of the
ingredients in one place.  Kempe exchanges
\cite{kempe1879}, the pentagonal boundary operations
\cite{errera1921,kittell1935}, Tutte's component-count parity and
$\lambda$-circuit restrictions \cite{tutte1948}, the planar sign
phenomenon \cite{penrose1971,kauffman2005,norine-thomas2008}, the
signature decomposition \cite{dvorak-lidicky2022}, the connectivity
theorems of Mohar, Feghali, Fisk, and Meyniel
\cite{mohar2006,feghali2023,fisk1977,meyniel1978}, flip-connectivity
of sphere triangulations \cite{wagner1936} are due to the cited
authors; for the Four-Color Theorem we cite the proof of
Robertson--Sanders--Seymour--Thomas \cite{rsst1997}, without
claiming that the theorem originates there; several
consequences drawn from them here (for instance the exclusion of
persistence in the $3$-colorable and $4$-critical cases, the signed
extension counts of Corollary~\ref{cor:signed-counts}, and
$48\mid F_2$ from the side identity) are elementary deductions, not
new theorems of those authors and not claimed as substantial novelty
here.  What is presented as this paper's contribution is the
formulation and combination: the covering formulation with the
normalized return, the $240$-state parity covering, the commutation
complex and its abstract models, the reduction theory, the per-class
fiber relations, and the formulation and reduction of the gap
conjecture.  The counterexample refuting the gap conjecture is due
to Vazirani \cite{vazirani2026}; only its computational
verification in our terminology is reported here.  The existence of persistent classes, the explicit
examples used here for that purpose, and the $99$-vertex example
showing that flatness fails are due to Righi \cite{righi2026},
concurrent with and independent of this paper; the verification of the examples' properties in our
terminology is a computation reported here.  The lower bound
$n\ge16$ interior vertices for a smallest example is likewise
Righi's communicated
computational result, not a computation reproduced here; only its
separating-triangle reduction is essentially the plug lemma proved
in Section~\ref{sec:reduction}.  We do not claim priority for equivalent formulations that may appear
earlier in the literature in another form.  The status
of every main assertion is as follows.
\begin{center}
\small
\begin{tabular}{@{}p{0.52\textwidth}p{0.40\textwidth}@{}}
\toprule
Assertion & Status \\
\midrule
Boundary operations; Tutte parity and $\lambda$-circuits; sign
phenomenon; signature decomposition & Known; cited above \\
Coverings, normalized return, parity covering, sign factorization,
commutation complex, abstract models $D_\ell$ & Proved here;
formulation as above \\
Reduction theory and minimal-example conditions & Proved here,
using \cite{mohar2006,feghali2023,rsst1997,tutte1948} where stated \\
Persistent existence; failure of flatness $M^{4}=1$ & Examples due
to \cite{righi2026} (independent concurrent work; $99$-vertex
example in version~3); properties verified by computation
reported here \\
FK-C, joint types, exact identities, sector purity (qualitative),
side identity, $\sigma_i$ involution, $Y_A\ge8$ & Proved here;
signature input due to \cite{dvorak-lidicky2022} \\
Gap reduction; collar (total state), ear (abstract boundary state),
and near-exceptional results & Proved here in the stated settings;
the gap conjecture itself is false, by Vazirani's counterexample
\cite{vazirani2026}, verified computationally here \\
$H_1(K),H_2(K)$; no persistent class for $n\le9$; small scans;
unreproduced obstruction computations in
Section~\ref{sec:limitations} & Exact computation / computational
evidence, not proof (explicit constructions proved there are
exceptions, as flagged) \\
Smallest persistent example ($16\le n\le61$ on Righi's
communicated census bound, not independently reproduced here;
$n\ge10$ by Computation~\ref{comp:n9});
$\mathcal{H}$-component,
sealed-fraction, distance, and $P_b=2D$ candidates; FK-C for
general disk graphs &
Open / conjectural; candidates are not all conjectured on the same
footing (see Section~\ref{sec:limitations}).  The gap conjecture,
GAP, CHARGE, $\mathrm{capAdj}_2$, and both forms of quantitative
sector purity are false
(Remark~\ref{rem:vazirani-counterexample}) \\
\bottomrule
\end{tabular}
\end{center}

\emph{Organization.}  Section~\ref{sec:preliminaries} fixes the
three settings distinguished above (induced boundary, triangulated
disk, near-triangulation) and the basic notation; a symbol table is in
Appendix~\ref{app:notation}.  Sections~\ref{sec:coverings}--\ref{sec:reduction}
concern persistent classes: the boundary covering and
normalized return, the sign and commutation complex, and the
reduction theory.  Sections~\ref{sec:boundary-fibers}--\ref{sec:gap}
concern arbitrary classes of near-triangulations: the fiber relations
and their consequences, then the gap conjecture, its reduction, and its refutation;
Section~\ref{sec:gap} depends on Section~\ref{sec:boundary-fibers},
while Sections~\ref{sec:coverings}--\ref{sec:reduction} can be read
independently of both.  Section~\ref{sec:computation} reports the
exhaustive computation and Section~\ref{sec:limitations} collects
what remains open after the refutation of the gap conjecture;
Appendices~\ref{app:computation} and~\ref{app:homology} give the
computational details.  The paper is not wholly self-contained: it
uses as cited external inputs Tutte's $\lambda$-circuit theorem
(Theorem~\ref{thm:tutte-circuit}, used in
Corollary~\ref{cor:tutte-consequence} and in the minimal-example
theorem), the Four-Color Theorem and the connectivity theorems of
Mohar and Feghali where stated, the signature decomposition of
Dvo\v{r}\'ak--Lidick\'y underlying FK-C, and Wagner's
flip-connectivity in the completeness argument for the computation;
the homology groups are an exact computation
(Computation~\ref{prop:homology-computation}), not a proved theorem.

\section{Preliminaries}
\label{sec:preliminaries}

We use several notions of disk graph, and the distinctions matter:
results about persistent classes assume an induced boundary, while
the sign formula and the fiber relations of Section~\ref{sec:boundary-fibers} allow boundary
chords.  Throughout, graphs are finite and simple, $n$ denotes the
number of interior vertices when a boundary is fixed, and boundary
vertices are numbered counterclockwise with subscripts read modulo
the boundary length.  A \emph{boundary chord} is an edge joining two
nonconsecutive boundary vertices; the boundary is \emph{induced} if
there is no boundary chord.

\begin{definition}
\label{def:disk-graphs}
A \emph{pentagonal disk graph} is a finite simple graph embedded in a
closed disk whose boundary vertices are $b_0,\dots,b_4$ in
counterclockwise order, whose boundary is the induced cycle
$B=b_0b_1b_2b_3b_4b_0$, and whose other vertices lie in the interior.
No triangulation is assumed.  A \emph{triangulated pentagonal disk}
is a pentagonal disk graph in which every face inside the disk is a
triangle bounded by a $3$-cycle; its boundary is induced by
definition, and necessarily $n\ge1$ (with $n=0$ a triangulation of
the pentagon would require a boundary chord).
Separately, a \emph{triangulated disk of boundary length $m\ge3$}
is a finite simple graph embedded in a closed disk with boundary
cycle $b_0b_1\cdots b_{m-1}b_0$, all other vertices interior, and
every face inside the disk a triangle; in this second notion
boundary chords are allowed, so for $m=5$ it is strictly more
general than a triangulated pentagonal disk.  The sign results of
Section~\ref{sec:sign-commutation} use the second notion with
general $m\ge3$; the covering results of
Section~\ref{sec:coverings} use the first.  For boundary length five
we call the second notion a \emph{near-triangulation} (pentagonal
outer face on the sphere, every other face a triangle, boundary
chords allowed); this is the setting of the fiber relations of
Section~\ref{sec:boundary-fibers} and of the gap conjecture of Section~\ref{sec:gap}, and it must not be
confused with a triangulated pentagonal disk in the first sense,
whose boundary is induced.  The case $n=0$ does occur for
near-triangulations: the fan with chords $b_0b_2,b_0b_3$ is the
running example.  Finally, a \emph{disk graph with pentagonal
boundary cycle} is a finite simple graph embedded in a closed disk
whose boundary contains the cycle $b_0b_1b_2b_3b_4b_0$, with all
other vertices interior and boundary chords allowed, but with no
triangulation assumed; this is the setting of the side equality in
Section~\ref{subsec:side-equality}.  In each case the embedding is part of the data, and
``interior face'' means a face of the embedding inside the disk.
\end{definition}

The color set is $A=\{0,1,2,3\}$, identified with
$\mathbb{F}_{2}^{2}$ when addition is needed, so that $0$ is the
identity, $x+x=0$ for all $x$, and $1+2=3$ (hence $1+3=2$ and
$2+3=1$).  The three nonzero elements are the Tait labels of
Section~\ref{sec:sign-commutation}.

\begin{definition}
\label{def:kempe}
A \emph{coloring} of a finite graph $G$ is a proper map
$c\colon V(G)\to A$.  For distinct colors $x,y$, a \emph{Kempe
exchange} is specified by the pair $\{x,y\}$ and one connected
component $U$ of the induced subgraph $G_c[x,y]$ on the vertices
colored $x$ or $y$ (isolated vertices included); it interchanges $x$
and $y$ on $U$ and leaves all other colors unchanged.  The result
is again proper: no edge joins $U$ to a vertex outside $U$ colored
$x$ or $y$, by maximality of the component.  The pair and component
are recovered from the two colorings (the colors before and after at
any changed vertex determine $\{x,y\}$, and the changed set is $U$),
so no two exchanges give the same ordered pair of colorings.  The
\emph{Kempe graph} has the proper colorings as vertices and single
exchanges as edges; it is a finite simple graph, and its connected
components are the \emph{Kempe classes}.  A Kempe class is nonempty
by definition; a graph with no proper coloring has no Kempe class,
and statements quantified over classes are then vacuous.  Relative
to a distinguished boundary cycle $B$ (not assumed induced unless
stated), a coloring is \emph{full} if its boundary word $c|_B$ uses
all four colors, and \emph{non-full} otherwise.  A Kempe class $C$
is \emph{persistent} (relative to $B$) if every coloring in $C$ is
full.  A full coloring is \emph{trapped}, or \emph{sealed}, if every
single exchange from it remains full; the two words are synonyms
throughout.  Every member of a persistent class is trapped.
\end{definition}

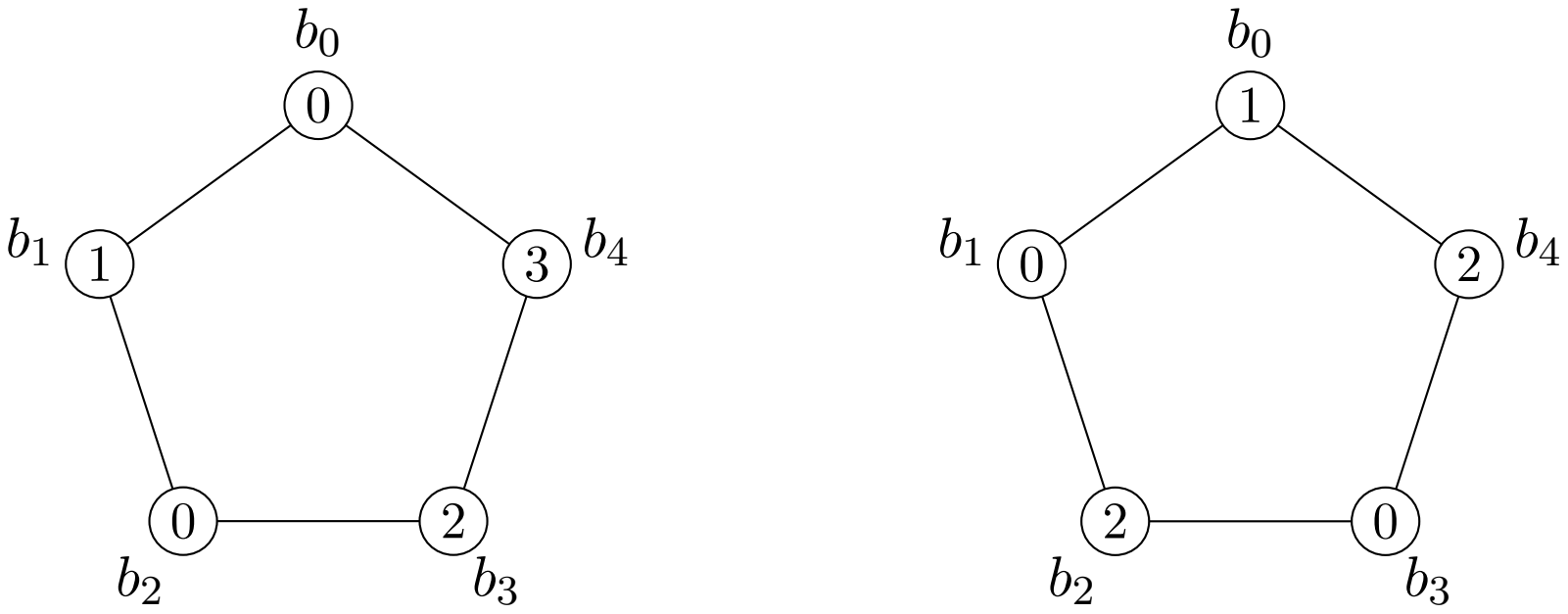
\begin{figure}[htbp]
\centering
\begin{tikzpicture}[scale=1.15,
    vertex/.style={circle,draw,fill=white,inner sep=1.5pt,
      minimum size=13pt,font=\small}]
  \foreach \i/\c in {0/0,1/1,2/0,3/2,4/3} {
    \coordinate (b\i) at ({90+72*\i}:1.35);
    \node at ({90+72*\i}:1.78) {$b_{\i}$};
  }
  \draw (b0)--(b1)--(b2)--(b3)--(b4)--cycle;
  \foreach \i/\c in {0/0,1/1,2/0,3/2,4/3}
    \node[vertex] at (b\i) {$\c$};
  \node at (0,-2.15) {(a) full word $(0,1,0,2,3)$};
  \node at (0,-2.55) {type $0$, apex $b_1$};
\end{tikzpicture}
\hspace{1.2cm}
\begin{tikzpicture}[scale=1.15,
    vertex/.style={circle,draw,fill=white,inner sep=1.5pt,
      minimum size=13pt,font=\small}]
  \foreach \i/\c in {0/1,1/0,2/2,3/0,4/2} {
    \coordinate (b\i) at ({90+72*\i}:1.35);
    \node at ({90+72*\i}:1.78) {$b_{\i}$};
  }
  \draw (b0)--(b1)--(b2)--(b3)--(b4)--cycle;
  \foreach \i/\c in {0/1,1/0,2/2,3/0,4/2}
    \node[vertex] at (b\i) {$\c$};
  \node at (0,-2.15) {(b) non-full word $(1,0,2,0,2)$};
  \node at (0,-2.55) {singleton position $0$};
\end{tikzpicture}
\caption{Boundary words on $B=b_0b_1b_2b_3b_4b_0$; the number inside
each vertex is its color.  (a) A full word uses all four colors, with
counts $2,1,1,1$; here the repeated color $0$ is in positions
$\{0,2\}$, so the word has type $0$ and apex $b_1$.
(b) A proper non-full word uses exactly three colors, with counts
$2,2,1$; here color $1$ occurs once, at the singleton position $0$,
and color $3$ is omitted.}
\label{fig:boundary-words}
\end{figure}

Write $X$ for the set of full proper boundary words
$w=(w_{0},w_{1},w_{2},w_{3},w_{4})$ on the pentagon: adjacent
entries distinct and all four colors used.  Each $w\in X$
has a unique repeated pair $\{b_{i},b_{i+2}\}$ (a color class in a
proper word on a $5$-cycle has at most two positions, so the color
counts are $2,1,1,1$); its \emph{type} is
$i$, and reading cyclically from this index,
\begin{equation}
\label{eq:word-form}
(w_{i},w_{i+1},w_{i+2},w_{i+3},w_{i+4})=(r,a,r,b,d),
\end{equation}
where $r,a,b,d$ are the four distinct colors.  There are five types
and $4!$ words of each type, so $|X|=120$.  The vertex $b_{i+1}$ is
the \emph{apex of the word} $w$, and we also say $w$ has apex
$i+1$; thus a word of type $i$ has apex $i+1$, and a word of apex
$j$ has type $j-1$ and repeated positions $\{j-1,j+1\}$.  This
type/apex shift is used consistently from Section~\ref{sec:reduction} onward, where
sealed colorings are counted by apex.  The apex of a word is not the
exterior vertex adjacent to all of $B$ considered in the
introduction, which we call the cone vertex when it appears.  A
proper non-full boundary word uses exactly three colors, with counts
$2,2,1$; the position of the color used once is its \emph{singleton
position} $j$.  There are $24$ proper non-full words with each
singleton position, $120$ in all.  The group $S_4$ below acts
transitively on the full words of a given type and on the non-full
words with a given singleton position (Figure~\ref{fig:boundary-words}).

The group $S_{4}$ acts by global color permutations.  Each
transposition $(x\,y)$ can be performed by switching successively all
components of the $\{x,y\}$-subgraph, and the component partition is
unchanged by these switches; hence the action preserves each Kempe
class.  On full colorings and on $X$ the action is free: a permutation
fixing a word that uses all four colors is the identity.  (Freeness
is asserted only on these vertex sets; see
Remark~\ref{rem:free-action} for the failure of freeness on cells.)

For a Kempe class $C$ relative to a boundary cycle $B$, let
$H_{B}(C)$ be the graph with vertex set $C$ and with only those
Kempe edges whose exchanged component meets $B$.  Interior edges
are deleted, not contracted; $H_{B}(C)$ may be disconnected even
though $C$ is a single Kempe class.  This $H_B(C)$ is not the
subgraph $\mathcal{H}$ induced by the full colorings in Sections~\ref{sec:gap}
and~\ref{sec:limitations}, nor the dual graph $H$ of Section~\ref{sec:boundary-fibers}.

\begin{definition}
\label{def:covering}
A map of finite graphs, given on vertices and on edges preserving
incidence, is a \emph{covering} if it induces a bijection between
the incident edge-ends at each vertex and those at its image; loops
contribute two edge-ends.  The covering graph is allowed to be
disconnected.  All coverings in this paper are between finite
graphs.
\end{definition}

\begin{proposition}
\label{prop:fiber-constancy}
Let $p\colon \widetilde\Gamma\to\Gamma$ be a covering of finite
graphs with $\Gamma$ connected and $\widetilde\Gamma$ nonempty.  Then every
connected component of $\widetilde\Gamma$ maps onto $\Gamma$, and all
fibers $p^{-1}(v)$, $v\in V(\Gamma)$, have the same cardinality.
Consequently each component has order divisible by $|V(\Gamma)|$,
and $|\widetilde\Gamma|=|V(\Gamma)|\cdot|p^{-1}(v)|$ for any $v$.
\end{proposition}

\begin{proof}
Unique path lifting holds by the local bijection, applied step by
step.  Fix a component $\widetilde\Gamma_{0}$ and a vertex
$\widetilde v_{0}$ in it; lifting paths from $p(\widetilde v_{0})$
shows every vertex of the connected graph $\Gamma$ is in the image of
$\widetilde\Gamma_{0}$: join $p(\widetilde v_{0})$ to any vertex by a
path and lift it.  For a path
$\gamma$ in $\Gamma$ from $v$ to $v'$, lifting defines a map
$p^{-1}(v)\cap\widetilde\Gamma_{0}\to
p^{-1}(v')\cap\widetilde\Gamma_{0}$, and lifting the reversed path
gives its inverse; so within each component all fibers have equal
size.  Summing over components, all fibers of $p$ have the same
cardinality.  The counting conclusions follow.
\end{proof}

Divisibility statements such as $240\mid |C|$ always mean ordinary
divisibility, not exact divisibility.

\section{Boundary coverings and normalized return}
\label{sec:coverings}

Throughout this section $G$ is a pentagonal disk graph (induced
boundary, no triangulation assumed) and $C$ is a persistent class of
$G$, except where the contrary is stated.  The statements below
repeat these hypotheses so that they can be read independently of
the section context.  We express the eight boundary operations---the
classical operations of Kittell \cite{kittell1935}, in the form forced
by Lemma~\ref{lem:forced-traces} below, with no claim of a
term-by-term correspondence with Kittell's list---as the following
table on a
word of the form \eqref{eq:word-form}; positions are offsets from the
type $i$.  An operation swaps the indicated colors at precisely the
indicated positions.
\begin{equation}
\label{eq:operations}
\begin{array}{cc}
\toprule
\text{color pair} & \text{nonempty boundary supports}\\
\midrule
\{r,a\} & \{0,1,2\}\\
\{a,b\} & \{1,3\}\\
\{a,d\} & \{1,4\}\\
\{b,d\} & \{3,4\}\\
\{r,b\} & \{0\},\ \{2,3\}\\
\{r,d\} & \{2\},\ \{0,4\}\\
\bottomrule
\end{array}
\end{equation}
Let $\Gamma$ be the graph on $X$ whose edges join each word to the
words obtained by the operations in \eqref{eq:operations} (a priori
this could identify neighbors or create loops);
Theorem~\ref{thm:boundary-covering} verifies that these are eight
distinct neighbors, none equal to the word itself, and that the
operations are reversible, so $\Gamma$ is simple and $8$-regular.

We use the elementary separation property of a disk: two
vertex-disjoint embedded paths cannot join pairs of distinct boundary
vertices that alternate in cyclic order.  Indeed, the paths may be
taken simple; when their color sets are disjoint they are
automatically vertex-disjoint.  A simple path joining two boundary
vertices, possibly passing through further boundary vertices, still
separates the disk in the following sense: pushing its interior
boundary contacts slightly into the disk gives a crosscut with the
same endpoints, disjoint from any vertex-disjoint path whose
endpoints are not among its vertices; by the Jordan curve theorem
the endpoints of such a second path cannot lie on opposite sides of
the crosscut.  In each application below the endpoints of the second
path have colors outside the color pair of the first, hence are not
vertices of the first path, and alternation puts them on opposite
sides, a contradiction.

\begin{lemma}
\label{lem:forced-traces}
Let $G$ be a disk graph with pentagonal boundary cycle $B$ (chords
allowed, no triangulation assumed) and let $c$ be a trapped coloring
of $G$.  Relabel the boundary indices so the word has type zero.  At
$c$, with word $(r,a,r,b,d)$, the nonempty traces on $B$ of
bichromatic components are exactly those in \eqref{eq:operations}.
In particular the conclusion holds for every member of a persistent
class of a pentagonal disk graph.
\end{lemma}

\begin{proof}
For any two of the singleton colors $a,b,d$, their boundary vertices
must lie in the same bichromatic component: otherwise switching the
component containing one of them removes that singleton color from
the boundary, contradicting trappedness.  This gives the three
singleton-pair rows $\{a,b\}$, $\{a,d\}$, $\{b,d\}$.  Boundary edges
join $b_{0},b_{1},b_{2}$ in the $\{r,a\}$-subgraph, and no other
boundary vertex has color $r$ or $a$, giving the first row.

Boundary edges also join $b_{2},b_{3}$ in the $\{r,b\}$-subgraph.
If $b_{0}$ belonged to that component, a simple $\{r,b\}$-path from
$b_{0}$ to $b_{2}$ would be vertex-disjoint from an $\{a,d\}$-path
from $b_{1}$ to $b_{4}$ (the color sets are disjoint), with
alternating endpoints $b_{0},b_{1},b_{2},b_{4}$ in cyclic order,
contradicting separation.  Hence the $\{r,b\}$-traces are $\{0\}$ and
$\{2,3\}$.  Similarly, $b_{0},b_{4}$ are joined by a boundary edge in
the $\{r,d\}$-subgraph; if $b_{2}$ lay in the same component, an
$\{r,d\}$-path from $b_{2}$ to $b_{4}$ would be vertex-disjoint from
an $\{a,b\}$-path from $b_{1}$ to $b_{3}$, with alternating endpoints
$b_{1},b_{2},b_{3},b_{4}$, again contradicting separation.  Hence the
$\{r,d\}$-traces are $\{2\}$ and $\{0,4\}$.  These are all six color
pairs, and every boundary occurrence of each pair has been accounted
for.  (This forced-component argument is in the spirit of Tutte's
Theorem~III \cite{tutte1948}.)
\end{proof}

\begin{theorem}[Boundary covering]
\label{thm:boundary-covering}
Let $G$ be a pentagonal disk graph (induced boundary) and $C$ a
persistent class of $G$.  At every coloring in $C$,
\eqref{eq:operations} is
exactly the list of the nonempty boundary traces of bichromatic
components.  The graph $\Gamma$ is connected, simple, and
$8$-regular, with $120$ vertices and $480$ edges.  Boundary
restriction is a covering
\[
\mathrm{ev}_{B}\colon H_{B}(C)\longrightarrow\Gamma.
\]
Every connected component of $H_{B}(C)$ has order divisible by $120$.
\end{theorem}

\begin{proof}
Lemma~\ref{lem:forced-traces} gives the local classification, since
every member of $C$ is trapped.  The eight resulting words from a
word $(r,a,r,b,d)$ of type zero, in the order of the rows of
\eqref{eq:operations}, are
\[
\begin{aligned}
&(a,r,a,b,d),\quad (r,b,r,a,d),\quad (r,d,r,b,a),\quad (r,a,r,d,b),\\
&(b,a,r,b,d),\quad (r,a,b,r,d),\quad (r,a,d,b,d),\quad (d,a,r,b,r).
\end{aligned}
\]
They are distinct, full, and proper; the same holds at every type by
cyclic relabeling.  The first four operations preserve type and act
on the word as the global transpositions $(r\,a)$, $(a\,b)$,
$(a\,d)$, $(b\,d)$ respectively, so each is its own inverse.  The
single-position operations on $\{2\}$ and $\{0\}$ are inverses of
each other: the operation on $\{2\}$ moves type $i$ to type $i+2$,
where the same vertex carries the singleton offset $\{0\}$ for the
same color pair, and swapping back restores the word; likewise for
$\{0\}$.  The two-position operations on $\{0,4\}$ and $\{2,3\}$ are
likewise mutual inverses, with the same type changes $i\mapsto i+2$
and $i\mapsto i-2$ and the same two positions on reversal.  This
verifies reversibility directly on all abstract words, so $\Gamma$
is a simple $8$-regular graph with $120\cdot8/2=480$ edges.

At fixed type the first four operations act as the transpositions
$(r\,a)$, $(a\,b)$, $(a\,d)$, $(b\,d)$ on boundary words.  Their
transposition graph on the four colors is connected, so they
generate $S_{4}$ (adjacent swaps on a connected graph generate all
transpositions by conjugation along paths).  Hence the $24$ words of
a fixed type lie in one connected subgraph, and the operation on
support $\{2\}$, advancing type by two, connects all five types.
Thus $\Gamma$ is connected.

At each coloring of $C$, the eight components in
\eqref{eq:operations} give exactly one lift of each of the eight
incident edges of $\Gamma$, and every boundary-meeting exchange is
one of them: the eight resulting boundary words listed above are
distinct, so the eight exchanges give eight distinct colorings with
distinct images in $\Gamma$, and there are no others.  Hence $\mathrm{ev}_{B}$
is a covering,
and the final assertion follows from
Proposition~\ref{prop:fiber-constancy}.
\end{proof}

For a word of type $i$ in the form \eqref{eq:word-form}, define
$\varphi\colon X\to X$ by replacing $w_{i+2}=r$ with $d$, leaving all
other positions unchanged; this is the operation $\{r,d\}$ on support
$\{2\}$.  Its lift to a persistent class $C$ is the exchange $F$ on
the $\{r,d\}$-component at $b_{i+2}$, which has trace $\{b_{i+2}\}$
by Lemma~\ref{lem:forced-traces}.  In the apex notation of
Section~\ref{sec:reduction} (apex $j=i+1$) this is the move $F$ of Section~\ref{subsec:side-equality}
restricted to sealed colorings, and its inverse $R$ below is the
move $R$ there.  The map $F$ is not asserted to be well behaved on
arbitrary full colorings of a non-persistent class; see
Theorem~\ref{thm:side-bijection} for its domain there.

\begin{theorem}[Normalized return]
\label{thm:normalized-return}
Let $G$ be a pentagonal disk graph (induced boundary) and $C$ a
persistent class of $G$.  The map $F$ is an $S_{4}$-equivariant
permutation of $C$.  Every
$\varphi$-orbit has length $20$.  Fix $w_{0}=(r,a,r,b,d)$ of type
zero, put $\pi=(r\,d\,a\,b)$, and set
\[
Q=\{c\in C: c|_{B}=w_{0}\},\qquad M=\pi^{-1}F^{5}|_{Q}.
\]
Then $M$ is a permutation of $Q$, $|C|=120|Q|$, and $C/S_{4}$ is
identified with $Q\times\{0,1,2,3,4\}$, where $F$ advances the second
coordinate and sends $(q,4)$ to $(Mq,0)$.  Moreover
$F^{20}|_{Q}=M^{4}$.  An $M$-cycle of length $\ell$ contributes
$6\gcd(4,\ell)$ cycles of $F$, each of length $5\operatorname{lcm}
(4,\ell)$.  In particular all $F$-orbit lengths are divisible by
$20$ and $\operatorname{sgn}(F|_{C})=1$.
\end{theorem}

\begin{proof}
Define $R$, at type $i$, to exchange $r$ and $b$ on the component at
$b_{i}$; its support is $\{i\}$.  After applying $F$, the rule for
$R$ at the new type selects the same color pair and the same
component as $F$ did, since a swap does not change its bichromatic
subgraph.  Thus $RF=1$, and the reverse argument gives $FR=1$, so
$F$ is a permutation of $C$ with inverse $R$.  Both are defined by
color equalities and boundary positions, hence $S_{4}$-equivariant.

The boundary iteration is
\begin{align*}
(r,a,r,b,d)&\mapsto(r,a,d,b,d)\mapsto(r,a,d,b,a)\\
&\mapsto(r,b,d,b,a)\mapsto(r,b,d,r,a)\mapsto(d,b,d,r,a)=\pi w_{0}.
\end{align*}
Type advances by two at each step, so any period is divisible by
five.  Equivariance gives $\varphi^{5k}(w_{0})=\pi^{k}w_{0}$, and
freeness of the color action on $X$ implies the least period is $20$;
the same holds at every word by equivariance and connectedness of
the type cycle.

By Theorem~\ref{thm:boundary-covering}, boundary restriction is a
covering of the connected graph $\Gamma$; by
Proposition~\ref{prop:fiber-constancy}, path lifting and its reversal
give bijections between fibers within each component of $H_{B}(C)$,
and summing over components shows every fiber has the same
cardinality $|Q|$.  Here $Q$ is nonempty because $C$ is nonempty and
the covering is surjective on each component.  Hence
$|C|=120|Q|$.  The boundary computation and equivariance show
$F^{5}$ maps $Q$ to the fiber over $\pi w_{0}=\pi\cdot w_{0}$, so
$M=\pi^{-1}F^{5}$ is a permutation of $Q$.

Every coloring has a unique expression
\begin{equation}
\label{eq:coordinates}
gF^{k}q,\qquad g\in S_{4},\ q\in Q,\ 0\le k<5.
\end{equation}
Indeed, $F^{k}q$ has type $2k$, so the type of the coloring
determines $k$; its boundary word is $g\varphi^{k}w_{0}$, and since
$S_{4}$ acts freely on the $24$ words of the given type, hence
transitively, $g$ is determined by the boundary word; then
invertibility of $F$
determines $q=F^{-k}g^{-1}c$, which lies in $Q$ since its boundary
word is $\varphi^{-k}\varphi^{k}w_{0}=w_{0}$.  In these coordinates
$F$ advances $k$ until the last step, where
$(g,q,4)\mapsto(g\pi,Mq,0)$; forgetting $g$ gives the stated
description of $C/S_{4}$, and $F^{5j}q=\pi^{j}M^{j}q$, hence
$F^{20}q=M^{4}q$.

On $S_{4}$ times an $M$-cycle of length $\ell$, the map $F^{5}$ is
$(g,q)\mapsto(g\pi,Mq)$.  Its period is $\operatorname{lcm}(4,\ell)$
and it has $24\ell/\operatorname{lcm}(4,\ell)=6\gcd(4,\ell)$ cycles;
each extends through the five types to one $F$-cycle of five times
this length.  These lengths are even, so each $F$-cycle is an odd
permutation, and their multiplicities $6\gcd(4,\ell)$ are even, so
the total sign is $\operatorname{sgn}(F|_{C})=1$.
\end{proof}

The coordinates \eqref{eq:coordinates} describe the color action
together with the rotation; they do not describe all Kempe edges of
$C$.  The permutation $M$ depends on the chosen base word $w_0$ (and
hence on $\pi$); changing $w_0$ within its type conjugates $M$ by a
color permutation, and the cycle type of $M$, which is what is used
below, is independent of the choice.

The induced-boundary hypothesis is in fact forced by persistence,
which is why it is natural to build it into
Definition~\ref{def:disk-graphs}.

\begin{proposition}[Induced boundary]
\label{prop:induced-boundary}
Let a finite simple graph be embedded in a closed disk with
boundary vertices $b_0,\dots,b_4$ in counterclockwise order, with
the cycle edges $b_ib_{i+1}$ present and all other vertices
interior; boundary chords are allowed and no triangulation is
assumed.  If it has a persistent Kempe class relative to
$B=b_0b_1b_2b_3b_4b_0$, then $B$ is induced, i.e.\ there is no
boundary chord.
\end{proposition}

\begin{proof}
Every member of a persistent class is trapped, and the proof of
Lemma~\ref{lem:forced-traces} uses only the boundary edges and disk
separation, and remains valid in the presence of chords.  Hence the construction of $F$ and its inverse property
remain valid at every member of the persistent class, and the
iterates of $F$ visit all five types, since each step adds two to
the type modulo five.  Every chord of a five-cycle joins $b_{i}$ to
$b_{i+2}$ for some $i$; a coloring of type $i$ in the class would
give its endpoints the same color, contradicting properness.  Hence
there is no chord.
\end{proof}

For a coloring $c$ of a graph $G$ define Tutte's component count
\[
J_G(c)=\sum_{\{x,y\}\subseteq A} k(G_{c}[x,y]),
\]
where $k$ denotes the number of connected components; we write
$J(c)$ when $G$ is fixed.  Let $\widehat\Gamma$ be the graph with
vertices $(w,\eta)\in X\times\mathbb{F}_{2}$ in which each edge
$ww'$ of $\Gamma$ gives the two edges $(w,\eta)(w',\eta)$,
$\eta\in\mathbb{F}_2$, if the edge preserves type, and the two edges
$(w,\eta)(w',\eta+1)$ if it changes type.  Thus $\widehat\Gamma$ is
$8$-regular on $240$ vertices, and $\eta$ is the parity coordinate.

\begin{lemma}[Tutte's parity theorem, spherical form]
\label{lem:tutte-parity}
Let $T$ be a simplicial triangulation of the sphere (every face a
triangle with three distinct vertices), let $c$ be a proper
four-coloring (color classes may be empty),
and let $A_{x}=c^{-1}(x)$.  Then
\begin{equation}
\label{eq:tutte-parity}
J_{T}(c)\equiv |V(T)|+1+\sum_{v\in A_{x}}\deg_{T}(v)\pmod 2 .
\end{equation}
In particular two colorings having one color class in common have
the same component-count parity, and every Kempe exchange preserves
this parity.
\end{lemma}

\begin{proof}
For complementary pairs $\{x,y\}$, $\{z,t\}$, put $n_{x}=|A_{x}|$,
let $e_{xy}$ count edges with endpoint colors $x,y$, and let
$k_{xy}$ count components of $T_{c}[x,y]$.  The complement in the
sphere of a regular neighborhood of $T_{c}[x,y]$ deformation retracts
onto $T_{c}[z,t]$: on each triangle, normalize the barycentric
coordinates on its $z,t$ vertices and retract linearly to the
corresponding face; the denominator in this normalization is positive
outside $T_{c}[x,y]$.  These maps agree on common edges, since the
formula depends only on the barycentric coordinates of the $z,t$
vertices, so they assemble into a deformation retraction.  In
particular, components of the complement correspond bijectively to
components of $T_{c}[z,t]$, isolated vertices of $T_{c}[x,y]$
counting as components.  The Euler formula for the planar graph
$T_{c}[x,y]$ therefore gives
\[
k_{zt}=e_{xy}-(n_{x}+n_{y})+k_{xy}+1.
\]
Summing the rearranged identities over $y\ne x$ gives
\[
\sum_{y\ne x}k_{xy}-\sum_{\{y,z\}\subseteq A\setminus\{x\}}k_{yz}
=2n_{x}+|V(T)|-\sum_{v\in A_{x}}\deg_{T}(v)-3.
\]
Reduction modulo two proves \eqref{eq:tutte-parity}.  The
computation is valid also when some color class is empty, the
corresponding sums being empty; the conclusion that an exchange
preserves $J\bmod 2$ uses the two color classes unchanged by the
exchange and needs no nonemptiness assumption.  This is the argument
of Tutte \cite[Section~2, Theorems~I--II]{tutte1948} in vertex
notation.
\end{proof}

\begin{theorem}[Parity covering from Tutte's theorem]
\label{thm:parity-covering}
For a persistent class $C$ of a triangulated pentagonal disk (induced
boundary), an exchange within $C$ changes $J$ modulo two precisely
when it changes boundary type.  Interior exchanges preserve $J$
modulo two.  The graph $\widehat\Gamma$ is connected, and
\[
c\longmapsto (c|_{B},\,J(c)\bmod 2)
\]
is a covering from $H_{B}(C)$ to $\widehat\Gamma$.  Every connected
component of $H_{B}(C)$ has order divisible by $240$.  The return
permutation $M$ interchanges the two parity parts of $Q$, so all its
cycles are even.
\end{theorem}

\begin{proof}
First compare $c$ with $Fc$ at the words $(r,a,r,b,d)$ and
$(r,a,d,b,d)$; the general case follows by cyclic relabeling.
Triangulate the exterior pentagon by adding the diagonals
$b_{1}b_{3}$, $b_{1}b_{4}$ (the exterior fan at the apex $b_{1}$).
The resulting graph $T$ triangulates the sphere---here the induced
boundary hypothesis is used, so no parallel edges arise---and both
colorings remain proper.  The added diagonals have an endpoint
colored $a$, so they do not enlarge the $\{r,d\}$-component
exchanged by $F$, and $c,Fc$ remain Kempe adjacent in $T$;
Lemma~\ref{lem:tutte-parity} gives equal $J_{T}$-parities.

At $c$, both new edges join vertices already connected in their
singleton-pair subgraphs ($\{a,b\}$ and $\{a,d\}$), by
Lemma~\ref{lem:forced-traces}, so $J_{T}(c)=J_{G}(c)$.  At $Fc$,
with word $(r,a,d,b,d)$ of type two, the $\{a,b\}$-endpoints of
$b_{1}b_{3}$ are singleton colors, hence already connected.  The new
$\{a,d\}$-edge $b_{1}b_{4}$, however, joins different components:
$b_{1}$ is adjacent to $b_{2}$, and by
Lemma~\ref{lem:forced-traces} applied at $Fc$ the two repeated
$d$-vertices $b_{2},b_{4}$ lie in different $\{a,d\}$-components,
the component of $b_{2}$ also containing $b_{1}$.  Hence
$J_{T}(Fc)=J_{G}(Fc)-1$, and
\begin{equation}
\label{eq:parity-flip}
J_{G}(Fc)\equiv J_{G}(c)+1\pmod 2 .
\end{equation}
Since $R=F^{-1}$, $R$ also reverses parity.

For an interior exchange $c\to c'$ within $C$ the boundary word is
unchanged.  Use the exterior fan at the apex of this word for both
colorings.  In each coloring the two added edges join vertices
already connected in their singleton-pair subgraphs, by
Lemma~\ref{lem:forced-traces}, so $J_{T}=J_{G}$ for both.  Moreover
$c,c'$ are Kempe adjacent in $T$: the exchanged component does not
meet $B$, and the added edges have both endpoints on $B$, so the
component is unchanged in $T$.  Lemma~\ref{lem:tutte-parity} then
shows their $J_{G}$-parities agree.

There are four type-preserving operations in
\eqref{eq:operations}.  Each swaps every boundary occurrence of its
color pair, so completing it to the global transposition requires
only exchanges of interior components of the same pair.  Performing
the boundary exchange first and then those interior exchanges gives
a sequence of colorings in $C$ (the boundary word stays full, hence
every intermediate coloring is in the persistent class $C$) ending at
the global transposition of $c$.  Since global permutations preserve
$J$ exactly and interior exchanges within $C$ preserve its parity,
these four operations preserve parity.  There are four type-changing
operations: $F$, $R$, and the complementary operation in the same
bichromatic graph as each of them.  Performing both complementary
boundary exchanges of one color pair, in either order, together with
all interior exchanges of that pair, again through intermediate
colorings in $C$, effects the global transposition, so the two
parity changes sum to zero; since $F$ and $R$ reverse parity, both
complementary operations reverse parity as well.  Every occurrence
of a complementary operation arises this way at the same coloring,
so all four type-changing operations reverse parity.

This proves the asserted edge rule and the local bijectivity of the
map to $\widehat\Gamma$.  For connectedness of $\widehat\Gamma$,
follow five rotation edges from $w_{0}$ to $\pi w_{0}$, then return
to $w_{0}$ along type-preserving edges, which exist by the fixed-type
connectedness in Theorem~\ref{thm:boundary-covering}.  This closed
base walk has odd parity change, so its lift joins the two points
over $w_{0}$; since $\Gamma$ is connected, $\widehat\Gamma$ is
connected.  Proposition~\ref{prop:fiber-constancy} gives the
divisibility by $240$.  Finally $F^{5}$ reverses parity by
\eqref{eq:parity-flip} applied five times, and the global permutation
$\pi^{-1}$ preserves $J$, so $M$ reverses parity on $Q$ and all its
cycles are even.
\end{proof}

Tutte proved a stronger restriction on circuits, which we cite as
an external input and do not reprove; the translation of his
definitions to the present setting is proved in
Lemma~\ref{lem:tutte-translation} below.  We first state the
operation in our notation.  Its domain is a coloring in a persistent
class: for a general full coloring the two components below may
coincide, and then there is no such operation.  Let $c$ lie in a
persistent class of a pentagonal disk graph, let its word have type
$i$ and the form $(r,a,r,b,d)$ at positions $i,i+1,i+2,i+3,i+4$
(apex $i+1$), and let $K_{0}$ and $K_{23}$ be the distinct
$\{r,b\}$-components meeting the boundary positions $b_{i}$ and
$b_{i+2},b_{i+3}$ respectively (distinct by
Lemma~\ref{lem:forced-traces}, applied after cyclic relabeling).  A
\emph{$\lambda$-operation} at $c$ exchanges any selection of
$\{r,b\}$-components containing $K_{23}$ but not $K_{0}$; interior
components may also be selected, and the selection is part of the
data.  Modulo the global transposition $(r\,b)$ this is the same as
exchanging the complementary selection, which contains $K_0$ but
not $K_{23}$.  A \emph{$\lambda$-circuit} is a cyclic sequence of
colorings in the persistent class, taken modulo global color
permutation, each derived from its predecessor by a single
$\lambda$-operation; its length is the number of terms.  The orbit
used below has distinct terms modulo $S_4$.

\begin{theorem}[Tutte \cite{tutte1948}, Theorems~IV--V; external input]
\label{thm:tutte-circuit}
Let $\mathcal{M}$ be a spherical map in Tutte's sense \cite[Section~1]{tutte1948}
(a dissection of the sphere into simple polygonal regions, each
vertex common to just three regions) containing a pentagonal region
$P$, and let $\Pi(Z)$ be a color-system of the exterior of $P$ all
of whose members are of type~II, i.e.\ every color-class meets a
region adjacent to $P$.  Then the length of every $\lambda$-circuit
in $\Pi(Z)$ is divisible by ten, and no $\lambda$-circuit has
length ten.
\end{theorem}

\begin{lemma}[Translation to Tutte's map]
\label{lem:tutte-translation}
Let $G$ be a triangulated pentagonal disk (induced boundary) with a
persistent class $C$.  Capping $G$ by a cone vertex and dualizing
identifies $C/S_4$ with a color-system $\Pi(Z)$ as in
Theorem~\ref{thm:tutte-circuit}, in such a way that full colorings
correspond to type~II colorings and the $\lambda$-operations
defined above correspond to Tutte's $\lambda$-operations
\cite[Section~3]{tutte1948}.  Consequently
Theorem~\ref{thm:tutte-circuit} applies to every
$\lambda$-circuit in $C/S_4$.
\end{lemma}

\begin{proof}
Add a cone vertex $v_\infty$ in the exterior of the disk, joined to
$b_0,\dots,b_4$.  Since $G$ is triangulated with induced boundary,
the result $T$ is a simplicial triangulation of the sphere: the
faces inside the disk are the triangles of $G$, and the exterior is
divided into the five triangles $v_\infty b_ib_{i+1}$.  Let $\mathcal{M}$ be
the dual map (we write $\mathcal{M}$, not $M$, which is reserved
for the normalized return): its regions are the vertices of $T$, two regions
sharing an edge of $\mathcal{M}$ exactly when the corresponding vertices are
adjacent in $T$, and its vertices are the faces of $T$.  Each face
of $T$ has three distinct vertices, so each vertex of $\mathcal{M}$ is common
to just three regions; the region $P$ dual to $v_\infty$ is a
pentagon, since $v_\infty$ has degree five, and the region dual to
any other vertex $v$ is the polygon bounded by the link of $v$ in
$T$, whose vertices are the distinct faces incident with $v$.  Thus
$\mathcal{M}$ is a spherical map in Tutte's sense with pentagonal region $P$.
The five regions adjacent to $P$ are those dual to $b_0,\dots,b_4$,
in cyclic order; they are distinct because the $b_i$ are distinct.
Label them $b_j^*$ so that $b_j^*$ is dual to $b_j$, indices modulo
five, matching Tutte's cyclic labeling (the starred notation avoids
collision with the move $F$ and the counts $F_r$).

A coloring of the exterior of $P$ in Tutte's sense is a partition
of the exterior regions into four (possibly empty) color-classes,
no two regions sharing an edge of the exterior in the same class.
The exterior regions are the vertices of $G$, and two of them share
an exterior edge exactly when they are adjacent in $G$ (the edges
of $P$ are the cone edges, which are not exterior edges).  Hence
exterior colorings are exactly the proper colorings of $G$ with
color names suppressed, i.e.\ modulo the $S_4$-action.  Such a
coloring is of type~II if and only if every color-class contains
one of $b_0^*,\dots,b_4^*$, i.e.\ if and only if the boundary word is
full.  Tutte's exchange operation on a Kempe chain---a component of
the union of two color-classes in the exterior---is, with names
restored, a single Kempe exchange in $G$, and conversely; an
exchange whose component is the whole two-color subgraph changes
the labeled coloring by a global transposition and hence not the
unlabeled coloring.  Therefore the color-system $\Pi(Z)$
generated by exchanges from the image of any $c\in C$ is $C/S_4$,
and persistence of $C$ says exactly that every member of $\Pi(Z)$
is of type~II.  In particular every color-class is nonempty, since
it meets the boundary.

It remains to identify the $\lambda$-operation.  Let $c\in C$ have
word $(r,a,r,b,d)$ at positions $i,\dots,i+4$, so the apex region
in Tutte's terminology---the region $b_{i+1}^*$ adjacent to $P$ whose
color-class meets $P$ in the edge between the two edges met by the
repeated color-class---is $b_{i+1}^*$, the norm is the pair
$b_i^*,b_{i+2}^*$ of regions colored $r$, and the color-dyad
$\Theta$ of Tutte is the $\{r,b\}$-dyad: it is the dyad containing
the norm and the region $b_{i+3}^*$ colored $b$.  Tutte's chain
$g$ (the letters $P$, $\Pi(Z)$, $\Theta$, $g$, $h$ in this proof are
Tutte's, local to it) is the $\{r,b\}$-component containing $b_{i+2}^*$ and $b_{i+3}^*$,
i.e.\ $K_{23}$, and his chain $h$ is the $\{r,b\}$-component
containing the other norm region $b_i^*$, i.e.\ $K_0$; they are
distinct by Lemma~\ref{lem:forced-traces}, as Tutte's Theorem~III
also gives in his setting.  A $\lambda$-operation in his sense
exchanges a selection of $\{r,b\}$-chains containing $g$ but not
$h$, which is verbatim the definition above, including the freedom
to select interior chains.  Hence $\lambda$-circuits in $C/S_4$
are $\lambda$-circuits in $\Pi(Z)$, and
Theorem~\ref{thm:tutte-circuit} applies.
\end{proof}

\begin{corollary}[Consequence of Tutte's circuit theorem]
\label{cor:tutte-consequence}
Let $G$ be a triangulated pentagonal disk (induced boundary) with a
persistent class $C$, and let $M$ be the normalized return of
Theorem~\ref{thm:normalized-return}.  Then every cycle of $M$ has
even length at least four.  Consequently $|C|\ge480$ and
$240$ divides $|C|$ (ordinary divisibility, not exact divisibility).
If moreover $M^{4}=1$, every $M$-cycle has length four, so $480$
divides $|C|$.  This corollary uses Tutte's theorem
(Theorem~\ref{thm:tutte-circuit}) as a cited external input; the
translation is Lemma~\ref{lem:tutte-translation}.
\end{corollary}

\begin{proof}
The inverse rotation $R$ exchanges $K_{0}$.  Follow it by the global
transposition $(r\,b)$: since all components of the
$\{r,b\}$-subgraph are unchanged as vertex sets, the resulting
operation exchanges precisely all components except $K_{0}$, hence is
a $\lambda$-operation at that coloring, and it gives the same
coloring modulo global permutation as $R$; the same holds at every
step of an $R$-orbit, with the roles of the positions rotated as in
the definition above.  An $M$-cycle of length $\ell$ gives an orbit
of $R=F^{-1}$ on $C/S_{4}\cong Q\times\{0,1,2,3,4\}$ of length
exactly $5\ell$: $R$ lowers the second coordinate by one modulo
five, and after five steps applies $M^{-1}$ to the first, so no
return occurs before $5\ell$ steps and the members are distinct.
Hence the orbit is a $\lambda$-circuit.  By
Lemma~\ref{lem:tutte-translation} and
Theorem~\ref{thm:tutte-circuit}, $5\ell$ is divisible by ten
and $5\ell\ne10$, so $\ell$ is even and $\ell\ne2$, hence
$\ell\ge4$.  Thus $|Q|$ is even and at least four, and the
cardinality claims follow from $|C|=120|Q|$.  If also $M^{4}=1$, the
only allowed cycle length dividing four is four.
\end{proof}

The bound $|C|\ge480$ concerns the whole class; it is not asserted
for each component of $H_{B}(C)$.  Also $480\mid|C|$ does not follow
without the flatness hypothesis: an $M$-cycle of length six is
compatible with all the restrictions above, and
Theorem~\ref{thm:finite-models} realizes it abstractly.

\section{Sign factorization and commutation complex}
\label{sec:sign-commutation}

This section asks what further structure the boundary covering of
Section~\ref{sec:coverings} carries.  Section~\ref{subsec:penrose-sign}
shows that a Penrose-type sign, defined for triangulated disks with
no persistence assumption, depends only on the boundary word, so it
cannot detect monodromy within a fiber.  Section~\ref{subsec:commutation}
attaches commutation squares to the boundary graph $\Gamma$ and shows
the resulting complex is nonflat, and Section~\ref{subsec:finite-models}
exhibits finite abstract coverings showing that the relations
assembled so far do not force $M^4=1$.

\subsection{The Penrose-type sign}
\label{subsec:penrose-sign}

This subsection uses triangulated disks of boundary length $m\ge3$
with boundary chords allowed (Definition~\ref{def:disk-graphs}), and
no persistence assumption; $n$ is the number of interior vertices.
The hypothesis $m\ge3$ is essential to the definitions below: the
boundary is a cycle and a proper boundary word has distinct
adjacent entries.  Orient the disk counterclockwise.  For
an oriented triangular face $(u,v,z)$ inside the disk read its Tait
labels
$(c(u)+c(v),\,c(v)+c(z),\,c(z)+c(u))$ in $\mathbb{F}_{2}^{2}$; these
are the three distinct nonzero elements.  The sign of the face is
the sign of this ordering relative to $(1,2,3)$, and
$\sigma_{G}(c)$ is the product of the face signs over all triangular
faces inside the disk (the outer $m$-gon is not a factor).  Define
an antisymmetric function $\chi$ on ordered pairs of distinct
colors by
\begin{equation}
\label{eq:chi}
\chi(0,j)=1\ (j=1,2,3),\;
\chi(1,2)=\chi(2,3)=\chi(3,1)=1,\;
\chi(y,x)=-\chi(x,y).
\end{equation}
(We write $\chi$, not $\alpha$, to avoid collision with the FK-C
parameter $\alpha$ of Section~\ref{sec:boundary-fibers}.)  For a proper boundary word $w$ of
length $m\ge3$ put
$s_{m}(w)=\prod_{j\in\mathbb{Z}/m}\chi(w_{j},w_{j+1})$, the product
taken in boundary (counterclockwise) order.

\begin{theorem}[Boundary factorization of the Penrose-type sign]
\label{thm:sign-factorization}
For every proper four-coloring $c$ of a triangulated disk with $n$
interior vertices and boundary length $m\ge3$, boundary chords
allowed,
\begin{equation}
\label{eq:sign-factorization}
\sigma_{G}(c)=(-1)^{E_{\mathrm{int}}}s_{m}(c|_{B})
=(-1)^{\,n+m-3}s_{m}(c|_{B}),
\end{equation}
where $E_{\mathrm{int}}$ is the number of nonboundary edges.  Thus
the sign change on any realized boundary transition $w\to w'$ is
$s_{m}(w')/s_{m}(w)$; giving a directed edge $w\to w'$ this weight
on any graph of proper boundary words, every closed walk has sign
product one; and $\sigma_{G}$ is constant on every boundary fiber,
including across different Kempe classes.
\end{theorem}

\begin{proof}
For three distinct colors $x,y,z$ let $t(x,y,z)$ be the sign of the
ordering $(x+y,\,y+z,\,z+x)$ relative to $(1,2,3)$.  We claim
\begin{equation}
\label{eq:face-identity}
t(x,y,z)=\chi(x,y)\chi(y,z)\chi(z,x).
\end{equation}
Both sides are alternating in their three arguments.  On the
increasing triples $012$, $013$, $023$, $123$ the Tait orders are
respectively $(1,3,2)$, $(1,2,3)$, $(2,1,3)$, $(3,1,2)$, and both
sides have signs $-,+,-,+$ by \eqref{eq:chi}.  This proves
\eqref{eq:face-identity}.

Multiply \eqref{eq:face-identity} over all counterclockwise faces.
Each interior edge occurs twice with opposite directions and
contributes $\chi(x,y)\chi(y,x)=-1$; boundary edges occur once,
in boundary order.  This gives the first equality in
\eqref{eq:sign-factorization}.  Euler's formula with
$3f=2E_{\mathrm{int}}+m$, where $f$ is the number of faces, gives
$f=2n+m-2$ and $E_{\mathrm{int}}=3n+m-3$, proving the second
equality.  The remaining assertions follow by taking ratios and
telescoping.
\end{proof}

\begin{corollary}[Signed extension counts]
\label{cor:signed-counts}
Let $N_{G}(w)$ be the number of proper extensions of a proper
boundary word $w$ of length $m\ge3$, and
$Z_{G}(w)=\sum_{c|_{B}=w}\sigma_{G}(c)$.  Then
\[
Z_{G}(w)=(-1)^{E_{\mathrm{int}}}s_{m}(w)N_{G}(w).
\]
In particular the signed counts are an explicit diagonal change of
signs of the ordinary extension counts.
\end{corollary}

\begin{proof}
Every summand has the sign in
Theorem~\ref{thm:sign-factorization}; the identity also holds when
there are no extensions, both sides being zero.
\end{proof}

\begin{proposition}[The cut formula for one exchange]
\label{prop:cut-formula}
Let $c'$ be obtained from a proper coloring $c$ of a triangulated
disk of boundary length $m\ge3$ (chords allowed) by exchanging
colors $r,s$ on a bichromatic component $U$.  Put
$e=r+s$ and let $h',h''$ be the other two nonzero Tait labels.  Let
$S=U\cap V(B)$.  If $a$ is the number of boundary edges with exactly
one endpoint in $S$ and with Tait label $h'$ under $c$, then
$\sigma_{G}(c')/\sigma_{G}(c)=(-1)^{a}$.  When $S=\{b_{j}\}$, this
ratio is negative exactly when the two boundary neighbors of $b_{j}$
have different colors.
\end{proposition}

\begin{proof}
Every triangle contains zero or two edges of the cut $\delta U$.  If
it contains two, their Tait labels are $h',h''$ and the third edge
has label $e$; the exchange swaps the two cut labels and reverses
the sign of this face.  In the dual graph, with a leg at each
boundary edge, the cut is therefore a disjoint union of alternating
cycles and paths, the labels $h',h''$ alternating along each.  Cycles
have even length, since the labels alternate, and contribute an even
number of sign reversals.  A path with $q$ dual vertices has $q+1$
edges including its two legs; its endpoint labels differ exactly when
$q$ is odd, which modulo two equals the number of its endpoint legs
labeled $h'$.  Summing over paths, the total number of reversed faces
modulo two equals the number of cut legs labeled $h'$, which are
precisely the boundary edges counted by $a$.  The choice of $h'$
rather than $h''$ does not matter, since the total number of cut
legs is even.

If $S=\{b_{j}\}$ there are exactly two cut legs: the two boundary
edges at $b_{j}$ are cut, since neither neighbor of $b_{j}$ has color
$r$ or $s$ (a neighbor colored with the other color of the pair
would lie in $U$), and no other boundary edge is cut.  Since each
path component of the cut has exactly two legs, the two legs belong
to a single path, and every closed cut component has an even number
of vertices, contributing evenly.  Properness before and after the
exchange forces both boundary neighbors of $b_{j}$ to avoid $r$ and
$s$; their colors differ exactly when the two leg labels differ,
giving the last assertion.
\end{proof}

\begin{remark}[Sign conventions]
\label{rem:sign-conventions}
The sign $\sigma_{G}$ is a Penrose-type local cyclic sign for vertex
colorings.  It is not identified here with Penrose's tensor
evaluation \cite{penrose1971}, with Kauffman's planar evaluation
\cite[Section~6]{kauffman2005}, or with the relative
sign of Norine and Thomas \cite{norine-thomas2008}, whose same-sign
theorem for edge colorings of regular planar graphs states a result
of Ellingham and Goddyn \cite{ellingham-goddyn1996} and credits
Penrose's cubic case.  Those
constructions concern edge colorings and different normalizations;
any correspondence with $\sigma_{G}$ would require an explicit
comparison of constant factors and orientation conventions, which we
do not claim.  The content of
Theorem~\ref{thm:sign-factorization} is that this particular sign is
determined by the boundary word, hence contains no information about
monodromy within a fixed boundary fiber; it is a boundary form of
the classical planar sign phenomenon, not a new independent parity
invariant.  Note the contrast with Tutte parity
(Theorem~\ref{thm:parity-covering}), which does change under $M$
although $M$ fixes the boundary word.
\end{remark}

\subsection{The commutation complex}
\label{subsec:commutation}

Each edge of $\Gamma$ has an unordered color-pair label and a
boundary support, determined by its endpoints via
\eqref{eq:operations}.  At a word of type zero (apex $1$) write
$R,P'$ for the operations $\{r,b\}$ on supports $\{0\}$, $\{2,3\}$,
and $F,Q'$ for $\{r,d\}$ on supports $\{2\}$, $\{0,4\}$.  This
agrees with the move names of Sections~\ref{sec:coverings} and~\ref{subsec:side-equality}: $F$ is the
rotation step $\varphi$ at type zero, $R$ is its inverse step, and
$P',Q'$ are the complementary operations.  Also write $U,V,W,Z$ for
the operations with color pairs $\{r,a\}$, $\{a,b\}$, $\{a,d\}$,
$\{b,d\}$ respectively; these four letters are local to this
subsection and are not the side counts $U_i,V_i$ of Section~\ref{sec:boundary-fibers}.  The
prescribed square corners at a type-zero word are the seven pairs
\begin{equation}
\label{eq:square-corners}
(R,P'),\ (F,Q'),\ (U,Z),\ (R,W),\ (P',W),\ (F,V),\ (Q',V).
\end{equation}
These exhaust the commuting configurations of the following two
kinds.  Of the eight operations at a type-zero word, the pairs from
distinct components of one color pair are $(R,P')$ and $(F,Q')$.
The pairs with disjoint color pairs are
$(U,Z)$, $(R,W)$, $(P',W)$, $(F,V)$, $(Q',V)$: the three partitions
of the four colors into two pairs give the pairs
$\{\{r,a\},\{b,d\}\}$, $\{\{r,b\},\{a,d\}\}$,
$\{\{r,d\},\{a,b\}\}$, and in the last two cases the repeated color
$r$ has two boundary components, giving two corners each.  In either
order, substitution in \eqref{eq:operations} shows that the other
operation retains its color pair and boundary support, all four
intermediate words lie in $X$, both orders are prescribed operations,
and the four words are distinct.  Attach one square along each
distinct resulting four-cycle, regarded as a cyclic sequence of
edges, for all words and types; the same four-cycle generated from
several corners receives a single square.  The resulting
two-dimensional cell complex is $K$; no other two-cells are included.

\begin{theorem}[Nonflatness of the specified square complex]
\label{thm:nonflatness}
For a word $w$ let $L_{w}$ be the closed walk of twenty successive
$\varphi$-steps starting at $w$.  The class of $L_{w_{0}}$ has
infinite order in $H_{1}(K;\mathbb{Z})$; in particular it is not
null-homotopic in $K$.  For every persistent class $C$ of a
pentagonal disk graph, the covering
$H_{B}(C)\to\Gamma$ of Theorem~\ref{thm:boundary-covering}
extends to a covering after the prescribed commuting squares are
attached upstairs, but the prescribed relations do not imply that
the lift of $L_{w_{0}}$ closes.
\end{theorem}

\begin{proof}
Fix an unordered color pair $p$.  Define an integer weight
$\omega_{p}$ on directed edges of $\Gamma$: it is $+1$ on an edge
from type zero to type two with label $p$, $-1$ on the reversed
edge, and zero elsewhere.  We check that every prescribed square has
total weight zero.  The weight is nonzero only on edges joining
types zero and two with label $p$.  A square using two components of
the same color pair alternates between two types and its four edges
have the same color-pair label; if that label is not $p$, or the two
types are not zero and two, the weight is zero, and otherwise the
traversal alternates between the two directions, contributing
$+1,-1,+1,-1$.  In a square using disjoint color pairs, at most one
pair changes type, since at any word both type-changing pairs
contain the repeated color.  The opposite sides for that pair have
the same type adjacency and color label, because the other exchange
preserves type and leaves those colors unchanged, and they are
traversed in opposite directions; if that adjacency is not
$\{0,2\}$ or the label is not $p$ both sides have weight zero, and
otherwise their weights cancel.  The remaining sides preserve type
and have weight zero.  Again the total weight is zero.  Thus $\omega_{p}$ induces a homomorphism
$H_{1}(K;\mathbb{Z})\to\mathbb{Z}$.

Take $w_{0}=(r,a,r,b,d)$ and $p=\{r,d\}$.  Along $L_{w_{0}}$ the
four passages from type zero to type two have labels
$\{r,d\}$, $\{d,a\}$, $\{a,b\}$, $\{b,r\}$, because
$\varphi^{5}w_{0}=\pi w_{0}$ and $\varphi$ is equivariant.  They are
distinct, so $\omega_{p}(L_{w_{0}})=1$.  No nonzero multiple of this
homology class can vanish, and null-homotopy is excluded.

In an actual coloring space, exchanges in different components of one
bichromatic graph commute because that graph is unchanged by either
exchange, and exchanges with disjoint color pairs commute because
each leaves the other's bichromatic graph unchanged.  Every
prescribed square therefore lifts to a closed square from each
coloring.  Fix a starting corner and orientation for each base
square and attach one cell for each lift of that parametrized
boundary; this extends the graph covering to a covering of cell
complexes.  If the prescribed relations forced $L_{w_{0}}$ to be
trivial, it would be null-homotopic in $K$, contrary to the nonzero
cocycle value.
\end{proof}

Theorem~\ref{thm:nonflatness} concerns precisely the cells in
\eqref{eq:square-corners}.  Additional relations valid for all actual
persistent classes are not ruled out.  Also, disjoint boundary
supports are not by themselves a commutation hypothesis: on an edge
whose endpoint colors are $a,c$, the singleton components for the
pairs $\{a,b\}$ and $\{b,c\}$ are disjoint, yet switching either
singleton can merge it into the component relevant to the other
exchange.

\begin{computation}[Exact computation; not a proof]
\label{prop:homology-computation}
By exact computation (Smith normal form of the projected boundary
matrix of Appendix~\ref{app:homology}),
\[
H_{1}(K;\mathbb{Z})\cong\mathbb{Z}^{181},\qquad
H_{2}(K;\mathbb{Z})\cong\mathbb{Z}^{30},
\]
with no torsion in either group.  This is a computational result;
no theoretical derivation is known to us, and it is not used in any
proof in this paper.
\end{computation}


\subsection{Finite abstract models}
\label{subsec:finite-models}

\begin{theorem}[Finite models with unbounded return order]
\label{thm:finite-models}
For every even integer $\ell\ge4$ there is a finite connected
regular $\ell$-sheeted covering $D_{\ell}\to\Gamma$, with $120\ell$
vertices, having the following properties.
\begin{enumerate}
\item[(i)] It extends to a covering of $K$.  The color action
$g(w,z)=(gw,z)$ is free on the vertex set, covers the color action on
$\Gamma$, and extends to a cellular action on the whole complex; it
need not be free on edges or on the attached squares.
\item[(ii)] It factors through an $\ell/2$-sheeted cover of
$\widehat\Gamma$, and the parity coordinate is preserved by the
color action.
\item[(iii)] Every orbit of the lifted rotation $\widetilde F$ has
length $5\operatorname{lcm}(4,\ell)$.  On the fiber over $w_{0}$ the
normalized return $\widetilde M=\pi^{-1}\widetilde F^{5}$ is a single
$\ell$-cycle and reverses the parity coordinate.  The orbit of a
vertex under $\widetilde F^{-1}$ modulo the color action---the
analog of a $\lambda$-orbit---has length exactly $5\ell$; in
particular it is divisible by ten and different from ten, so
$D_{\ell}$ satisfies Tutte's numerical $\lambda$-circuit length
restrictions.
\end{enumerate}
In particular every length $20N$, for $N\ge1$, occurs as the common
rotation period of such a model, by taking $\ell=4N$.  These are
abstract covers: no assertion is made that any $D_{\ell}$ is a
coloring space of a plane graph, or that it satisfies constraints on
actual coloring spaces beyond those listed.
\end{theorem}

\begin{proof}
Write $i(w)\in\mathbb{Z}/5\mathbb{Z}$ for the type of $w$.  The
vertices of the cover are
\begin{equation}
\label{eq:dl-vertices}
D_{\ell}=\{(w,z): w\in X,\ z\in\mathbb{Z}/(5\ell)\mathbb{Z},\
z\equiv 3i(w)\pmod 5\}.
\end{equation}
There are $\ell$ choices of $z$ over each word.  Lift a
type-preserving edge without changing $z$; lift a directed edge from
type $i$ to type $i+2$ by increasing $z$ by one, and its reverse by
decreasing $z$ by one.  These are all possibilities in
\eqref{eq:operations}, and the congruence in \eqref{eq:dl-vertices}
is preserved because $3(i+2)=3i+1$ in $\mathbb{Z}/5\mathbb{Z}$.  Each
incident edge has a unique lift, so this is an $\ell$-sheeted graph
covering.

Each prescribed square has total integer increment zero: a same-pair
square alternates between two types and uses two increments of each
sign, and for disjoint color pairs either both operations preserve
type, or the two type-changing sides have opposite increments and the
other sides have zero increment.  Thus all specified square
boundaries lift closed.  Attaching their cells once per lift of a
fixed boundary parametrization, as in
Theorem~\ref{thm:nonflatness}, gives a covering of $K$.

Type-preserving paths connect all words of a fixed type without
changing $z$.  From $(w_{0},z)$, five rotations followed by a
type-preserving path from $\pi w_{0}$ back to $w_{0}$ end at
$(w_{0},z+5)$.  These walks connect the entire fiber over $w_{0}$,
since addition of five has order $\ell$ in
$\mathbb{Z}/(5\ell)\mathbb{Z}$; connectedness of $\Gamma$ and path
lifting then give connectedness of $D_{\ell}$.  The translations
$z\mapsto z+5j$ are deck transformations acting transitively on each
fiber, so the covering is regular.

The action $g(w,z)=(gw,z)$ preserves types, hence preserves
\eqref{eq:dl-vertices} and all edge increments; it is free on
vertices because the color action is free on $X$, and it preserves
the specified square family, so it extends cellularly.  Since $\ell$
is even, $\eta=z\bmod 2$ is well defined on
$\mathbb{Z}/(5\ell)\mathbb{Z}$; it changes on exactly the
type-changing edges.  The map $(w,z)\mapsto(w,z\bmod2)$ is onto
$\widehat\Gamma$: given $(w,\eta)$, the congruences
$z\equiv3i(w)\pmod5$ and $z\equiv\eta\pmod2$ are compatible by the
Chinese remainder theorem, and exactly $\ell/2$ values of
$z\in\mathbb{Z}/(5\ell)\mathbb{Z}$ satisfy them, so the factorization
has $\ell/2$ sheets.  The color action preserves $\eta$, since it
does not change $z$.

The lifted rotation is $\widetilde F(w,z)=(\varphi w,z+1)$.  A return
requires $20\mid k$ for the word and $5\ell\mid k$ for the cyclic
coordinate, so the least positive period is
$\operatorname{lcm}(20,5\ell)=5\operatorname{lcm}(4,\ell)$ at every
vertex.  Over $w_{0}$ the coordinate $z$ runs through the multiples
of five, and $\widetilde M$ sends $z$ to $z+5$; it is a single
$\ell$-cycle and reverses parity since $\ell$ is even.  For the
$\lambda$-orbit, work modulo the color action: $\widetilde F^{5}$
sends the class of $(w_{0},z)$ to the class of
$(w_{0},z+5)$, because $\varphi^{5}w_{0}=\pi w_{0}$ and $\pi$ is
absorbed by the quotient, while the intermediate iterates have
distinct types modulo five and the color action preserves type, so
no return modulo $S_{4}$ occurs at a step not divisible by five, and
at step $5j$ the shift $5j$ vanishes modulo $5\ell$ only for
$\ell\mid j$.  Hence the orbit under
$\widetilde F^{-1}$ modulo $S_{4}$ has length exactly $5\ell$,
divisible by ten and, as $\ell\ge4$, different from ten.  Setting
$\ell=4N$ gives period $20N$.
\end{proof}

\begin{remark}[Freeness of the color action]
\label{rem:free-action}
The color action in Theorem~\ref{thm:finite-models}(i) is free on
vertices only.  It is not free on the geometric realization of the
$1$-skeleton: at a type-zero word, $g=(r\,a)$ interchanges the
endpoints $(w,z)$ and $(Uw,z)$ of an edge, fixing its midpoint.  Nor
is it free on squares: $g=(r\,a)(b\,d)$ interchanges opposite
corners of a $(U,Z)$-square and fixes its center.  Accordingly, no
argument in this paper assumes freeness beyond the vertex set, and
quotients by $S_{4}$ are taken at the level of vertex orbits unless
stated otherwise.
\end{remark}

\begin{corollary}[Arbitrary numerically allowed return permutations]
\label{cor:arbitrary-return}
Let $P$ be a permutation of a nonempty finite set, with every cycle
of even length at least four.  There is a finite, possibly
disconnected, covering of $K$ whose vertex set carries a free color
action extending cellularly, together with the boundary parity map
to $\widehat\Gamma$, and whose normalized return on the fiber over
$w_{0}$ is conjugate to $P$.
\end{corollary}

\begin{proof}
For each cycle of $P$ of length $\ell$, take one copy of the cover
$D_{\ell}$ from Theorem~\ref{thm:finite-models}.  Their disjoint
union has all the stated covering, symmetry, and parity properties,
and its normalized return is the disjoint union of the prescribed
cycles.  An identification of these cycles with those of $P$ gives
the claimed conjugacy.
\end{proof}

This corollary imposes no connectivity beyond that of the individual
components and makes no assertion about a connected Kempe class
realizing their union: the construction collapses the branching in
the choice of interior components, which an actual coloring space
would retain.  In particular, taking $\ell=6$ in
Theorem~\ref{thm:finite-models}, the commutation squares, color
symmetry, Tutte parity, and the numerical $\lambda$-circuit length
restrictions together do not force $M^{4}=1$.  For actual coloring
spaces flatness is in fact false, by the $99$-vertex example
of \cite{righi2026}, verified computationally in
Remark~\ref{rem:righi-examples} below.  We record the remaining
questions, to which Section~\ref{sec:limitations} returns.
Existence and flatness are no longer among them.

\begin{remark}[Existence: Righi's examples; computational
verification]
\label{rem:righi-examples}
Explicit persistent classes were given by Righi \cite{righi2026}
in independent concurrent work: planar triangulations on $67$,
$81$, and $87$ vertices, each with a vertex $v$ of degree five
whose neighborhood induces a $5$-cycle, so that $G-v$ is a
triangulated pentagonal disk with induced boundary and with $61$,
$75$, and $81$ interior vertices respectively; the $87$-vertex
example is internally $6$-connected.  The following properties
were verified by a direct computation reported here, enumerating
the Kempe class from a seed coloring of the graph data of
\cite{righi2026} and checking each assertion in the terminology
of this paper; this is a computation, not a proof, and the code is
not formally verified.  In each of the three examples the class
has exactly $480$ labelled colorings ($20$ up to color names),
every one of them full, so the class is persistent and the bound
$|C|\ge480$ and the divisibility $240\mid|C|$ of
Corollary~\ref{cor:tutte-consequence} are attained with equality.
The fiber counts are $q_i=4$ for all $i$ and $t_j=0$ for all $j$
(in the notation of Section~\ref{sec:boundary-fibers}, FK-C holds
with $\alpha=8$ and $\beta_i=-4$), so the candidate inequality
\eqref{eq:star} is false.  The rotation $F$ consists of $24$
cycles of length $20$; on a boundary fiber $Q$ of size $4$ the
normalized return $M$ is a single $4$-cycle, so $M^{4}=1$ in these
examples, and the $\lambda$-circuit through the class has length
$20$, in agreement with Tutte's restrictions.  The boundary
covering $H_B(C)$ is connected and $8$-regular with monodromy
group of order $8$; since a regular covering with fiber size $4$
would have monodromy group of order $4$, the covering is
non-regular, and in particular it is not one of the abstract
models $D_{\ell}$ of Theorem~\ref{thm:finite-models}: those models
do not exhaust the realizable coverings.  The conditions
(1)--(6) of Theorem~\ref{thm:minimal-example} also hold in the
three examples, although none of them is known to be smallest.

Version~3 of \cite{righi2026} contains a further example,
first communicated to us by Righi on 18 December 2026; we cite
version~3 for the example and for the failure of flatness.  It
is a planar
triangulation on $99$ vertices with a vertex $v$ of degree five
whose neighborhood induces a $5$-cycle, so that $G-v$ is a
triangulated pentagonal disk with induced boundary and $93$
interior vertices.  We verified it by the same direct computation
from the graph data: the Kempe class has exactly $1920$ labelled
colorings ($80$ up to color names), every one of them full, so the
class is persistent.  The fiber counts are $q_i=16$ for all $i$
and $t_j=0$ for all $j$ (FK-C holds with $\alpha=32$ and
$\beta_i=-16$), so \eqref{eq:star} again fails.  The rotation
$F$ consists of $48$ cycles of length $40$; on a boundary fiber
$Q$ of size $16$ the normalized return $M$ has cycle type
$(8,8)$, so $M^{4}\ne1$: \emph{flatness fails in general}, and
the flatness question is answered negatively, computationally.
The class has two $\lambda$-circuits, each of length $40$, in
agreement with Tutte's restrictions.  The boundary covering
$H_B(C)$ is connected and $8$-regular, with monodromy group of
order $2048$, transitive on the $16$-point fiber, and deck group
$\mathbb{Z}/2\times\mathbb{Z}/2$ acting freely.  The quotient
by the deck group is a $4$-sheeted covering of $\Gamma$ with
monodromy group of order $8$ and induced normalized return a
single $4$-cycle; it is isomorphic, as a covering of $\Gamma$,
to the following twisted model $E_{4}$, which is also the
covering arising from the three examples of \cite{righi2026}:
the vertices are $(w,s)$ with $w\in X$ and
$s\in\mathbb{Z}/4\mathbb{Z}$; writing a word of type $i$ as
$(r,a,r,b,d)$ in the notation of \eqref{eq:operations}, the
type-preserving operation with color pair $\{r,a\}$ lifts as
$s\mapsto -s$, the other type-preserving operations lift as
$s\mapsto s$, and a type-changing operation from type $i$ to
type $i+2$ lifts as $s\mapsto s-1$ (its inverse as
$s\mapsto s+1$).  Thus $E_{4}$ is the model $D_{4}$ with every
$\{r,a\}$-edge twisted by $s\mapsto -s$, carrying a second
parity (the number of such edges) alongside Tutte's.  The
monodromy group of order $2048$, the deck group
$\mathbb{Z}/2\times\mathbb{Z}/2$, and the $E_{4}$ quotient
identification are not in version~3 of \cite{righi2026}; we
attribute them to Righi's private communication, with the
values above verified by the computation reported here.  The
conditions (1)--(6) of Theorem~\ref{thm:minimal-example} also
hold in the $99$-vertex example.  Whether every persistent
component maps onto $E_{4}$, and whether the realizable
coverings are exactly the $2$-group extensions of $E_{4}$ in
some precise sense, are conjectures communicated by Righi
(private communication); they
are not proved or verified here beyond the examples above.

Righi has also communicated (private communication) a
computational lower bound for a smallest persistent example.  The separating-triangle cut-out of
Section~\ref{sec:reduction} (essentially Lemma~\ref{lem:triangle-plug})
reduces a least-order example to a $4$-connected triangulation,
and Righi reports an exhaustive census of $4$-connected
triangulations through order $21$ finding no persistent class at
a degree-five vertex; hence, on that communicated census, a
smallest example has at least $22$ vertices, i.e.\ at least $16$
interior vertices.  We have checked the reduction and the census
counts against the published enumeration, but we have not
independently reproduced the census, whose order-$21$ part rests
on one complete implementation with independent spot checks; the
bound $n\ge16$ interior vertices is therefore cited here only
as Righi's communicated computational result.  A stronger bound under a
minimum-degree-five hypothesis was also communicated; as it
depends in part on earlier censuses not re-audited in the
communication, we do not rely on it here.
\end{remark}

\begin{question}
\label{q:flatness}
Which finite coverings of $\widehat\Gamma$ can occur as
components of $H_{B}(C)$ for a persistent class $C$ of a
triangulated pentagonal disk (induced boundary)?  In particular,
does every such component map onto the model $E_{4}$ of
Remark~\ref{rem:righi-examples}, and are the realizable
coverings $2$-group extensions of $E_{4}$?
\end{question}

Existence is thus settled affirmatively by \cite{righi2026}, and
flatness is settled negatively by the $99$-vertex example
of \cite{righi2026} (Remark~\ref{rem:righi-examples}): $M^{4}=1$
holds in the three examples of \cite{righi2026} but not in
general.  The classification of realizable coverings remains
open.  The sign factorization, by contrast, extends to a
triangulated compact oriented surface with boundary components of
lengths $m_{1},\dots,m_{k}\ge3$ (every face a triangle, boundary
chords allowed): multiplying the same face identity
\eqref{eq:face-identity} over the triangular faces gives
$\sigma(c)=(-1)^{E_{\mathrm{int}}}\prod_{j}s_{m_{j}}(c|_{B_{j}})$,
where $E_{\mathrm{int}}$ is the number of nonboundary edges and
each boundary component is given its induced orientation.  For
nonintegrable Tait labelings on other surfaces, additional topology
must be considered.

\section{Reduction theory and minimal examples}
\label{sec:reduction}

Throughout this section $G$ is a triangulated pentagonal disk with induced
boundary $B=b_0b_1b_2b_3b_4b_0$ and $n$ interior vertices; indices are read
modulo $5$.  Thus every interior face is a triangle and there is no boundary
chord, and $n\ge1$.  Recall from Definition~\ref{def:kempe} that a
Kempe class $C$ is \emph{persistent} if every coloring
in $C$ is full, i.e.\ uses all four colors on $B$.  Persistent
classes exist (Righi \cite{righi2026};
Remark~\ref{rem:righi-examples}), with $61$ interior vertices in
the smallest known example, while Computation~\ref{comp:n9} finds
none with at most nine, and Righi's communicated census bound
(Remark~\ref{rem:righi-examples}) excludes $n\le15$; a smallest
example therefore has between $16$ and $61$ interior vertices on
that communicated bound, and between $10$ and $61$ on the
computation reported here alone.  The purpose of this section is to
reduce the search for smaller examples to smaller disks where
possible, and to record the necessary conditions that a smallest
example must satisfy.  The reductions
proved here are those in which a plug is attached along a triangle.
For plugs of boundary length at least four, preservation of the
existence of a persistent class is open
(Question~\ref{q:degree-four-heredity}); a reported computation
indicates that the full-coloring ratio has no monotonicity under the
analogous operations, subject to the correctness of that computation
(Remark~\ref{rem:degree-four-locking}).

We use the apex notation of Section~\ref{sec:coverings} in the following form.  A full
boundary word with repeated color in positions $i-1$ and $i+1$ is written
\begin{equation}
  (c(b_{i-1}),c(b_i),c(b_{i+1}),c(b_{i+2}),c(b_{i+3}))=(r,a,r,b,d),
  \label{eq:apex-word}
\end{equation}
with $r,a,b,d$ pairwise distinct; $b_i$ is the \emph{apex}.  In the type
notation of Section~\ref{sec:preliminaries} this word has type $i-1$ (repeated positions
$\{i-1,i+1\}$).  Trapped and sealed are synonyms
(Definition~\ref{def:kempe}); every member of a persistent class is
sealed.

\subsection{Triangle plugs}

\begin{lemma}[Triangle-plug lemma]
\label{lem:triangle-plug}
Let $G$ be a triangulated pentagonal disk with induced boundary, let
$\Delta$ be a $3$-cycle in $G$, and suppose that $\Delta$ bounds a subdisk
whose interior contains a nonempty set $P$ of vertices and no boundary
vertex.  The cycle $\Delta$ itself may meet $B$, but then only in
one boundary vertex or in two consecutive boundary vertices, since
$B$ is induced.  Put $G_0=G-P$, so that $\Delta$ is a face of $G_0$.
Then $G_0$ is
a triangulated pentagonal disk with induced boundary, and
\[
  G \text{ has a persistent Kempe class}
  \iff
  G_0 \text{ has a persistent Kempe class}.
\]
The implication $\Rightarrow$ does not use the four-color theorem; the
implication $\Leftarrow$ uses it to extend colorings across the plug.
\end{lemma}

\begin{proof}
Since $P$ contains no boundary vertex, $B\subset G_0$ is unchanged and
induced, $G_0$ is a triangulated pentagonal disk, and no edge joins $P$
to $V(G_0)\setminus\Delta$ (it would cross $\Delta$).  Let
$\rho(c)=c|_{G_0}$; it preserves fullness.

(i) An exchange in $G$ on an $\{x,y\}$-component $U$ restricts under
$\rho$ either to the identity (if $U\cap V(G_0)=\emptyset$) or to the
exchange of the single $\{x,y\}$-component $U\cap V(G_0)$ of $\rho(c)$.
Indeed, a path in $U$ enters or leaves $P$ only through a vertex of
$\Delta$ colored $x$ or $y$; there are at most two such vertices, and
they are adjacent on $\Delta$, so each maximal subpath in
$P\cup\Delta$ can be replaced by an edge of $\Delta$ or a trivial path.
Thus $U\cap V(G_0)$ is connected, and maximal because bichromatic
paths in $G_0$ are bichromatic paths in $G$.

(ii) Exchanges lift uniquely: given $c$ and an $\{x,y\}$-component
$U_0$ of $\rho(c)$, exchanging the component of $c$ containing $U_0$
restricts by (i) to the exchange of $U_0$.

For $\Rightarrow$, let $C$ be persistent in $G$.  By (i) $\rho(C)$
lies in one class $C_0$ of $G_0$ and consists of full colorings;
lifting paths in $G_0$ step by step by (ii) shows $C_0=\rho(C)$,
so $C_0$ is persistent.  No four-color theorem was used.

For $\Leftarrow$, let $C_0$ be persistent in $G_0$ and $c_0\in C_0$.
Capping the plug $G[P\cup\Delta]$ by a vertex joined to the three
vertices of $\Delta$ gives a sphere triangulation, $4$-colorable by
\cite{rsst1997}; permuting colors, $c_0$ extends to a coloring $c$ of
$G$.  Its class $C$ satisfies $\rho(C)\subset C_0$ by (i), so every
member of $C$ is full and $C$ is persistent.
\end{proof}

\begin{corollary}[Removing an interior vertex of degree three]
\label{cor:degree-three-removal}
If $u$ is an interior vertex of degree $3$ in a triangulated pentagonal
disk $G$ with induced boundary, then $G-u$ is again a triangulated
pentagonal disk with induced boundary (the link of $u$ is a
$3$-cycle already present in $G$, and it contains no boundary chord
since $B$ is induced), and restriction to $G-u$ is an isomorphism
from the Kempe graph of $G$ to the Kempe graph of $G-u$.  In particular the
existence of a persistent class, the number of Kempe classes, the
full-coloring ratio of each class, and the number of sealed colorings are
the same for $G$ and $G-u$.
\end{corollary}

\begin{proof}
Apply Lemma~\ref{lem:triangle-plug} with $\Delta$ the link of $u$ and
$P=\{u\}$.  The color of $u$ is forced by the three distinct colors on its
link, so $\rho$ is a bijection on colorings.  No exchange component is
contained in $P$: a bichromatic component containing $u$ also contains the
neighbor of $u$ having the other color of the pair.  Hence no exchange
becomes a loop under $\rho$: adjacent colorings of $G$ restrict to
adjacent colorings of $G-u$ by (i) of the proof of
Lemma~\ref{lem:triangle-plug}.  Conversely, if $\rho(c)$ and
$\rho(c')$ are adjacent in $G-u$, the lifting property (ii) gives an
exchange from $c$ whose restriction is $\rho(c')$, and since $\rho$
is a bijection on colorings that exchange ends at $c'$.  Thus
exchanges correspond bijectively and $\rho$ is an isomorphism of
Kempe graphs.
\end{proof}

Iterating Lemma~\ref{lem:triangle-plug} and
Corollary~\ref{cor:degree-three-removal}, any triangulated pentagonal disk
can be reduced, by repeatedly capping interior triangle plugs and removing
interior vertices of degree $3$, to a disk with no such plug, without
changing whether a persistent class exists; each step strictly decreases
$n$, so the process terminates.  We do not claim that the resulting core is
unique, nor that capping preserves finer invariants: the argument
above preserves only the existence of a persistent class, and gives
no control of the number of Kempe classes or of full-coloring ratios
under capping in general.  (For removal of a degree-three vertex
those invariants are preserved, by
Corollary~\ref{cor:degree-three-removal}.)

\begin{lemma}[Boundary degree]
\label{lem:boundary-degree}
If a triangulated pentagonal disk $G$ with induced boundary has a
persistent Kempe class, then every boundary vertex has degree at least $4$.
\end{lemma}

\begin{proof}
A triangulated pentagonal disk with induced boundary has $n\ge1$
(with $n=0$ a triangulation would require a boundary chord), and a
boundary vertex $b_i$ has degree at least $3$: degree $2$ would force a
face $b_{i-1}b_ib_{i+1}$ and hence the chord $b_{i-1}b_{i+1}$, contrary to
the boundary being induced.  Suppose $\deg b_i=3$.  The third neighbor
$u$ of $b_i$ is an interior vertex, since a boundary neighbor other
than $b_{i-1},b_{i+1}$ would be joined to $b_i$ by a chord.  The faces
$b_{i-1}b_iu$ and $b_ib_{i+1}u$ show that $u$ is adjacent to
$b_{i-1}$, $b_i$ and $b_{i+1}$.

Let $C$ be a persistent class.  Iterating the rotation $F$ of Section~\ref{sec:coverings}
cycles through all five apex positions, so $C$ contains a sealed coloring
$c$ with apex $b_i$, i.e.\ with boundary word as in
\eqref{eq:apex-word}: $c(b_{i-1})=c(b_{i+1})=r$ and $c(b_i)=a$.  Since $u$
is adjacent to vertices colored $r$ and $a$, $c(u)\in\{b,d\}$, the remaining
two colors.  By Lemma~\ref{lem:forced-traces} (the trace table
\eqref{eq:operations}, after cyclic relabeling),
the $\{r,b\}$-components meet $B$ in $\{b_{i-1}\}$ and in
$\{b_{i+1},b_{i+2}\}$; in particular $b_{i-1}$ and $b_{i+1}$ lie in distinct
$\{r,b\}$-components.  But if $c(u)=b$ then $u$ is adjacent to both
$b_{i-1}$ and $b_{i+1}$ and joins these components, a contradiction.
Similarly the $\{r,d\}$-components meet $B$ in $\{b_{i+1}\}$ and in
$\{b_{i-1},b_{i+3}\}$, which excludes $c(u)=d$.  Hence $\deg b_i\ge4$.
\end{proof}

\subsection{The smallest persistent example}

\begin{theorem}[Necessary conditions for a smallest example]
\label{thm:minimal-example}
Let $G$ be a triangulated pentagonal disk with induced boundary
having a persistent Kempe class, with $n$ minimal among all such
disks (such disks exist by \cite{righi2026}).  Let
$T$ be the sphere triangulation obtained by adding a cone vertex
joined to all five boundary vertices.  Then:
\begin{enumerate}
\item every $3$-cycle of $G$ is a face; in particular $G$ has no separating
  triangle and no interior vertex of degree $3$;
\item every interior vertex of $G$ has degree at least $4$ and every
  boundary vertex of $G$ has degree at least $4$; in $T$ the cone
  vertex has degree $5$, boundary vertices have degree at least $5$,
  and interior vertices have degree at least $4$;
\item $T$ has no separating triangle; in particular $T$ is
  $4$-connected;
\item $G$ is not $3$-colorable and is not $4$-critical;
\item the degree identity
  \[
    \sum_{i=0}^{4}\bigl(5-\deg_G b_i\bigr)
    +\sum_{u\ \mathrm{interior}}\bigl(6-\deg_G u\bigr)=11
  \]
  holds;
\item every persistent class $C$ of $G$ satisfies $|C|\ge480$ and
  $240\mid |C|$; in particular $G$ has at least $480$ sealed
  colorings.  (This item uses Tutte's $\lambda$-circuit theorem as a
  cited external input, via Lemma~\ref{lem:tutte-translation} and
  Corollary~\ref{cor:tutte-consequence}.)
\end{enumerate}
\end{theorem}

\begin{proof}
(1) Suppose $\Delta$ is a $3$-cycle of $G$ that is not a face.  Viewed in
the sphere triangulation $T$, $\Delta$ bounds two open disks; if one of
them contained no vertex, that side would be a single face of $T$, hence of
$G$, contrary to the assumption.  So both sides contain vertices.  The side
not containing the cone vertex of $T$ contains no boundary vertex either, since the
cone vertex is adjacent to every boundary vertex and an edge from the cone vertex to a
boundary vertex on that side would have to cross $\Delta$.  Thus that side
is a plug $P\ne\emptyset$ with no boundary vertex, and capping it by
Lemma~\ref{lem:triangle-plug} gives a smaller disk with a persistent class,
contradicting the minimality of $n$.  An interior vertex of degree $3$ is
excluded by Corollary~\ref{cor:degree-three-removal} for the same reason:
removing it gives a smaller disk with a persistent class.

(2) Interior degrees are at least $4$ by (1), boundary degrees by
Lemma~\ref{lem:boundary-degree}; the degrees in $T$ follow since the cone vertex
is joined to $B$ only.

(3) A separating triangle of $T$ containing the cone vertex has the form
cone--$b_i$--$b_{i+1}$, since the cone vertex is adjacent only to $B$, and is a
face.  A separating triangle not containing the cone vertex is a non-face
$3$-cycle of $G$, excluded by (1).  It remains to deduce
$4$-connectivity.  For a vertex $x$ of the sphere triangulation $T$,
the neighbors of $x$ in cyclic order around $x$ form a cycle, the
\emph{link} of $x$, consecutive neighbors being joined by the edge
of the intervening face; by (2) every degree is at least $4$.
If $S=\{x\}$ separated $T$, each component of $T-S$ would contain a
neighbor of $x$, but the link cycle joins all neighbors of $x$ in
$T-S$, a contradiction.  If $S=\{x,y\}$ separated $T$, each
component of $T-S$ would likewise contain a neighbor of $x$ (else
$\{y\}$ would separate it), but the link cycle of $x$, with $y$
deleted if it lies on it, is a path joining all neighbors of $x$
in $T-S$, again a contradiction.  Thus $T$ is $3$-connected.
Now suppose $S=\{x,y,z\}$ separated $T$, with components $C_1$ and
$C_2$ of $T-S$ (note $|V(T)|=n+6\ge7$, since a triangulated disk
has $n\ge1$ interior vertices, so $4$-connectivity is not vacuous).
Each of $C_1,C_2$ contains a neighbor of each vertex of
$S$, for otherwise deleting the other two vertices of $S$ would
separate $C_1$ from $C_2$.  Fix $x\in S$.  If at most one of $y,z$
were a neighbor of $x$, the link cycle of $x$ with that vertex
deleted (if present) would be a path in $T-S$ joining a neighbor
of $x$ in $C_1$ to a neighbor of $x$ in $C_2$, a contradiction; hence
$y$ and $z$ are both neighbors of $x$, and applying this to each
vertex of $S$ shows that $S$ induces a triangle.  Moreover the
neighbors of $x$ in $C_1$ and in $C_2$ lie on different arcs of the
link cycle between $y$ and $z$, hence on opposite sides of the
triangle $S$ in the embedding, so $S$ is a separating (non-face)
triangle, contrary to what was just proved.  Therefore no set of
at most three vertices separates $T$, i.e.\ $T$ is $4$-connected.

(4) If $G$ were $3$-colorable, then by Mohar's theorem
\cite{mohar2006} all $4$-colorings of $G$ would form a single Kempe class,
and a $3$-coloring itself is non-full, so no class could be persistent.
If $G$ were $4$-critical, then by Feghali's theorem \cite{feghali2023} all
$4$-colorings of $G$ would again form a single Kempe class; but $T$ is
planar, hence $4$-colorable, and a $4$-coloring of $T$ restricts to a
non-full coloring of $G$ (the boundary omits the cone color), so again no
class could be persistent.

(5) For the sphere triangulation $T$ with $N=n+6$ vertices,
$\sum_{v}(6-\deg_T v)=12$ by Euler's formula.  The cone vertex contributes $1$,
each boundary vertex contributes $6-(\deg_G b_i+1)=5-\deg_G b_i$, and each
interior vertex contributes $6-\deg_G u$.

(6) This is Corollary~\ref{cor:tutte-consequence} applied to $C$;
every member of $C$ is sealed.  The only external input is Tutte's
$\lambda$-circuit theorem itself, cited in
Theorem~\ref{thm:tutte-circuit}; its translation to the present
setting is proved in Lemma~\ref{lem:tutte-translation}.
\end{proof}

\begin{remark}[Internally $6$-connected is not forced]
\label{rem:internally-six-connected}
Theorem~\ref{thm:minimal-example} gives $4$-connectivity of $T$,
not the internally $6$-connected condition (minimum degree at least $5$ and no
separating cycle of length at most $5$ with at least two vertices on each
side) familiar from reducibility theory.  Tilley tested internally
$6$-connected triangulations for $D$-resolvability \cite{tilley2017}
because a smallest counterexample to the four-color theorem has that form
\cite{birkhoff1913}; it is not known that a smallest persistent example would.
Righi's $87$-vertex example \cite{righi2026} is internally
$6$-connected (Remark~\ref{rem:righi-examples}), but it is not
known to be smallest, so this does not settle the point.  The
gap between what is forced and internal $6$-connectivity is exactly the
possible presence of interior vertices of degree $4$ and of separating
$4$- or $5$-cycles in $T$.  These are also the configurations at which
Kempe-locking phenomena occur \cite{tilley2018,tilley2017agraph}; we do not
claim that a smallest example must contain them, only that the reductions
above do not exclude them.
\end{remark}

\begin{proposition}[Degree-four alternative]
\label{prop:degree-four-locking}
Let $G$ be a triangulated pentagonal disk with induced boundary,
let $u$ be an interior vertex of degree $4$ with neighbor cycle
$x_1x_2x_3x_4$ (the link of $u$), and assume neither diagonal
$x_1x_3$ nor $x_2x_4$ is an edge of $G$.  Let $G_1,G_2$ be obtained
by deleting $u$ and adding the diagonal $x_1x_3$, respectively
$x_2x_4$, embedded in the quadrilateral hole.  Each $G_i$ is a
near-triangulation with pentagonal outer face; it is a triangulated
pentagonal disk with induced boundary unless the added diagonal is
a boundary chord, in which case persistence for $G_i$ is understood
relative to $B$ in the sense of Definition~\ref{def:kempe} (and
then Proposition~\ref{prop:induced-boundary} applies).  For any proper $4$-coloring $c$ of $G$,
the colors on $x_1,x_2,x_3,x_4$ use only the three colors different from
$c(u)$.  If they use all three colors, exactly one opposite pair has equal
colors, and $c|_{G-u}$ is a proper coloring of exactly one of $G_1,G_2$.
If the pattern is alternating, $c(x_1)=c(x_3)$ and $c(x_2)=c(x_4)$, then
$c|_{G-u}$ is a proper coloring of neither $G_1$ nor $G_2$, and $u$ joins
$x_1$ to $x_3$ in one bichromatic component and $x_2$ to $x_4$ in another.
\end{proposition}

\begin{proof}
The restriction $c|_{G-u}$ is proper for $G_1$ if and only if
$c(x_1)\ne c(x_3)$, and for $G_2$ if and only if $c(x_2)\ne c(x_4)$.  A
proper coloring of the $4$-cycle $x_1x_2x_3x_4$ with three colors either is
alternating with two colors, in which case both opposite pairs agree, or
uses all three colors, in which case exactly one opposite pair agrees (a
repeated color must occur at opposite vertices, and two agreeing opposite
pairs would use only two colors).  Both opposite pairs cannot disagree,
since that would require four distinct colors.  In the alternating case,
say the colors are $a,b,a,b$ and $c(u)=e$; then $x_1,u,x_3$ lie in one
$\{a,e\}$-component and $x_2,u,x_4$ in one $\{b,e\}$-component.
\end{proof}

The word ``locking'' in this context refers to the phenomenon studied
by Tilley \cite{tilley2018,tilley2017agraph}; Proposition~%
\ref{prop:degree-four-locking} itself is only the elementary
color-pattern alternative above and is not a result of Tilley's.
It is the point at which the proof
of Lemma~\ref{lem:triangle-plug} breaks down for boundary length $4$: an
exchange component in $G-u$ can lift to a component in $G$ that also
contains the opposite pair, because $u$ connects the two pairs.  In general,
for a plug with boundary cycle of length $k$, the state that matters is not
only the boundary color word but also, for each color pair, the partition
of the boundary vertices induced by bichromatic connection through the plug.
For $k=3$ this partition is forced, which is why
Lemma~\ref{lem:triangle-plug} holds; for $k\ge4$ it is not.

\begin{remark}[What is not proved: degree-four and $4$-cycle reductions]
\label{rem:degree-four-locking}
We do \emph{not} claim a reduction at interior vertices of degree $4$ or at
separating $4$-cycles.  Computationally (exhaustive check over the $591$ chord-free types
with $n\le5$, each interior degree-$4$ vertex and each diagonal
separately; see Appendix~\ref{app:computation} for the status of
such computations), deleting a degree-$4$
vertex and adding a diagonal changes the maximum full-coloring ratio in
both directions: among $1071$ valid instances the maximum ratio of
the reduced graph was larger in $306$, smaller in $344$, and equal
in $421$; among $297$
instances where both diagonals were valid, in $84$ cases both reductions
lowered the maximum ratio.  So no monotonicity of the full-coloring ratio
is available, and the analogous capping of a separating $4$-cycle plug by
a cone vertex does not preserve the number of Kempe classes or the maximum
full-coloring ratio in computed examples.  These are computational
observations, not theorems; the code has not been formally verified.
\end{remark}

\begin{question}[Heredity at degree four]
\label{q:degree-four-heredity}
If a triangulated pentagonal disk $G$ with induced boundary has a
persistent class and $u$ is an interior vertex of degree $4$
as in Proposition~\ref{prop:degree-four-locking}, must at least one of
$G_1,G_2$ have a persistent class relative to $B$?  Similarly, is
the existence of a persistent class preserved under capping a
separating $4$- or $5$-cycle plug (replacing the plug interior by a
single vertex joined to the cycle)?  Both are open; if the computation in
Remark~\ref{rem:degree-four-locking} is correct, a proof cannot
proceed through monotonicity of the full-coloring ratio.
\end{question}

\section{Boundary fibers: FK-C and joint types}
\label{sec:boundary-fibers}

We now study a single Kempe class $C$ and the distribution of its boundary
words.  Two different levels of generality occur, and we keep them separate.
The fiber relation FK-C, the joint-type description, the exact identities,
and qualitative sector purity are proved for near-triangulations
(Definition~\ref{def:disk-graphs}): pentagonal outer face, every
other face a triangle, boundary chords allowed, $n=0$ allowed.
The side equality and the involution $\sigma_i$ in
Sections~\ref{subsec:side-equality}--\ref{subsec:sigma-involution} need no
triangulation and hold for any disk graph with pentagonal boundary
cycle (embedded in a disk, boundary contains the cycle
$b_0b_1b_2b_3b_4b_0$, chords allowed); the
boundary cycle edges are essential, since the proofs use them to
join specified boundary positions in a bichromatic subgraph, and the
disk embedding is essential for the separation argument.  The
absolute bound $Y_A\ge8$ in Section~\ref{subsec:ya-bound} returns to
near-triangulations.  The quantitative
form of sector purity is false in both forms; it is stated as
Conjecture~\ref{conj:quantitative-purity} and discussed again in Section~\ref{sec:limitations}.
Statements below repeat their hypotheses so that the level of
generality is visible in each statement.

\subsection{Boundary fibers and the relation FK-C}
\label{subsec:fkc}

Let $G$ be a near-triangulation with pentagonal outer face and let $C$ be a
Kempe class of $G$.  The group $S_4$ of global color permutations preserves $C$:
a transposition is realized by exchanging successively all components of the
corresponding bichromatic subgraph.  It acts transitively on the full
boundary words of a given type and on the non-full boundary words with a
given singleton position (Section~\ref{sec:preliminaries}), so the following per-word
fiber sizes are independent of the chosen word of the given type or
singleton position.  They depend on $C$, which is suppressed in the
notation.

\begin{definition}[Boundary fibers]
\label{def:boundary-fibers}
For $i\in\mathbb{Z}_5$, let $q_i$ be the number of colorings in $C$ with a
given full boundary word whose repeated color is in positions $\{i,i+2\}$
(type $i$; apex $i+1$), and let $t_j$ be the number of colorings in $C$
with a given non-full boundary word whose singleton color is in position
$j$.  Thus $q_i,t_j$ are nonnegative integers, the number
$N_{\mathrm{full}}$ of full colorings
in $C$ is $24\sum_i q_i$, and the number $N_{\mathrm{nf}}$ of
non-full colorings is $24\sum_j t_j$.  We use $N_{\mathrm{full}}$
throughout for this count; $N_{\mathrm{full}}(S)$ in
Section~\ref{subsec:joint-types}, with a signature argument, is a
different quantity.
\end{definition}

\begin{theorem}[FK-C]
\label{thm:fkc}
Let $G$ be a near-triangulation with pentagonal outer face (boundary chords
allowed, $n=0$ allowed) and let $C$ be a Kempe class of $G$, with
fiber sizes $q_i,t_j$ as in Definition~\ref{def:boundary-fibers}.
Then there are unique integers
$\alpha,\beta_0,\dots,\beta_4$ such that, with indices modulo $5$,
\begin{equation}
  q_i=\alpha+\beta_i,\qquad
  t_j=\alpha+\beta_{j+1}+\beta_{j+2}.
  \label{eq:fkc}
\end{equation}
The $\gamma_i=\beta_i+\alpha/2$ below may be half-integers when
$\alpha$ is odd; $\alpha,\beta_i$ are integers.  Equivalently,
writing $\gamma_i=\beta_i+\alpha/2$,
\begin{equation}
  q_i=\frac{\alpha}{2}+\gamma_i,\qquad
  t_j=\gamma_{j+1}+\gamma_{j+2}.
  \label{eq:fkc-gamma}
\end{equation}
\end{theorem}

The proof refines the signature decomposition of Dvo\v{r}\'ak and
Lidick\'y \cite{dvorak-lidicky2022} from all colorings to a single Kempe
class.  The signature, the compatibility relation, and the independence of
extension counts from the compatible boundary pattern are theirs; what is
new here is (a) the region-addition lemma
(Lemma~\ref{lem:region-addition}) showing that the chain swap in their
argument is a sequence of Kempe exchanges and therefore preserves each
Kempe class, so that the decomposition holds class by class, and (b) the
four-pattern argument deriving \eqref{eq:fkc} from the decomposition.
We make no claim that the resulting fiber relation was previously unknown in
some equivalent form; see Remark~\ref{rem:fkc-attribution}.

First we record the linear algebra.  Let
$L\subset\mathbb{R}^{10}$ be the set of $(q,t)$ of the form \eqref{eq:fkc}
with real $\alpha,\beta$.  The map $(\alpha,\beta)\mapsto(q,t)$ is
injective: if $q=0$ then $\beta_i=-\alpha$ for all $i$, and then
$t_j=-\alpha$ for all $j$, so $\alpha=0$.  Hence $\dim L=6$.  Moreover
$(q,t)\in L$ if and only if
\begin{equation}
  t_j-t_{j+1}=q_{j+1}-q_{j+3}\qquad(j\in\mathbb{Z}_5).
  \label{eq:fk-relations}
\end{equation}
Indeed \eqref{eq:fkc} implies \eqref{eq:fk-relations} directly, and
conversely, under \eqref{eq:fk-relations} the quantity
$\alpha_j:=q_{j+1}+q_{j+2}-t_j$ is independent of $j$, since
$\alpha_{j+1}-\alpha_j=q_{j+3}-q_{j+1}-t_{j+1}+t_j=0$ is
\eqref{eq:fk-relations} at $j$; taking $\alpha=\alpha_j$ and
$\beta_i=q_i-\alpha$ gives \eqref{eq:fkc}.  Note that $L$ is spanned by
the discrete-partition state $q=t=1$ ($\alpha=1$, $\beta=0$) and the five
diagonal-pair states $q=e_i$, $t_j=1\iff j\in\{i-1,i-2\}$ ($\alpha=0$,
$\beta=e_i$); this is the form in which the relation appears for the total
extension counts of all colorings.

Identify the colors with $\mathbb{F}_2^2=\{0,1,2,3\}$, addition being xor,
so $1+2=3$.  The argument below includes the case $n=0$ (the fan
triangulation, with boundary chords): no assumption $n\ge1$ is made.
Let $H$ be the dual
graph: vertices are the faces of $G$, with $v_\infty$ the vertex for the
outer face, and edges cross the edges of $G$.  Every vertex other than
$v_\infty$ has degree $3$, and $v_\infty$ has degree $5$, its incident
half-edges corresponding in cyclic order to the boundary edges
$b_ib_{i+1}$, $i\in\mathbb{Z}_5$.

For a proper coloring $c$ and an edge $e=uv$ of $G$, the \emph{Tait label}
is $\mathrm{lab}(e)=c(u)+c(v)\in\{1,2,3\}$ (not $\varphi$, which is
the boundary rotation of Section~\ref{sec:coverings}).  On each triangular face the three
labels are $1,2,3$, so $\mathrm{lab}$ is a proper $3$-edge-coloring of
$H-v_\infty$.  The \emph{boundary differences} are
$\psi_i=c(b_i)+c(b_{i+1})\in\{1,2,3\}$.  They satisfy
$\sum_i\psi_i=0$ in $\mathbb{F}_2^2$, and $\psi$ determines the boundary
word up to translation of all colors by a constant: the four translates
have the same type, respectively the same singleton position.  A pattern
$\psi\in\{1,2,3\}^5$ with $\sum_i\psi_i=0$ is called \emph{valid}; valid
patterns are exactly those in which the value counts are $(3,1,1)$ in some
order, since $\sum_i\psi_i=0$ if and only if the three counts have the same
parity, and they sum to $5$.  There are $60$ valid patterns, $30$ full and
$30$ non-full.  The majority value of $\psi$ occurs in positions
$\{i-1,i,i+2\}$ for a full word of apex $i$ (in the notation of
\eqref{eq:apex-word}, $\psi$ at positions $i-1,\dots,i+3$ is
$(x,x,y,x,z)$ where $x=r+a$, $y=r+b$, $z=r+d$), and in three consecutive
positions for a non-full word; this distinguishes the two cases.

\begin{definition}[Signature]
\label{def:signature}
Let $G$ be a near-triangulation, $H$ its dual graph as above, and
fix $k\in\{1,2,3\}$, the \emph{excluded label}.  For a coloring $c$
of $G$, delete
$v_\infty$ from the subgraph of $H$ formed by the edges whose Tait label is
different from $k$.  The remaining components are paths and cycles; each
path joins two half-edges at $v_\infty$, i.e.\ two boundary positions, and
these pairs form a noncrossing matching on $\mathbb{Z}_5$, since the paths
are disjoint arcs in the disk.  Each pair $\{a_1,a_2\}$ carries a sign
$s\in\{+1,-1\}$: if the corresponding path has $m$ vertices, then
$s=-1$ if $m$ is even and $s=+1$ if $m$ is odd; equivalently, the
cycle formed by the path together with $v_\infty$, which has length
$m+1$ (a $2$-cycle of parallel edges when $m=1$), has odd length
exactly when $s=-1$.  The matching
with its signs is the \emph{signature} $S_k(c)$ of $c$ for the excluded
label $k$.  A valid pattern $\psi$ is \emph{compatible} with a signature
$S$ (for the same $k$) if $\psi_i=k$ exactly at the unmatched positions,
and for each pair $\{a_1,a_2\}$ with sign $s$,
$\psi_{a_1}=\psi_{a_2}$ if and only if $s=-1$.
\end{definition}

This is the $d=5$ case of the signature of \cite{dvorak-lidicky2022}, up to
the sign convention.

The signature of a coloring is compatible with its own boundary pattern.
Indeed, the unmatched positions are exactly those with $\psi_i=k$:
a boundary edge lies in the subgraph of labels different from $k$
exactly when its label $\psi_i$ is different from $k$, and those are
the matched positions.  For a pair $\{a_1,a_2\}$ whose path has $m$
vertices: if $m=1$, the two boundary edges at that dual vertex have
distinct labels, so $\psi_{a_1}\ne\psi_{a_2}$.  If $m\ge2$, the
$m-1$ internal edges of the path alternate between the two labels
different from $k$ (each interior dual vertex is incident with
labels $1,2,3$, and the path uses the two labels different from
$k$), and at each endpoint vertex $\psi$ at that end is the label
different from $k$ other than the adjacent internal edge label,
since the three labels at the vertex are distinct.  The first and
last internal edge labels agree exactly when $m-1$ is odd, i.e.\ when $m$ is even, and hence $\psi_{a_1}=\psi_{a_2}$ if and only if
$m$ is even.  By the sign convention of
Definition~\ref{def:signature} this is if and only if $s=-1$, as
compatibility requires.

\begin{lemma}[Region addition]
\label{lem:region-addition}
Let $G$ be a near-triangulation, fix the excluded label $k$, and
consider a signature pair with corresponding cycle
$\mathcal{Z}\subset H$ (not $\Gamma$, which is the boundary-word
graph).  Interchanging the two labels different from $k$ on the
edges of $\mathcal{Z}$ corresponds, on the primal graph $G$, to adding $k$ to
the colors of all vertices in a region $R$ bounded by $\mathcal{Z}$.  In
particular this operation is a sequence of Kempe exchanges and preserves
every Kempe class.
\end{lemma}

\begin{proof}
$\mathcal{Z}$ is a simple closed curve on the sphere (a $2$-cycle if there are
multiple edges), and it separates the faces of $H$, i.e.\ the vertices of
$G$, into two sets; let $R$ be one of them.  The edges of $G$ between $R$
and its complement are exactly those dual to the edges of $\mathcal{Z}$, and
their Tait labels are the two labels different from $k$.  Adding $k$ to
every color in $R$ interchanges these two labels on the cut (for example,
for $k=3$: $1+3=2$ and $2+3=1$) and leaves all other Tait labels unchanged:
an edge with both ends in $R$ or both outside keeps its label, since both
endpoint colors change by the same amount or not at all.  The result is
still a proper coloring, as cut edges still have nonzero label.

It remains to see that adding $k$ on $R$ is a sequence of Kempe exchanges.
The color pairs $\{x,x+k\}$, $x\in\mathbb{F}_2^2$, are two pairs; two
colors in the same pair differ by $0$ or $k$.  A cut edge has endpoints
differing by a label different from $k$ and from $0$, so no
$\{x,x+k\}$-component crosses the cut.  Hence $R$ is a union of
$\{x,x+k\}$-components for the two pairs, and adding $k$ on $R$ is the
composition of the exchanges of those components contained in $R$.
\end{proof}

\begin{corollary}[Signature decomposition of a single class]
\label{cor:class-signature-decomposition}
Let $G$ be a near-triangulation, fix $k$, and let $C$ be a Kempe
class of $G$.  For each signature $S$, the number
\[
  Y_{C,k,S}(\psi)=\#\{c\in C : S_k(c)=S,\ \psi(c)=\psi\}
\]
is the same for every valid pattern $\psi$ compatible with $S$ (and
is $0$ if there is no such $\psi$); denote the common value by
$Y_{C,k,S}$.  Consequently, with
$n_C(\psi)=\#\{c\in C:\psi(c)=\psi\}$,
\begin{equation}
  n_C(\psi)=\sum_{S\ \mathrm{compatible\ with}\ \psi} Y_{C,k,S},
  \qquad Y_{C,k,S}\ge0.
  \label{eq:signature-decomposition}
\end{equation}
The numbers $Y_{C,k,S}$ do not depend on the choice of the excluded
label $k$: the linear automorphisms of $\mathbb{F}_2^2$ permute
$\{1,2,3\}$, act on colorings by global color permutations fixing
the color $0$ (hence preserve $C$), and carry the signature for $k$
to the signature for the image label, preserving the matching and
the signs, and compatible patterns to compatible patterns.  We
therefore write $Y_S$ for $Y_{C,k,S}$; it still depends on the
class $C$, which is fixed in each application.
\end{corollary}

\begin{proof}
Let $\psi,\psi'$ be valid patterns compatible with $S$.  At unmatched
positions both equal $k$.  At each pair $\{a_1,a_2\}$, compatibility forces
$\psi$ and $\psi'$ either to agree on the pair or to differ by
interchanging the two labels different from $k$ at both positions.  Given
$c\in C$ with $S_k(c)=S$ and $\psi(c)=\psi$, apply
Lemma~\ref{lem:region-addition} to each pair where $\psi$ and $\psi'$
differ: this interchanges the two labels on the corresponding cycle
$\mathcal{Z}$, hence interchanges $\psi_{a_1}$ and $\psi_{a_2}$ and leaves the
other boundary differences unchanged.  The set of edges of $H$ whose label
is different from $k$ is unchanged, so the signature is still $S$; by the
lemma the new coloring $c'$ lies in $C$, and $\psi(c')=\psi'$.  The
operation is an involution, giving the required bijection.  Equation
\eqref{eq:signature-decomposition} follows by counting the members of $C$
with $\psi(c)=\psi$ according to their signature; signatures with no
compatible valid pattern do not occur, since $\psi(c)$ is valid and
compatible with $S_k(c)$.
\end{proof}

In particular the boundary state $n_C$ of a single class lies in the
coloring count cone $B_5$ of \cite{dvorak-lidicky2022}; this is the
refinement of their decomposition for all colorings to one Kempe class,
and it is exactly the point where Lemma~\ref{lem:region-addition} is used.

\begin{proof}[Proof of Theorem~\ref{thm:fkc}]
By the discussion after Definition~\ref{def:boundary-fibers} it suffices to
prove the relations \eqref{eq:fk-relations}.  Take $k=3$ and consider the
four valid patterns (positions $0,\dots,4$)
\[
\begin{aligned}
\psi^A&=(1,1,1,2,3), &&\text{singleton }4,\\
\psi^B&=(1,1,2,1,3), &&\text{full type }0,\\
\psi^C&=(1,2,1,1,3), &&\text{full type }2,\\
\psi^D&=(1,2,2,2,3), &&\text{singleton }0,
\end{aligned}
\]
as is seen by reconstructing boundary words, e.g.\
$\psi^B$ gives $(0,1,0,2,3)$ up to translation, with repeated positions
$\{0,2\}$, and $\psi^A$ gives $(0,1,0,1,3)$, with singleton position $4$.
Since $\psi$ determines the boundary word up to the four translations, all
of the same type or singleton position,
\begin{equation}
  n_C(\psi^A)=4t_4,\quad n_C(\psi^B)=4q_0,\quad
  n_C(\psi^C)=4q_2,\quad n_C(\psi^D)=4t_0.
  \label{eq:four-pattern-counts}
\end{equation}

We claim that for every signature $S$,
\begin{equation}
  \mathbf{1}_{S\sim\psi^A}-\mathbf{1}_{S\sim\psi^B}
  +\mathbf{1}_{S\sim\psi^C}-\mathbf{1}_{S\sim\psi^D}=0,
  \label{eq:four-pattern-signs}
\end{equation}
where $\sim$ denotes compatibility.  All four patterns have $\psi_4=3$ and
$\psi_0,\dots,\psi_3\in\{1,2\}$, so a compatible signature must leave
position $4$ unmatched and match $\{0,1,2,3\}$ completely.  The noncrossing
complete matchings are $\{(0,1),(2,3)\}$ and $\{(0,3),(1,2)\}$; the matching
$\{(0,2),(1,3)\}$ crosses.  If $S$ does not match $\{0,1,2,3\}$
completely, it is compatible with none of the four patterns and
\eqref{eq:four-pattern-signs} is clear.

For the matching $\{(0,1),(2,3)\}$, the equality pattern
$(\psi_0=\psi_1,\ \psi_2=\psi_3)$ is $(\mathrm{T},\mathrm{F})$ for both
$\psi^A$ and $\psi^B$, and $(\mathrm{F},\mathrm{T})$ for both $\psi^C$ and
$\psi^D$; hence compatibility with $\psi^A$ is equivalent to compatibility
with $\psi^B$, and compatibility with $\psi^C$ to that with $\psi^D$,
whatever the signs are.  For the matching $\{(0,3),(1,2)\}$, the equality
pattern $(\psi_0=\psi_3,\ \psi_1=\psi_2)$ is $(\mathrm{F},\mathrm{T})$ for
both $\psi^A$ and $\psi^D$, and $(\mathrm{T},\mathrm{F})$ for both
$\psi^B$ and $\psi^C$; hence compatibility with $\psi^A$ is equivalent to
that with $\psi^D$, and with $\psi^B$ to that with $\psi^C$.  In both cases
the signed sum in \eqref{eq:four-pattern-signs} vanishes.

Summing \eqref{eq:four-pattern-signs} against $Y_S$ and using
\eqref{eq:signature-decomposition} and \eqref{eq:four-pattern-counts}
gives $t_4-q_0+q_2-t_0=0$.  Rotating the boundary labels and repeating the
argument gives $t_{r+4}-q_r+q_{r+2}-t_r=0$ for every $r\in\mathbb{Z}_5$,
which is \eqref{eq:fk-relations}.  Hence $(q,t)\in L$, and
$\alpha,\beta_i$ can be taken integral since $q_i,t_j$ are integers.
\end{proof}

\begin{remark}[Attribution and novelty]
\label{rem:fkc-attribution}
The signature decomposition itself is due to Dvo\v{r}\'ak and Lidick\'y
\cite{dvorak-lidicky2022}: the definition of signature and compatibility,
and the fact that the number of extensions with a given signature is
independent of the compatible boundary pattern, are theirs.  The
contribution claimed here is limited to the refinement to a single
Kempe class via Lemma~\ref{lem:region-addition} and the derivation of
\eqref{eq:fkc} by the four-pattern argument; see the attribution
paragraph in Section~\ref{sec:introduction}.
\end{remark}

\begin{question}[FK-C for general disk graphs]
\label{q:fkc-general-disk}
Does \eqref{eq:fkc} hold for every graph embedded in a disk with pentagonal
boundary, without the triangulation hypothesis?  This is open.  For a
general disk graph the dual vertices need not have degree $3$, the chains
of Definition~\ref{def:signature} become general Eulerian subgraphs, and
an exploratory computation with the resulting generalized signatures,
not reproduced or documented in this paper and therefore not relied
on here, has suggested that their span alone may not imply
\eqref{eq:fkc}: realizability conditions, or a gadget reducing to the
triangulated case while preserving the class boundary state up to a
constant factor, might be needed.  No counterexample to the relation
is claimed.
\end{question}

Two consequences of \eqref{eq:fkc-gamma} are worth recording.  The class
$C$ is persistent if and only if $t_j=0$ for all $j$, in which case
$\gamma_{j+1}+\gamma_{j+2}=0$ for all $j$ forces $\gamma=0$ and
$q_i=\alpha/2$ is independent of $i$.  We also define the \emph{defect}
\begin{equation}
  D=2\sum_i\gamma_i-\alpha
   =\frac{2}{5}\Bigl(3\sum_j t_j-\sum_i q_i\Bigr)
   =\frac{3N_{\mathrm{nf}}-N_{\mathrm{full}}}{60},
  \label{eq:defect}
\end{equation}
where $N_{\mathrm{full}}=24\sum_i q_i$ and
$N_{\mathrm{nf}}=24\sum_j t_j$ as in
Definition~\ref{def:boundary-fibers}; the
last two equalities follow from \eqref{eq:fkc-gamma}.  The defect is the
quantity appearing in the gap conjecture of Section~\ref{sec:gap}; $D$ can be
negative, by Remark~\ref{rem:vazirani-counterexample}.

\subsection{Signature types, joint types, and exit degree}
\label{subsec:joint-types}

We keep the near-triangulation hypothesis and the notation $Y_S$ of
Corollary~\ref{cor:class-signature-decomposition}, for a fixed
Kempe class $C$.  A signature has $0$,
$1$, or $2$ pairs.  A single pair is \emph{adjacent} or \emph{diagonal}
according as its positions are at distance $1$ or $2$ on the $5$-cycle.  A
double matching (one unmatched position) is of type $A$ if both pairs are
adjacent, and of type $B$ if one pair is adjacent and the other diagonal;
these are the only possibilities for a noncrossing matching.  For a
signature $S$ let $N_{\mathrm{full}}(S)$ and $N_{\mathrm{nf}}(S)$ be the
numbers of compatible valid patterns that are full, respectively non-full,
and put
\[
  D_S=\frac{3N_{\mathrm{nf}}(S)-N_{\mathrm{full}}(S)}{60},
\]
so that $D=\sum_S Y_S D_S$ by \eqref{eq:defect} and
\eqref{eq:signature-decomposition}.

\begin{lemma}[Signature types]
\label{lem:signature-types}
For a fixed excluded label $k$, the signatures (in the sense of
Definition~\ref{def:signature}) with a compatible valid pattern,
and their counts, are
exactly those in the following table.  All other signatures have
$Y_S=0$.
\[
\begin{array}{lccc}
\toprule
\text{type} & N_{\mathrm{full}}(S) & N_{\mathrm{nf}}(S) & D_S\\
\midrule
\text{single adjacent},\ s=+1 & 0 & 2 & \phantom{-}1/10\\
\text{single diagonal},\ s=+1 & 2 & 0 & -1/30\\
\text{double }A,\ \text{mixed signs} & 2 & 2 & \phantom{-}1/15\\
\text{double }B,\ \text{diagonal sign }-1 & 4 & 0 & -1/15\\
\text{double }B,\ \text{diagonal sign }+1 & 0 & 4 & \phantom{-}1/5\\
\bottomrule
\end{array}
\]
In particular $D_S<0$ exactly for the \emph{negative signatures}: single
diagonal signatures and double $B$ signatures with diagonal sign $-1$.
\end{lemma}

\begin{proof}
Let $k$ be the excluded label.  Unmatched positions have $\psi_i=k$, and
matched positions have $\psi_i\ne k$.  A valid pattern has value counts
$(3,1,1)$.

If there are no pairs, $\psi_i=k$ for all $i$, which is not valid.  If there
is a single pair, the three unmatched positions give $k$ count $3$, so $k$
is the majority value and the two matched positions carry the two minority
values, one each; in particular they are unequal, so $s=+1$ by
compatibility, and there are $2$ compatible patterns (the two orders of the
minority values).  The majority positions are the complement of the pair:
if the pair is adjacent, the majority positions are three consecutive
positions and the pattern is non-full; if the pair is diagonal, the
majority positions have the full pattern $\{i-1,i,i+2\}$ and the pattern is
full.  This gives the first two rows.

If there are two pairs, the single unmatched position gives $k$ count $1$,
so $k$ is a minority value and the other two values have counts $3$ and $1$
on the four matched positions.  An equal pair contributes $2$ to one count
and an unequal pair contributes $1$ to each; to obtain counts $3$ and $1$
exactly one pair must be equal and the other unequal, i.e.\ the signs are
mixed, the equal pair being the one with sign $-1$.  The compatible
patterns are then determined by the value on the equal pair ($2$ choices,
either label different from $k$; this becomes the majority value) and the
order of the two values on the unequal pair ($2$ choices), giving $4$
patterns.  The majority positions are the equal pair together with the one
position of the unequal pair carrying the majority value.  Rotating so the
unmatched position is $4$: for type $A$, with pairs $\{(0,1),(2,3)\}$, the
majority position sets are $\{0,1,2\}$, $\{0,1,3\}$, $\{0,2,3\}$,
$\{1,2,3\}$, of which the middle two are full patterns and the outer two
are three consecutive positions, so $2$ patterns are full and $2$ non-full.
For type $B$, with pairs $\{(0,3),(1,2)\}$, if the diagonal pair
$\{0,3\}$ is the equal pair the majority sets are $\{0,1,3\}$ and
$\{0,2,3\}$, both full; if the adjacent pair $\{1,2\}$ is the equal pair
the majority sets are $\{0,1,2\}$ and $\{1,2,3\}$, both non-full.  This
gives the last three rows.
\end{proof}

Define the type sums
\begin{equation}
\begin{aligned}
  N_s&=\sum_{\text{single diagonal}} Y_S, &
  N_b&=\sum_{\text{double }B,\ \mathrm{diag}-} Y_S, &
  Y_A&=\sum_{\text{double }A} Y_S,\\
  P_a&=\sum_{\text{single adjacent}} Y_S, &
  P_b&=\sum_{\text{double }B,\ \mathrm{diag}+} Y_S,
\end{aligned}
\label{eq:type-sums}
\end{equation}
the sums being over all signatures $S$ of the given type (for any fixed
$k$; by Corollary~\ref{cor:class-signature-decomposition} the result is
independent of $k$).  By Lemma~\ref{lem:signature-types} only the listed
types contribute, and
\begin{equation}
  D_{\mathrm{neg}}:=-\frac{N_s}{30}-\frac{N_b}{15},
  \qquad
  D_{\mathrm{pos}}:=\frac{P_a}{10}+\frac{Y_A}{15}+\frac{P_b}{5},
  \qquad D=D_{\mathrm{pos}}+D_{\mathrm{neg}},
  \label{eq:defect-decomposition}
\end{equation}
where $D_{\mathrm{neg}}$ is the total contribution of the negative
signatures to $D$ and $D_{\mathrm{pos}}$ that of the positive ones.

We next relate signatures to the exit behavior of full colorings.
The exit degree is defined for a full coloring of any graph
containing the boundary cycle $B$; its identification with joint
signature types in Lemma~\ref{lem:joint-exit} uses the
near-triangulation hypothesis.  For a
full coloring with apex $i$ and boundary word $(r,a,r,b,d)$ as in
\eqref{eq:apex-word}, say $\{a,b\}$ is \emph{connected} if $b_i$ and
$b_{i+2}$ lie in the same component of the $\{a,b\}$-subgraph, and
\emph{separated} otherwise; similarly $\{a,d\}$ refers to $b_i$ and
$b_{i+3}$.  The \emph{exit degree} $e(f)$ of the full coloring $f$ is
\begin{equation}
  e=2\bigl(\mathbf{1}[\{a,b\}\text{ separated}]
          +\mathbf{1}[\{a,d\}\text{ separated}]\bigr)\in\{0,2,4\}.
  \label{eq:exit-degree}
\end{equation}
Indeed, consider the six color pairs.  If $\{a,b\}$ is separated,
exchanging the $\{a,b\}$-component at $b_i$ or the one at $b_{i+2}$
each removes a color from the boundary, and these are the only
exchanges that can do so through the pair $\{a,b\}$ (interior
components do not meet the boundary, and if $\{a,b\}$ is connected
the unique boundary component contains both $a$ and $b$); the same
holds for $\{a,d\}$.  The pair $\{b,d\}$ is connected by the boundary
edge $b_{i+2}b_{i+3}$ and $\{r,a\}$ by the boundary edges through
$b_{i-1},b_i,b_{i+1}$, so exchanges in those pairs keep the boundary
full.  For $\{r,b\}$, the boundary positions are $b_{i-1},b_{i+1}$
(color $r$) and $b_{i+2}$ (color $b$), with $b_{i+1},b_{i+2}$ joined
by a boundary edge; exchanging either the component of $b_{i-1}$ or
the component of $b_{i+1},b_{i+2}$ (or the single component, if they
coincide) leaves both colors $r$ and $b$ on the boundary, and
similarly for $\{r,d\}$ with positions $b_{i-1},b_{i+3}$ joined by a
boundary edge and $b_{i+1}$ separate or not.  Thus $e(f)$ is the
number of Kempe exchanges from $f$ to a non-full coloring, and
$e(f)=0$ is the sealed (trapped) condition.  For a Kempe class $C$
let $\mathcal{F}_r$ be the \emph{set} of full colorings in $C$ with
exit degree $r\in\{0,2,4\}$ and $F_r=|\mathcal{F}_r|$ its
\emph{number}; the distinction between $F_r$ and $\mathcal{F}_r$ is
maintained throughout.  Thus
$N_{\mathrm{full}}=F_0+F_2+F_4$ and the number of exchanges between full and
non-full colorings in $C$, counted from the full side, is $2F_2+4F_4$.

For a full coloring of a near-triangulation, with $x=r+a$, $y=r+b$,
$z=r+d$ as above,
$\{x,y,z\}=\{1,2,3\}$ and $\psi$ at positions $i-1,\dots,i+3$ is
$(x,x,y,x,z)$; $x$ is the majority label and $y,z$ are the minority
labels, in this order ($y$ at position $i+1$, $z$ at position
$i+3$), which fixes the order in the joint type below.
For the excluded label $k=x$, the matched positions are the two minority
positions $i+1,i+3$, a diagonal pair, so the signature is single diagonal.
For a minority label, say $k=y$ or $k=z$, there are four matched positions
and the signature is double, of type $A$ or $B$.  The pair of types for
$k=y$ and $k=z$, in this order, is the \emph{joint type} of the coloring.

\begin{lemma}[Joint type and exit degree]
\label{lem:joint-exit}
Let $c$ be a full coloring of a near-triangulation, with apex $i$
and notation as above.
\begin{itemize}
\item For $k=y$, the matching is $A$, with pairs
  $\{(i-1,i),(i+2,i+3)\}$, if and only if $\{a,d\}$ is separated; it is
  $B$, with pairs $\{(i-1,i+3),(i,i+2)\}$, if and only if $\{a,d\}$ is
  connected.
\item For $k=z$, the matching is $A$, with pairs
  $\{(i-1,i),(i+1,i+2)\}$, if and only if $\{a,b\}$ is separated; it is
  $B$, with pairs $\{(i-1,i+2),(i,i+1)\}$, if and only if $\{a,b\}$ is
  connected.
\end{itemize}
Consequently the joint type determines the exit degree:
\[
  BB\iff e=0\ \text{(sealed)},\qquad
  AB\text{ or }BA\iff e=2,\qquad
  AA\iff e=4.
\]
\end{lemma}

\begin{proof}
By rotating indices we may take $i=1$, so the boundary word at positions
$0,\dots,4$ is $(r,a,r,b,d)$ and $\psi=(x,x,y,x,z)$.  We treat $k=y$; the
case $k=z$ is analogous and is indicated at the end.

The two color pairs with difference $y$ are $\{a,d\}$ and $\{r,b\}$, since
$a+d=y$ and $r+b=y$.  In the dual graph $H$, the signature chains for
$k=y$ are the components formed by the edges of label different from $y$.
Removing these chains (and $v_\infty$) from the disk leaves regions whose
boundary arcs contain the boundary vertices.  Internal cycle
components of the chains are closed curves in the interior of the
disk; removing them from a region creates holes but does not
disconnect the part of the region containing its boundary arc, by
the Jordan curve theorem, so which boundary vertices lie in a
common region is determined by the pairing of the boundary
positions $\{0,1,3,4\}$ alone.  A primal edge crossing a chain has
label different from $y$, while an edge dual to an edge of $H$ not
in a chain has label $y$.  By planar duality for the embedded dual
graph $H$ (whose faces are the vertices of $G$), two boundary
vertices in the same region are joined by a primal path all of
whose edges have label $y$: the region is a connected union of
faces of $H$ glued along non-chain edges, and adjacency of faces
along such an edge is exactly adjacency in $G$ by a label-$y$ edge.
Such a path stays inside one of the color pairs $\{a,d\}$,
$\{r,b\}$, the two pairs with difference $y$.  Conversely a path
using only label-$y$ edges cannot cross a chain, since a crossing
would occur on a primal edge dual to a chain edge, whose label is
different from $y$; so its endpoints lie in the same region.

For the $B$ pairing $\{(0,4),(1,3)\}$ the regions contain the boundary
vertices $\{0\}$, $\{2,3\}$, and $\{1,4\}$ respectively: the central region
contains positions $1$ and $4$, which carry colors $a$ and $d$, so
$\{a,d\}$ is connected, while $0$ is separated from $\{2,3\}$, so
$\{r,b\}$ is separated.  For the $A$ pairing $\{(0,1),(3,4)\}$ the regions
contain $\{1\}$, $\{4\}$, and $\{0,2,3\}$: now $1$ and $4$ lie in
different regions, so $\{a,d\}$ is separated, and $\{r,b\}$ is connected.
Thus exactly one of the complementary pairs $\{a,d\}$, $\{r,b\}$ is
connected, and $B$ corresponds to $\{a,d\}$ connected, $A$ to $\{a,d\}$
separated.

For $k=z$ the color pairs with difference $z$ are $\{a,b\}$ and $\{r,d\}$,
the matched positions are $\{0,1,2,3\}$, the $B$ pairing
$\{(0,3),(1,2)\}$ has a central region containing positions $1$ and $3$
(colors $a$ and $b$), and the $A$ pairing $\{(0,1),(2,3)\}$ separates them.
The conclusion about $e$ follows from \eqref{eq:exit-degree}.
\end{proof}

In particular, if $S_i$ is the number of sealed colorings in $C$
with apex $i$ (the notation of Section~\ref{subsec:side-equality};
unnormalized), then the total number of full colorings in $C$ with
apex $i$ is $24q_{i-1}$, since apex $i$ is type $i-1$, and
$S_i\le24q_{i-1}=24(\alpha/2+\gamma_{i-1})$ by
\eqref{eq:fkc-gamma}.  There is no identity relating $S_i$ to $\alpha$ and
$\gamma$ in general: $\alpha$ can be negative while $S_i\ge0$, and in
computed equality cases for the gap phenomenon $S_i$ is positive also
outside the support of $\gamma$.  The sealed distribution is genuinely
additional data beyond the boundary fibers.

\subsection{Exact identities}
\label{subsec:identities}

Fix a near-triangulation and a Kempe class $C$.  Let
$A_{\mathrm{nf}}$ and $B_{\mathrm{nf}}$ denote the total numbers of
$A$-type, respectively $B$-type, minority incidences of non-full colorings
in $C$ (not to be confused with the sets $\mathcal{A}_i,\mathcal{B}_i$
of Section~\ref{subsec:side-equality}): each non-full coloring has two minority labels, and for each of
them its signature is double, of type $A$ or $B$ (and by
Lemma~\ref{lem:signature-types} a $B$ incidence of a non-full coloring has
diagonal sign $+1$).  Define the \emph{CHARGE slack} by
\[
  \mathrm{slack}=F_2+4F_4-2F_0.
\]
The name refers to the unproved inequality $\mathrm{slack}\ge0$ of
Section~\ref{sec:gap}; no sign for $\mathrm{slack}$ is asserted here.

\begin{proposition}[Exact identities]
\label{prop:signature-identities}
For a Kempe class $C$ of a near-triangulation with pentagonal outer face,
with the notation above,
\begin{align}
  12N_b &= 2F_0+F_2, \label{eq:id-nb}\\
  6N_s &= N_{\mathrm{full}}, \qquad 6P_a=N_{\mathrm{nf}}, \label{eq:id-ns-pa}\\
  N_{\mathrm{full}}&=2N_s+4N_b+2Y_A=6N_b+3Y_A, \label{eq:id-full}\\
  N_{\mathrm{nf}}&=2P_a+4P_b+2Y_A=6P_b+3Y_A, \label{eq:id-nf}\\
  12Y_A&=2F_4+F_2+A_{\mathrm{nf}}, \qquad
  A_{\mathrm{nf}}=F_2+2F_4, \label{eq:id-ya}\\
  Y_A&=\frac{F_2+2F_4}{6}, \label{eq:id-ya-exit}\\
  12P_b&=B_{\mathrm{nf}}, \qquad
  A_{\mathrm{nf}}+B_{\mathrm{nf}}=2N_{\mathrm{nf}}, \label{eq:id-pb}\\
  \mathrm{slack}&=12(Y_A-N_b)=120D-36P_b, \label{eq:id-slack}\\
  |D_{\mathrm{neg}}|&=\frac{N_s}{30}+\frac{N_b}{15}
   =\frac{3F_0+2F_2+F_4}{180}. \label{eq:id-dneg}
\end{align}
In particular the number of exchanges between full and non-full colorings
in $C$ is $2F_2+4F_4=12Y_A$.
\end{proposition}

\begin{proof}
For fixed $k$, counting colorings by signature and using
Lemma~\ref{lem:signature-types} gives
$N_{\mathrm{full}}=\sum_S Y_S N_{\mathrm{full}}(S)=2N_s+4N_b+2Y_A$ and
$N_{\mathrm{nf}}=\sum_S Y_S N_{\mathrm{nf}}(S)=2P_a+4P_b+2Y_A$, the first
equalities in \eqref{eq:id-full} and \eqref{eq:id-nf}.  The remaining
identities count incidences between colorings and excluded labels
$k\in\{1,2,3\}$, using that $Y_S$ is independent of $k$.

A full coloring has signature single diagonal for its majority label and
double for its two minority labels; a non-full coloring has signature
single adjacent for its majority label and double for its two minority
labels.  Hence, summing over the three values of $k$, the number of
single-diagonal incidences is $N_{\mathrm{full}}$; on the signature side, for
each $k$ the colorings with single diagonal signature number
$\sum_S Y_S\cdot2=2N_s$, since $N_{\mathrm{full}}(S)=2$ for such $S$ and
$N_{\mathrm{nf}}(S)=0$.  Thus $6N_s=N_{\mathrm{full}}$, and similarly
$6P_a=N_{\mathrm{nf}}$, proving \eqref{eq:id-ns-pa}.  Substituting in
\eqref{eq:id-full} and \eqref{eq:id-nf} gives the second equalities there:
for instance $N_{\mathrm{full}}=N_{\mathrm{full}}/3+4N_b+2Y_A$, so
$N_{\mathrm{full}}=6N_b+3Y_A$.

By Lemma~\ref{lem:joint-exit}, a full coloring has $B$-type minority
incidences numbering $2$ if $e=0$, $1$ if $e=2$, and $0$ if $e=4$; such an
incidence has diagonal sign $-1$, since the pattern is full
(Lemma~\ref{lem:signature-types}).  Summing over $k$, the total number of
double-$B$, diagonal-sign-$-1$ incidences is therefore $2F_0+F_2$.  On the
signature side, for each $k$ these colorings number
$\sum_S Y_S\cdot4=4N_b$, and summing over the three values of $k$ gives
$12N_b$.  This is \eqref{eq:id-nb}.  The same argument for $A$-type
incidences gives \eqref{eq:id-ya} except for the value of $A_{\mathrm{nf}}$:
a full coloring has $0$, $1$, or $2$ $A$-type minority incidences
according as $e=0,2,4$, contributing $F_2+2F_4$ in total, non-full
colorings contribute $A_{\mathrm{nf}}$, and the signature side contributes
$4Y_A$ for each $k$, hence $12Y_A$ in total.  Similarly
$12P_b=B_{\mathrm{nf}}$, and $A_{\mathrm{nf}}+B_{\mathrm{nf}}=2N_{\mathrm{nf}}$
since each non-full coloring has two minority labels.  This proves
\eqref{eq:id-pb}.

Now \eqref{eq:id-ya-exit} follows algebraically: from
$N_{\mathrm{full}}=6N_b+3Y_A$, \eqref{eq:id-nb}, and
$N_{\mathrm{full}}=F_0+F_2+F_4$,
\[
  2N_{\mathrm{full}}=12N_b+6Y_A=2F_0+F_2+6Y_A,
\]
so $6Y_A=2(F_0+F_2+F_4)-2F_0-F_2=F_2+2F_4$.  Substituting in
\eqref{eq:id-ya} gives $A_{\mathrm{nf}}=F_2+2F_4$.  Then
$12(Y_A-N_b)=(2F_2+4F_4)-(2F_0+F_2)=\mathrm{slack}$, and
$120D-36P_b=\mathrm{slack}$ follows from
$D=(Y_A-N_b+3P_b)/10$, which is \eqref{eq:defect} combined with
$N_{\mathrm{full}}=6N_b+3Y_A$ and $N_{\mathrm{nf}}=6P_b+3Y_A$:
$60D=3N_{\mathrm{nf}}-N_{\mathrm{full}}=18P_b+9Y_A-6N_b-3Y_A$.  Finally
\eqref{eq:id-dneg} is \eqref{eq:defect-decomposition} together with
$N_s=N_{\mathrm{full}}/6=(F_0+F_2+F_4)/6$ and $N_b=(2F_0+F_2)/12$.
\end{proof}

\subsection{Sector purity: qualitative form, and the quantitative form}
\label{subsec:sector-purity}

\begin{proposition}[Qualitative sector purity]
\label{prop:sector-purity}
Let $C$ be a Kempe class of a near-triangulation.  If $Y_A=0$ then
$C$ consists either entirely of full colorings
($C$ persistent) or entirely of non-full colorings.  A class
containing both full and non-full colorings is called \emph{mixed}.
\end{proposition}

\begin{proof}
By \eqref{eq:id-ya-exit}, $Y_A=0$ implies $F_2=F_4=0$: every full coloring
in $C$ is sealed, so all its Kempe neighbors are full.  If $C$ contained
both a full and a non-full coloring, a path in the Kempe graph between them
would contain an exchange from a full coloring to a non-full coloring,
whose full endpoint would have exit degree at least $2$, a contradiction.
\end{proof}

Thus a mixed class must use $A$-type signatures: $Y_A>0$.  This is a connectivity input that the
signature decomposition alone does not see.  For example, the formal
signature combination $Y_{\mathrm{mix}}=6Y_{\mathrm{pers}}+Y_{\mathrm{pos}}$,
where $Y_{\mathrm{pers}}$ assigns weight $1$ to each of the $10$
compatible negative signatures (single diagonal with $s=+1$, and
double $B$ with diagonal sign $-1$ and adjacent sign $+1$) and
$Y_{\mathrm{pos}}$ assigns weight $1$ to each compatible single
adjacent signature ($s=+1$) and each compatible double $B$ signature
with diagonal sign $+1$ (adjacent sign $-1$),
is rotation-invariant, has $Y_A=0$, and by Lemma~\ref{lem:signature-types}
has boundary profile $q_i=3/2$ for all $i$ and $t_j=1/4$ for all $j$ (the
full count is $6(5\cdot2+5\cdot4)=180=24\sum_iq_i$ with all $q_i$ equal, and
the non-full count is $5\cdot2+5\cdot4=30=24\sum_jt_j$ with all $t_j$
equal).  By Proposition~\ref{prop:sector-purity}, $Y_{\mathrm{mix}}$ is not
the signature decomposition of any single Kempe class, although it is a
nonnegative combination of a persistent-sector state and a non-full-sector
state.  The signature cone is closed under disjoint union of classes and
does not encode that $C$ is connected.

The quantitative strengthening below is false in both forms;
see the discussion following the statement.

\begin{conjecture}[Quantitative sector purity for non-persistent
classes; both forms false]
\label{conj:quantitative-purity}
For every non-persistent Kempe class $C$ of a near-triangulation with
pentagonal outer face,
\[
  Y_A\ge\frac{60}{7}\,|D_{\mathrm{neg}}|
  \qquad\text{and}\qquad
  9Y_A\ge2F_0.
\]
\end{conjecture}

Neither inequality in Conjecture~\ref{conj:quantitative-purity} is
proved in this paper, and neither is used anywhere; both are false
in general.  The first is equivalent to CHARGE (see below and
Remark~\ref{rem:vazirani-counterexample}).  The second is refuted
by the same example: for the class of
Remark~\ref{rem:vazirani-counterexample} ($F_2$ in the notation
there), a direct computation gives $F_0=1152$, $F_2=384$, and
$F_4=0$, hence $Y_A=(F_2+2F_4)/6=64$ by \eqref{eq:id-ya-exit} and
$9Y_A=576<2304=2F_0$.  The non-persistence
hypothesis is essential to the formulation: for a persistent class
$Y_A=0$ while $F_0=|C|>0$, so both inequalities would fail, and the
unrestricted statement is false: it fails for every persistent
class, for instance those of \cite{righi2026}
(Remark~\ref{rem:righi-examples}).  By
\eqref{eq:id-ya-exit} and \eqref{eq:id-dneg}, the first inequality is
equivalent, for non-persistent $C$, to $\mathrm{slack}\ge0$, i.e.\ to
$F_2+4F_4\ge2F_0$ (the CHARGE inequality of
Section~\ref{sec:gap}, likewise stated only for non-persistent
classes): indeed
$\frac{F_2+2F_4}{6}\ge\frac{60}{7}\cdot\frac{3F_0+2F_2+F_4}{180}$ simplifies
to $3F_2+12F_4\ge6F_0$.  It is therefore strictly stronger than $D\ge0$,
which only asks that $D_{\mathrm{pos}}\ge|D_{\mathrm{neg}}|$.  The second
inequality is equivalent to $3(F_2+2F_4)\ge4F_0$ and is incomparable with
$\mathrm{slack}\ge0$ as a formal inequality in $F_0,F_2,F_4$.  The first inequality, being equivalent to CHARGE, held in the
exhaustive chord-free computation for $7\le n\le9$ reported in
Section~\ref{sec:computation}; the second was checked exhaustively
for $n=7$ and $n=8$ (and on random samples at larger $n$), with
equality attained in both cases.  No $n=9$ check of the second
inequality is reported here.  This is computational evidence only.  What is proved is the
absolute bound $Y_A\ge8$ for mixed classes
(Proposition~\ref{prop:ya-absolute-bound} below), which by itself does not
imply any relative bound: it does not exclude $Y_A=8$ with $F_0$
arbitrarily large.

\subsection{Side equality}
\label{subsec:side-equality}

For the rest of this section, except for
Proposition~\ref{prop:ya-absolute-bound}, no triangulation is assumed:
$G$ is a disk graph with pentagonal boundary cycle
(Definition~\ref{def:disk-graphs}), i.e.\ a finite simple graph
embedded in a closed disk, whose boundary
contains the cycle $b_0b_1b_2b_3b_4b_0$ and whose other vertices are
interior; boundary chords are allowed.  Let $C$ be a Kempe class of
$G$.  The exit degree $e(f)$, $F_r$ and $\mathcal{F}_r$ are as
defined in Section~\ref{subsec:joint-types} for full colorings of
such a graph.  We use the disk
separation property: two vertex-disjoint paths cannot join pairs of
boundary vertices that alternate in cyclic order.  Paths in disjoint color
pairs are automatically vertex-disjoint.

For a full coloring with apex $i$ and boundary word $(r,a,r,b,d)$ as in
\eqref{eq:apex-word}, the exit degree is still given by
\eqref{eq:exit-degree}.  An $e=2$ coloring has \emph{side $0$} if
$\{a,b\}$ is separated and $\{a,d\}$ is connected, and \emph{side $1$} if
$\{a,b\}$ is connected and $\{a,d\}$ is separated.  Let $S_i$ be the number
of sealed colorings in $C$ with apex $i$, and $U_i$, $V_i$ the numbers of
side-$0$, respectively side-$1$, colorings in $C$ with apex $i$; thus
$\sum_iS_i=F_0$ and $\sum_i(U_i+V_i)=F_2$ in the earlier notation.  Put
\begin{align*}
  \mathcal{A}_i&=\{c\in C:\text{apex }i,\ \{a,b\}\text{ connected}\}
   =\text{sealed}_i\sqcup\{\text{side }1,\ \text{apex }i\},\\
  \mathcal{B}_i&=\{c\in C:\text{apex }i,\ \{a,d\}\text{ connected}\}
   =\text{sealed}_i\sqcup\{\text{side }0,\ \text{apex }i\},
\end{align*}
so $|\mathcal{A}_i|=S_i+V_i$ and $|\mathcal{B}_i|=S_i+U_i$.  Define four
moves, each a single Kempe exchange and hence preserving $C$, on the
domains indicated in Theorem~\ref{thm:side-bijection} ($F,Q'$ on
$\mathcal{A}_i$, $R,P'$ on $\mathcal{B}_i$; the same formulas applied
to a general full coloring need not land in the stated sets):
\begin{itemize}
\item $F$: exchange the $\{r,d\}$-component containing $b_{i+1}$;
\item $Q'$: exchange the $\{r,d\}$-component containing $b_{i-1}$;
\item $R$: exchange the $\{r,b\}$-component containing $b_{i-1}$;
\item $P'$: exchange the $\{r,b\}$-component containing $b_{i+1}$.
\end{itemize}
Here $i$ is the apex of the coloring to which the move is applied.  The
move $F$ agrees with the rotation of Section~\ref{sec:coverings} on sealed colorings; on a
general full coloring it is only well behaved on $\mathcal{A}_i$, as the
next theorem shows.

\begin{theorem}[Side bijection]
\label{thm:side-bijection}
Let $G$ be a disk graph with pentagonal boundary cycle (chords
allowed, no triangulation assumed) and $C$ a Kempe class of $G$.
For every $i$, $F$ and $Q'$ are bijections from $\mathcal{A}_i$ to
$\mathcal{B}_{i+2}$, with inverse maps $R$ and $P'$ respectively.  In
particular
\begin{equation}
  S_i+V_i=|\mathcal{A}_i|=|\mathcal{B}_{i+2}|=S_{i+2}+U_{i+2}
  \qquad(i\in\mathbb{Z}_5).
  \label{eq:side-bijection}
\end{equation}
No triangulation hypothesis is needed, and $F_0>0$ is not assumed.
\end{theorem}

\begin{proof}
First let $c\in\mathcal{A}_i$, so $\{a,b\}$ is connected: there is an
$\{a,b\}$-path from $b_i$ to $b_{i+2}$.  The $\{r,d\}$-positions on the
boundary are $b_{i-1},b_{i+1},b_{i+3}$.  If the $\{r,d\}$-component
containing $b_{i+1}$ also contained $b_{i-1}$ or $b_{i+3}$, a path in that
component together with the $\{a,b\}$-path would join alternating boundary
pairs ($b_{i-1},b_i,b_{i+1},b_{i+2}$ in this order, or
$b_i,b_{i+1},b_{i+2},b_{i+3}$), and the two paths are vertex-disjoint since
their color pairs are disjoint; this contradicts disk separation.  Hence
the component exchanged by $F$ meets $B$ exactly in $\{b_{i+1}\}$, and
$F(c)$ has boundary word, at positions $i-1,\dots,i+3$,
\[
  (r,a,d,b,d),
\]
a full word with apex $i+2$ and new letters $(r',a',b',d')=(d,b,r,a)$.
The $\{a',d'\}$-subgraph equals the $\{a,b\}$-subgraph of $c$, which is
unchanged by the exchange and has $b_{i+2}$ connected to $b_i$; in the new
notation this says $\{a',d'\}$ is connected, so $F(c)\in\mathcal{B}_{i+2}$.

Conversely, let $c\in\mathcal{B}_j$, so there is an $\{a,d\}$-path from
$b_j$ to $b_{j+3}$.  The $\{r,b\}$-positions on the boundary are
$b_{j-1},b_{j+1},b_{j+2}$.  If the $\{r,b\}$-component containing $b_{j-1}$
also contained $b_{j+1}$ or $b_{j+2}$, it would contain a path joining
alternating boundary pairs with the $\{a,d\}$-path, again contradicting
separation.  So $R$ exchanges a component meeting $B$ exactly in
$\{b_{j-1}\}$, and $R(c)$ has boundary word $(b,a,r,b,d)$ at positions
$j-1,\dots,j+3$, with apex $j-2$ and new letters
$(r',a',b',d')=(b,d,a,r)$.  Since $\{a',b'\}=\{a,d\}$ is unchanged and
connected, $R(c)\in\mathcal{A}_{j-2}$.

The maps $F$ and $R$ are mutually inverse: an exchange does not change the
bichromatic subgraph of the exchanged pair.  For $c\in\mathcal{A}_i$,
$F(c)$ has apex $j=i+2$, and $R$ applied to $F(c)$ exchanges the
$\{r',b'\}=\{d,r\}$-component containing $b_{j-1}=b_{i+1}$, which is the
component $F$ exchanged.  The reverse composition is identical.  Hence
$F:\mathcal{A}_i\to\mathcal{B}_{i+2}$ is a bijection with inverse $R$.

The argument for $Q'$ and $P'$ is the same with the roles of the two
$\{r,d\}$-components interchanged.  For $c\in\mathcal{A}_i$, the vertices
$b_{i-1}$ and $b_{i+3}$ are joined by a boundary edge and lie in the same
$\{r,d\}$-component, which by the separation argument above does not
contain $b_{i+1}$; its boundary trace is $\{b_{i-1},b_{i+3}\}$.  Exchanging
it gives boundary word $(d,a,r,b,r)$, apex $i+2$, new letters
$(r',a',b',d')=(r,b,d,a)$, and $\{a',d'\}=\{a,b\}$ connected, so
$Q'(c)\in\mathcal{B}_{i+2}$.  Its inverse is $P'$: for $c\in\mathcal{B}_j$,
$P'$ exchanges the $\{r,b\}$-component containing $b_{j+1}$, whose trace
contains $b_{j+2}$ by the boundary edge and excludes $b_{j-1}$ by
separation from the $\{a,d\}$-path, and this is the component $Q'$
exchanged.  This proves the theorem.
\end{proof}

\begin{corollary}[Side equality and divisibility]
\label{cor:side-equality}
For every Kempe class $C$ of a disk graph with pentagonal boundary
cycle as above,
$\sum_iU_i=\sum_iV_i$, and $48\mid F_2$.
\end{corollary}

\begin{proof}
Summing \eqref{eq:side-bijection} over $i$ gives $\sum_iV_i=\sum_iU_i$.
Global color permutations preserve the apex and the side of a full coloring
and act freely on full colorings, so $24\mid U_i$ and $24\mid V_i$ for each
$i$.  Hence $F_2=\sum_iU_i+\sum_iV_i=2\sum_iU_i$ is divisible by $48$.
\end{proof}

Note that \eqref{eq:side-bijection} is not a per-apex side equality:
$U_i$ and $V_i$ can differ substantially.  What is equal is
$|\mathcal{A}_i|$ and $|\mathcal{B}_{i+2}|$, with the apex shifted by $2$.

The bijections also determine the distribution of sealed ``stubs'' at
$e=2$ colorings.  For a side-$0$ coloring $v$ with apex $i$, let
$m(v)=\mathbf{1}[R(v)\text{ sealed}]+\mathbf{1}[P'(v)\text{ sealed}]
\in\{0,1,2\}$; for a side-$1$ coloring $w$ with apex $i$, let
$m(w)=\mathbf{1}[F(w)\text{ sealed}]+\mathbf{1}[Q'(w)\text{ sealed}]$.
Thus $m$ counts, among the two preimages (respectively images) under the
$F/Q'$ channels, how many are sealed.

\begin{proposition}[Stub distribution]
\label{prop:stub-distribution}
In the setting of Theorem~\ref{thm:side-bijection}, let $N_k^0$ and
$N_k^1$ be the numbers of side-$0$, respectively side-$1$,
colorings in $C$ with $m=k$, for $k=0,1,2$.  Then for some $t\in\mathbb{Z}$,
\[
  (N_0^0-N_0^1,\ N_1^0-N_1^1,\ N_2^0-N_2^1)=(t,-2t,t),
\]
and in particular $N_0^0-N_2^0=N_0^1-N_2^1$.
\end{proposition}

\begin{proof}
We show that the total stub counts on the two sides are equal:
$\sum_{v\ \mathrm{side}\,0}m(v)=\sum_{w\ \mathrm{side}\,1}m(w)$.
Consider the $F$ channel $F:\mathcal{A}_i\to\mathcal{B}_{i+2}$.  Let
$\tilde f_i$ be the (unnormalized) number of sealed colorings in
$\mathcal{A}_i$ whose $F$-image is side $0$, and $\tilde r_{i+2}$ the
number of side-$1$ colorings in $\mathcal{A}_i$ whose $F$-image is
sealed; the tildes distinguish these from the normalized counts
$f_j,r_j$ of Section~\ref{subsec:partial-results}, which are
$\tilde f_j/24$ and $\tilde r_j/24$.  Counting $F$-images of sealed
colorings in $\mathcal{A}_i$ gives
$S_i=\#\{\text{sealed}\to\text{sealed}\}+\tilde f_i$, and counting
$F$-preimages of sealed colorings in $\mathcal{B}_{i+2}$ gives
$S_{i+2}=\#\{\text{sealed}\to\text{sealed}\}+\tilde r_{i+2}$; hence
$\tilde f_i-\tilde r_{i+2}=S_i-S_{i+2}$.  Summing over $i$ gives
$\sum_i\tilde f_i=\sum_i\tilde r_i$.
The same argument for the $Q'$ channel gives equality of the corresponding
totals, and adding the two channels gives the equality of stub totals,
since $\sum_{v\ \mathrm{side}\,0}m(v)$ counts sealed preimages of side-$0$
colorings under $R$ and $P'$, i.e.\ the $\tilde f$ and $Q'$-analogs, while
$\sum_{w\ \mathrm{side}\,1}m(w)$ counts the $\tilde r$'s and their analogs.

Corollary~\ref{cor:side-equality} and the equality of stub totals give
\[
  N_0^0+N_1^0+N_2^0=N_0^1+N_1^1+N_2^1,\qquad
  N_1^0+2N_2^0=N_1^1+2N_2^1.
\]
Writing $\Delta_k=N_k^0-N_k^1$, we have $\Delta_0+\Delta_1+\Delta_2=0$ and
$\Delta_1+2\Delta_2=0$, whence
$(\Delta_0,\Delta_1,\Delta_2)=(t,-2t,t)$ with $t=\Delta_0$.
\end{proof}

The integer $t$ is not determined by this argument.  If $F_0=0$ then
$m\equiv0$ and $t=0$; in the fan example of
Example~\ref{ex:sharp} every $e=2$ coloring has $m=2$ and $t=0$, by
direct enumeration of its $96$ colorings.  We make no claim here
about which other values of $t$ occur.

\subsection{The involution \texorpdfstring{$\sigma_i$}{sigma\_i} and twin structure}
\label{subsec:sigma-involution}

The two bijections of Theorem~\ref{thm:side-bijection} can be composed.
Put $\sigma_i=P'\circ F:\mathcal{A}_i\to\mathcal{A}_i$ and
$\tau_i=R\circ Q':\mathcal{A}_i\to\mathcal{A}_i$.

\begin{theorem}[The involution $\sigma_i$]
\label{thm:sigma-involution}
In the setting of Theorem~\ref{thm:side-bijection} (disk graph with
pentagonal boundary cycle, no triangulation assumed), for every
$i$, $\sigma_i=\tau_i$, and $\sigma_i$ is a fixed-point-free
involution.  Explicitly, for $x\in\mathcal{A}_i$ with boundary word
$(r,a,r,b,d)$ at positions $i-1,\dots,i+3$, $\sigma_i(x)$ is obtained by
exchanging both $\{r,d\}$-components that meet the boundary: the component
with trace $\{b_{i+1}\}$ and the component with trace
$\{b_{i-1},b_{i+3}\}$.  Interior $\{r,d\}$-components and all vertices
colored $a$ or $b$ are unchanged, and the boundary word becomes
$(d,a,d,b,r)$.
\end{theorem}

\begin{proof}
Let $x\in\mathcal{A}_i$.  As in the proof of
Theorem~\ref{thm:side-bijection}, the $\{r,d\}$-component $C_1$ containing
$b_{i+1}$ has trace $\{b_{i+1}\}$, and the component $C_2$ containing
$b_{i-1}$ and $b_{i+3}$ is different from $C_1$; $F$ exchanges $C_1$ and
$Q'$ exchanges $C_2$.  Now $F(x)\in\mathcal{B}_{i+2}$ has boundary word
$(r,a,d,b,d)$ and letters $(r',a',b',d')=(d,b,r,a)$, so $P'$ exchanges the
$\{r',b'\}=\{d,r\}$-component containing $b_{i+3}$.  The $\{r,d\}$-subgraph
is unchanged by $F$, so this component is $C_2$.  Hence $P'\circ F$
exchanges both $C_1$ and $C_2$.  Similarly $Q'$ exchanges $C_2$ and the
subsequent $R$ exchanges $C_1$, so $\tau_i=\sigma_i$ and both have the
stated explicit form.  The boundary word of $\sigma_i(x)$ is $(d,a,d,b,r)$,
with apex $i$; the $\{a,b\}$-subgraph is unchanged and connected, so
$\sigma_i(x)\in\mathcal{A}_i$.  Applying $\sigma_i$ again exchanges the
same two components $C_1,C_2$ back, so $\sigma_i^2=\mathrm{id}$, and there
are no fixed points since the boundary word changes ($r\ne d$).
\end{proof}

\begin{corollary}[$K_{2,2}$ decomposition and twins]
\label{cor:k22-twins}
The bipartite graph with parts $\mathcal{A}_i$ and $\mathcal{B}_{i+2}$ and
edges given by $F$ and $Q'$ is a disjoint union of $4$-cycles
$\{x,\sigma_ix\}\times\{F(x),Q'(x)\}$, each a $K_{2,2}$.  Similarly
$F\circ P':\mathcal{B}_j\to\mathcal{B}_j$ is a fixed-point-free involution
with pairs $\{F(x),Q'(x)\}$, $x\in\mathcal{A}_{j-2}$.  For a side-$0$
coloring $v$, $m(v)$ equals the number of sealed colorings in the
$\sigma_{i-2}$-pair $\{R(v),P'(v)\}$; the two twins $F(x),Q'(x)$ have the
same $m$-value and the same sealed stub set whenever both are side $0$,
and symmetrically for side $1$.  In particular the stub sharing satisfies
$m\le2$, and this bound is attained, for instance in the fan example
of Example~\ref{ex:sharp}, where every $e=2$ coloring has $m=2$ by
direct enumeration.
\end{corollary}

\begin{proof}
By Theorem~\ref{thm:sigma-involution},
$F(\sigma_ix)=Q'(x)$ and $Q'(\sigma_ix)=F(x)$, since both sides are
obtained from $x$ by exchanging $C_1$ and $C_2$ in one order or the other;
this gives the $K_{2,2}$ decomposition, and the statement for
$\mathcal{B}_j$ is analogous.  For side-$0$ $v$ with apex $i$, $R(v)$ and
$P'(v)$ lie in $\mathcal{A}_{i-2}$ and form a $\sigma_{i-2}$-pair, since
$P'(v)=\sigma_{i-2}(R(v))$ by definition of $\sigma_{i-2}=P'\circ F$ and
$F(R(v))=v$.  Hence $m(v)$, defined as the number of sealed colorings among
$R(v),P'(v)$, is the number of sealed colorings in that pair.  The twins
$F(x),Q'(x)$ have preimage pairs $\{x,\sigma_ix\}$ in both cases, so they
share the same $m$-value and stub set.  The bound $m\le2$ is immediate from
the definition; attainment is by the fan example just cited.
\end{proof}

\begin{remark}[Sharing is maximally correlated, not restricted]
\label{rem:sharing-maximal}
Corollary~\ref{cor:k22-twins} should not be read as a restriction on how
exit capacity is shared among sealed colorings.  An $e=2$ coloring with
$m=2$ arising from a pair of sealed colorings has a twin with the same two
sealed stubs, so the capacity of the pair is allocated to the same two
sealed colorings twice: through this channel the sharing is as correlated
as possible, and no long $\sigma_i$-cycle is available to spread it out,
since every cycle has length $2$.  Moreover $m$ counts only the $F/Q'$
channel; other Kempe exchanges can make an exit coloring adjacent to many
sealed colorings; no small bound on the number of sealed colorings
within distance $2$ of an exit coloring is proved here, and
accompanying computations report large values in the ranges checked
(Section~\ref{sec:limitations}).  Allocation arguments based only on
the proved bounded-sharing structure therefore do not prove
Conjecture~\ref{conj:quantitative-purity}; see Section~\ref{sec:limitations}.
\end{remark}

\subsection{An absolute lower bound for \texorpdfstring{$Y_A$}{Y\_A}}
\label{subsec:ya-bound}

Returning to the triangulated setting, qualitative sector purity and side
equality together give an absolute, but not relative, lower bound.

\begin{proposition}[$Y_A\ge8$ in mixed classes]
\label{prop:ya-absolute-bound}
Let $C$ be a mixed Kempe class of a near-triangulation with pentagonal
outer face.  Then
$8\mid Y_A$ and $Y_A\ge8$; equivalently, there are at least $96$ exchanges
between full and non-full colorings in $C$.
\end{proposition}

\begin{proof}
By Corollary~\ref{cor:side-equality}, $48\mid F_2$, and global color
permutations act freely on full colorings preserving exit degree, so
$24\mid F_4$.  Hence $F_2+2F_4$ is divisible by $48$, and by
\eqref{eq:id-ya-exit}, $Y_A=(F_2+2F_4)/6$ is divisible by $8$.  Since $C$
is mixed, Proposition~\ref{prop:sector-purity} gives $Y_A>0$, so
$Y_A\ge8$.  The number of full-to-non-full exchanges is $12Y_A$ by
Proposition~\ref{prop:signature-identities}, hence at least $96$.
\end{proof}

Proposition~\ref{prop:ya-absolute-bound} is a quantification of
Proposition~\ref{prop:sector-purity} only in an absolute sense.  By
itself it gives no lower bound for $Y_A/F_0$ or
$Y_A/|D_{\mathrm{neg}}|$, and the relative bounds are exactly the
relative bounds of Conjecture~\ref{conj:quantitative-purity},
both of which are false in general.  (The proved plug
scaling of Lemma~\ref{lem:plug-scaling}, applied to any mixed class,
scales $F_0$ and $Y_A$ by a common factor $4$, so no relative bound
follows from the absolute bound alone.)

\section{The gap conjecture, its reduction, and its refutation}
\label{sec:gap}

This section states the gap conjecture as formulated in version~1
(Section~\ref{subsec:gap-conjecture}), reformulates it via FK-C as a
single inequality, proves that the charging inequality CHARGE for
non-persistent classes would imply it (Section~\ref{subsec:charge};
CHARGE is stronger than GAP, not equivalent to it), proves the
partial results currently
available (Section~\ref{subsec:partial-results}), and gives explicit
computational examples indicating that the disk hypothesis cannot
simply be dropped (Section~\ref{subsec:hypotheses-essential}).
The conjecture is false: a counterexample due to Vazirani
\cite{vazirani2026}, communicated after version~1 appeared and
verified computationally here, is recorded in
Remark~\ref{rem:vazirani-counterexample}.  Consequently GAP,
CHARGE, and the $\mathrm{capAdj}_2$ candidate are false as stated
for non-persistent classes.  The reductions and partial results
below are retained as proved; they delimit where a counterexample
had to live, and several of them are used to read off the
consequences of the counterexample.

We keep the notation of Section~\ref{sec:boundary-fibers}.  Thus $G$ is a near-triangulation
with pentagonal outer face (boundary chords allowed, $n=0$ allowed;
see Definition~\ref{def:disk-graphs}), $C$ is a Kempe class of proper
$4$-colorings of $G$, and
$q_i$, $t_j$ ($i,j\in\mathbb{Z}_5$) are the per-boundary-word fiber
sizes: a full boundary word whose repeated color sits in positions
$\{i,i+2\}$ has exactly $q_i$ extensions in $C$, and a non-full
boundary word whose singleton color sits in position $j$ has exactly
$t_j$ extensions in $C$.  There are $24$ boundary words of each type,
so, writing $N_{\mathrm{full}}$ and $N_{\mathrm{nf}}$ for the numbers
of full and non-full colorings in $C$,
\[
  N_{\mathrm{full}}=24\sum_i q_i,\qquad
  N_{\mathrm{nf}}=24\sum_j t_j,\qquad
  \frac{N_{\mathrm{full}}}{|C|}
  =\frac{\sum_i q_i}{\sum_i q_i+\sum_j t_j}.
\]
Recall that $C$ is \emph{persistent} if every member is full, i.e.\
$t_j=0$ for all $j$.  In that case Proposition~\ref{prop:induced-boundary}
forces $B$ to be induced, so a persistent class of a
near-triangulation is in fact a persistent class of a triangulated
pentagonal disk.  By FK-C (Section~\ref{sec:boundary-fibers}, refining the signature decomposition of
\cite{dvorak-lidicky2022}) there are $\alpha,\beta_0,\dots,\beta_4$
with
\begin{equation}
  q_i=\alpha+\beta_i,\qquad
  t_j=\alpha+\beta_{j+1}+\beta_{j+2}\qquad(i,j\in\mathbb{Z}_5).
  \label{eq:fkc-recall}
\end{equation}
Put $\gamma_i=\beta_i+\alpha/2$ and $s=\sum_i\gamma_i$.  Then
\begin{equation}
  q_i=\frac{\alpha}{2}+\gamma_i,\qquad
  t_j=\gamma_{j+1}+\gamma_{j+2},\qquad
  \sum_i q_i=\frac{5\alpha}{2}+s,\qquad \sum_j t_j=2s,
  \label{eq:gamma}
\end{equation}
and $s=\tfrac12\sum_j t_j\ge0$.  Note that $\alpha$ and the
$\gamma_i$ are signed quantities; in the exhaustive chord-free data
for $n\le6$ ($4{,}280$ Kempe classes in total, a separate scan from
the $n\le9$ enumeration of Section~\ref{sec:computation}) one has
$\alpha\le0$ for about $39\%$ of the classes, and $\gamma_i\ge0$
for all $i$ in only about half of them.  They are amplitudes, not weights, and no positivity
beyond $q_i,t_j\ge0$ is available for free.

\subsection{The conjecture and its FK-C reformulation}
\label{subsec:gap-conjecture}

\begin{conjecture}[Gap conjecture]
\label{conj:gap}
Let $C$ be a Kempe class of a near-triangulation with pentagonal
outer face.  Then
either $C$ is persistent, or
\[
  \frac{N_{\mathrm{full}}}{|C|}\le\frac34 .
\]
\end{conjecture}

Conjecture~\ref{conj:gap} is false; see
Remark~\ref{rem:vazirani-counterexample} below.  It is retained in
the form stated in version~1 so that the reduction and the
consequences of the counterexample can be stated precisely.  The
persistent alternative does occur, by the examples of
\cite{righi2026} (Remark~\ref{rem:righi-examples}), so the
conjecture was a genuine dichotomy and not a disguised
non-existence statement.  The denominator $|C|$ is positive since
a Kempe class is nonempty.  The constant $3/4$ is attained
(Example~\ref{ex:sharp}), but it is not an upper bound for
non-persistent classes.

\begin{remark}[Counterexample to Conjecture~\ref{conj:gap}, due to
Vazirani; computational verification]
\label{rem:vazirani-counterexample}
After version~1 of this paper appeared, Saahir Vazirani
(Princeton University) communicated the following counterexample \cite{vazirani2026}.
Start from Righi's $67$-vertex triangulation \cite{righi2026},
delete its degree-$5$ vertex $v$, and attach a fanned path to the
resulting pentagonal disk.  For the resulting family $F_k$, the
member $F_2$ is a triangulated pentagonal disk with induced
boundary on $69$ vertices ($64$ interior vertices) carrying a
non-persistent Kempe class of $1728$ labelled colorings, $1536$ of
them full and $192$ non-full; the full fraction is $8/9>3/4$,
refuting Conjecture~\ref{conj:gap} even for triangulated disks
with induced boundary.  For $k=2,\dots,10$ the corresponding
class was computed to have exactly $192$ non-full colorings, with
full fractions increasing from $8/9$ at $k=2$ to $1708/1709$ at
$k=10$; only finitely many values of $k$ have been checked, so
the absence of a constant gap below $1$ is suggested, not proved.
We verified these counts independently of the communicated
programs, by two implementations enumerating the class from a seed
coloring, with identical results; the boundary of $F_2$ is induced,
so no convention of this paper is misread.  This is a computational
verification of an explicit finite example, not a formal proof,
and the code is not formally verified.  The FK-C parameters of
the $F_2$ class are $q=(384,288,288,384,192)$,
$t=(0,96,0,0,96)$, $\alpha=576$, and $\sum_i\gamma_i=96$, so the
GAP inequality $\alpha\le2\sum_i\gamma_i$ fails
($576\not\le192$); by Proposition~\ref{prop:charge-implies-gap}
and the discussion following Conjecture~\ref{conj:capadj}, CHARGE
and $\mathrm{capAdj}_2\ge2F_0$ are likewise false for
non-persistent classes in general.  The proved results of
Sections~\ref{sec:coverings}--\ref{sec:boundary-fibers} and the
reduction and partial results of this section are unaffected.
\end{remark}

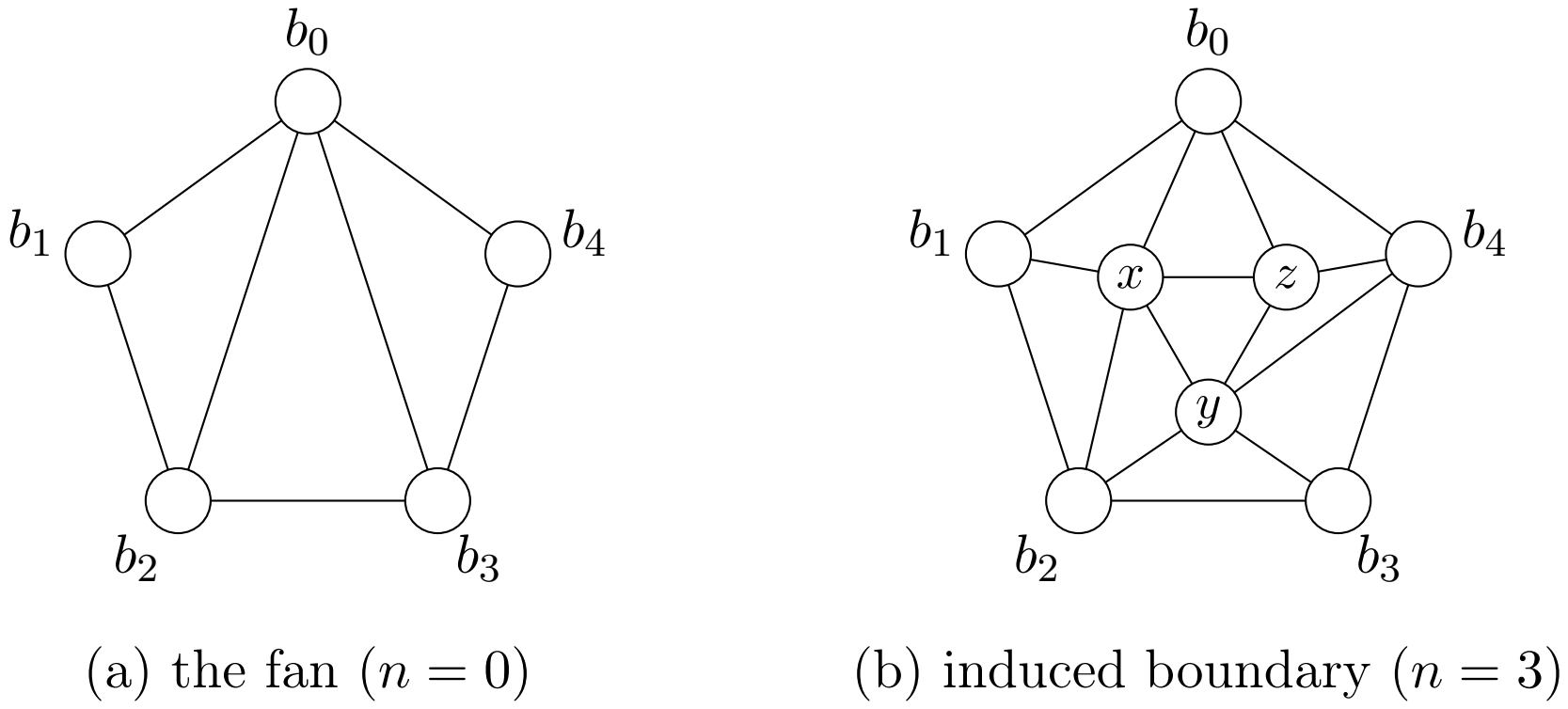
\begin{figure}[htbp]
\centering
\begin{tikzpicture}[scale=1.15,
    vertex/.style={circle,draw,fill=white,inner sep=1.5pt,
      minimum size=13pt,font=\small}]
  \foreach \i in {0,...,4} {
    \coordinate (b\i) at ({90+72*\i}:1.35);
    \node at ({90+72*\i}:1.78) {$b_{\i}$};
  }
  \draw (b0)--(b1)--(b2)--(b3)--(b4)--cycle;
  \draw (b0)--(b2) (b0)--(b3);
  \foreach \i in {0,...,4} \node[vertex] at (b\i) {};
  \node at (0,-2.15) {(a) the fan ($n=0$)};
\end{tikzpicture}
\hspace{1.2cm}
\begin{tikzpicture}[scale=1.15,
    vertex/.style={circle,draw,fill=white,inner sep=1.5pt,
      minimum size=13pt,font=\small}]
  \foreach \i in {0,...,4} {
    \coordinate (b\i) at ({90+72*\i}:1.35);
    \node at ({90+72*\i}:1.78) {$b_{\i}$};
  }
  \coordinate (x) at (150:0.55);
  \coordinate (y) at (270:0.55);
  \coordinate (z) at (30:0.55);
  \draw (b0)--(b1)--(b2)--(b3)--(b4)--cycle;
  \draw (x)--(y)--(z)--cycle;
  \draw (x)--(b0) (x)--(b1) (x)--(b2)
        (y)--(b2) (y)--(b3) (y)--(b4)
        (z)--(b4) (z)--(b0);
  \foreach \i in {0,...,4} \node[vertex] at (b\i) {};
  \node[vertex] at (x) {$x$};
  \node[vertex] at (y) {$y$};
  \node[vertex] at (z) {$z$};
  \node at (0,-2.15) {(b) induced boundary ($n=3$)};
\end{tikzpicture}
\caption{Equality examples for the constant $3/4$ in
Conjecture~\ref{conj:gap} (Example~\ref{ex:sharp}).
(a) The fan: a near-triangulation with boundary chords $b_0b_2$ and
$b_0b_3$ and no interior vertices; $72$ of its $96$ colorings are
full, in a single Kempe class.
(b) A triangulated pentagonal disk with induced boundary and three
interior vertices $x,y,z$ forming a triangle, with boundary
adjacencies $xb_0,xb_1,xb_2$, $yb_2,yb_3,yb_4$, $zb_4,zb_0$;
$144$ of its $192$ colorings are full, in a single Kempe class.
In both cases the full fraction is exactly $3/4$.}
\label{fig:sharpness}
\end{figure}

\begin{example}[Sharpness, by direct finite enumeration]
\label{ex:sharp}
The fan triangulation of the pentagon (no interior vertices, chords
$b_0b_2$ and $b_0b_3$; Figure~\ref{fig:sharpness}(a)) has, by direct
enumeration of its $96$ colorings, a single Kempe class, of which
$72$ are full; the full fraction is exactly $3/4$, so the constant $3/4$ in
Conjecture~\ref{conj:gap} is attained already for
near-triangulations (although, by
Remark~\ref{rem:vazirani-counterexample}, it is not an upper bound).  The enumeration also gives
$(F_0,F_2,F_4)=(24,48,0)$ in the notation of
Section~\ref{sec:boundary-fibers}.  Equality with induced boundary
also occurs, already at $n=3$ interior vertices: the triangulated
pentagonal disk of Figure~\ref{fig:sharpness}(b), whose interior
vertices $x,y,z$ form a triangle and are adjacent to the boundary
vertices $xb_0,xb_1,xb_2$, $yb_2,yb_3,yb_4$, and $zb_4,zb_0$
respectively (all nine interior faces are triangles), has by direct
enumeration of its $192$ colorings a single Kempe class, of which
$144$ are full, again a full fraction of exactly $3/4$.  Stacking
interior degree-$3$ vertices into faces propagates this example to
all larger $n$, since stacking forces the color of the new vertex
and induces an isomorphism of Kempe graphs preserving fullness
(Corollary~\ref{cor:degree-three-removal}).  Thus sharpness of the
constant $3/4$, for near-triangulations and for induced boundary
alike, rests on these two finite enumerations and the stacking
corollary, not on the exhaustive search of
Section~\ref{sec:computation}.
\end{example}

Under \eqref{eq:gamma} the conjecture becomes a single inequality.
Define the \emph{defect}
\[
  D=2s-\alpha=2\sum_i\gamma_i-\alpha .
\]
Since $3N_{\mathrm{nf}}-N_{\mathrm{full}}
=24\bigl(6s-\tfrac{5\alpha}{2}-s\bigr)=60D$, we have
$N_{\mathrm{full}}\le3N_{\mathrm{nf}}$ if and only if $D\ge0$, and
$t=0$ if and only if $\gamma=0$ (if $\gamma=0$ then $t=0$ by
\eqref{eq:gamma}; conversely $t=0$ gives $s=0$ and
$\gamma_{j+1}+\gamma_{j+2}=0$ for all $j$, whence $\gamma=0$ on the
odd cycle $\mathbb{Z}_5$).  In the persistent case
$q_i=\alpha/2$ is constant, as it must be by Section~\ref{sec:coverings}.  Hence:

\begin{proposition}[Reformulation; the GAP inequality itself is
false in general]
\label{prop:gap-reformulation}
For a Kempe class $C$ of a near-triangulation with pentagonal outer
face, Conjecture~\ref{conj:gap} for $C$ is equivalent to the
following assertion, the \emph{GAP inequality} (this proposition
proves only the equivalence, not the inequality)
\begin{equation}
  \text{either}\quad \gamma=0
  \qquad\text{or}\qquad \alpha\le2\sum_i\gamma_i
  \quad\text{(i.e.\ }D\ge0\text{).}
  \label{eq:gap-ineq}
\end{equation}
\end{proposition}

The GAP inequality \eqref{eq:gap-ineq} is false in general, by
Remark~\ref{rem:vazirani-counterexample}.  It does not
follow from \eqref{eq:fkc-recall} and $q_i,t_j\ge0$ alone: the
vector $\alpha=100$, $\gamma=(1,1,1,1,1)$ satisfies
$q_i=51$, $t_j=2$, hence pointwise nonnegativity, but has full
fraction $51/53>3/4$ and $D=-90<0$.  Any proof must therefore use
more than the linear relations and nonnegativity; and, as the
counterexample shows, even the single-class hypothesis does not
suffice (see Section~\ref{sec:limitations}).

A stronger candidate inequality was found computationally.  With
indices as in \eqref{eq:fkc-recall} it reads
\begin{equation*}
  q_i\le t_{i+1}+t_{i+3}+t_{i+4}\qquad\text{for all }i\in\mathbb{Z}_5.
  \tag{$*$}\label{eq:star}
\end{equation*}
Summing \eqref{eq:star} over $i$ gives $\sum q_i\le3\sum t_j$, the
bound in Conjecture~\ref{conj:gap}; but \eqref{eq:star} with $t=0$
forces $q=0$, so \eqref{eq:star} would prove that no persistent
class exists.  It is therefore strictly stronger than the gap
conjecture as stated, and it is in fact false: in Righi's examples
\cite{righi2026} one has $q_i=4$ and $t_j=0$ for all $i,j$, so
\eqref{eq:star} fails for every $i$
(Remark~\ref{rem:righi-examples}).  This is consistent with the
ranges in which \eqref{eq:star} was actually checked and held---
exhaustively for chord-free triangulations with $n\le6$, in the
small disk-embedded scans and the random triangulations of
Appendix~\ref{app:computation}---none of which contains a
persistent class; it was not checked in the $n=7,8,9$ exhaustive
enumeration of Section~\ref{sec:computation}, whose analyzer does
not compute the fiber sizes $q_i,t_j$.  We record \eqref{eq:star}
only to mark that this route to Conjecture~\ref{conj:gap} was
closed already by the persistent examples; the conjecture itself
is refuted in Remark~\ref{rem:vazirani-counterexample}.

\subsection{Reduction to CHARGE}
\label{subsec:charge}

Let $e(f)$ be the exit degree of a full coloring $f$, i.e.\ the
number of Kempe neighbors of $f$ that are non-full.  As in
Section~\ref{sec:boundary-fibers}, $F_r$ denotes the \emph{number} of full colorings in
$C$ with $e(f)=r\in\{0,2,4\}$ (not the set of such colorings;
when the set is needed we write $\mathcal{F}_r$).  Thus $F_0$ is the
number of sealed (trapped) colorings.  We distinguish the exit
degree $e(f)$ from the \emph{capacity weight}
\[
  w(f)=\begin{cases}1,&e(f)=2,\\4,&e(f)=4,\\0,&e(f)=0,\end{cases}
\]
so that $\sum_{f\ \mathrm{full}}w(f)=F_2+4F_4$, whereas
$\sum_{f\ \mathrm{full}}e(f)=2F_2+4F_4$ is the number of exchanges
between full and non-full colorings.  The joint-type identities of
Section~\ref{sec:boundary-fibers} (Proposition~\ref{prop:signature-identities}) give, with
$P_b\ge0$ the $B$-type signature sum defined there,
\begin{equation}
  \mathrm{slack}:=F_2+4F_4-2F_0=120D-36P_b=12(Y_A-N_b),
  \label{eq:slack}
\end{equation}
where $Y_A=(F_2+2F_4)/6$ and $N_b$ is the corresponding $B$-type
count.

\begin{conjecture}[CHARGE]
\label{conj:charge}
For every Kempe class $C$ of a near-triangulation with pentagonal
outer face that is not persistent,
\[
  F_2+4F_4\ge2F_0.
\]
\end{conjecture}

CHARGE is false in general, by
Remark~\ref{rem:vazirani-counterexample}.  (The non-persistence
hypothesis is necessary as
stated: a persistent class has $F_2=F_4=0$ and $F_0=|C|>0$.)  What is
proved is the reduction:

\begin{proposition}[CHARGE implies the gap bound]
\label{prop:charge-implies-gap}
If $C$ is not persistent and satisfies
$F_2+4F_4\ge2F_0$, then $D\ge0$ and hence
$N_{\mathrm{full}}/|C|\le3/4$.
\end{proposition}

\begin{proof}
By \eqref{eq:slack},
$120D=\mathrm{slack}+36P_b\ge36P_b\ge0$, since
$\mathrm{slack}\ge0$ is the assumed inequality and $P_b\ge0$ as a
sum of signature counts.  Proposition~\ref{prop:gap-reformulation}
finishes the proof.
\end{proof}

Thus Conjecture~\ref{conj:charge} alone would have implied
Conjecture~\ref{conj:gap}: for a persistent class the first
alternative in Conjecture~\ref{conj:gap} holds by definition, and
for a non-persistent class Proposition~\ref{prop:charge-implies-gap}
gives the second.  No analysis or exclusion of the persistent case
is needed for this implication.  CHARGE together with
the stronger statement that $N_{\mathrm{full}}/|C|\le3/4$ for
\emph{every} class, with no persistent alternative, is false, by
the persistent examples of \cite{righi2026}.  The converse is false at the
level of the identities: \eqref{eq:slack} shows CHARGE is the
statement $D\ge \tfrac{3}{10}P_b$, strictly stronger than $D\ge0$
whenever $P_b>0$.  A related stronger candidate, stated here as a
conjecture for non-persistent classes only, is
$\mathrm{capAdj}_2\ge2F_0$, where, with $w$ as above and
$\mathcal{H}$ the subgraph of the Kempe graph induced by the full
colorings (not $H_B(C)$ and not the dual graph $H$),
\[
  \mathrm{capAdj}_2=\sum_{g} w(g),
\]
the sum over full colorings $g$ at $\mathcal{H}$-distance at most
$2$ from the sealed set $\mathcal{F}_0$.  Distance to the empty set
is $+\infty$ by convention, so if $F_0=0$ then
$\mathrm{capAdj}_2=0$ and the candidate is the trivial $0\ge0$;
$\mathcal{H}$-components containing no sealed coloring likewise
contribute nothing to $\mathrm{capAdj}_2$.  Note the weight is $w(g)$,
not the exit degree $e(g)$: with $e(g)$ in place of $w(g)$ the
identity below would be off by $F_2$.
\begin{conjecture}[$\mathrm{capAdj}_2$ for non-persistent classes;
false in general]
\label{conj:capadj}
For every non-persistent Kempe class $C$ of a near-triangulation with
pentagonal outer face, $\mathrm{capAdj}_2\ge2F_0$, with
$\mathrm{capAdj}_2$ as just defined.
\end{conjecture}
The non-persistence hypothesis is necessary as stated: a persistent
class has $\mathcal{F}_0=C$, $\mathrm{capAdj}_2=0$, and $F_0=|C|>0$,
so the unrestricted inequality is false, failing on the persistent
examples of \cite{righi2026}.  Conjecture~\ref{conj:capadj}
is false in general, by Remark~\ref{rem:vazirani-counterexample};
it held exhaustively for chord-free types at $n=7$ and
$n=8$ and on the $n=9$ reduction core of
Section~\ref{sec:computation} (the ranges in which it was checked;
no exhaustive $n=9$ check is reported).  Since
$\sum_{g\ \mathrm{full}}w(g)=F_2+4F_4$,
\[
  \mathrm{capAdj}_2-2F_0=\mathrm{slack}-\mathrm{farCap},
\]
where $\mathrm{farCap}=\sum_g w(g)$ over full colorings $g$ at
$\mathcal{H}$-distance at least $3$ from $\mathcal{F}_0$ (including
those in $\mathcal{H}$-components containing no sealed coloring).
As $\mathrm{farCap}\ge0$, Conjecture~\ref{conj:capadj}, for
non-persistent $C$, is stronger than CHARGE by exactly the far
capacity.

\subsection{Partial results}
\label{subsec:partial-results}

We collect the cases of \eqref{eq:gap-ineq} that are proved, and
two structural results toward CHARGE.  None of them proves
Conjecture~\ref{conj:gap} or Conjecture~\ref{conj:charge}, both
of which are false in general
(Remark~\ref{rem:vazirani-counterexample}); they delimit the
regime in which a counterexample had to live.

\begin{proposition}[$\alpha\le0$ case]
\label{prop:alpha-nonpos}
Let $C$ be a Kempe class of a near-triangulation, with FK-C
parameter $\alpha$.  If $\alpha\le0$ then $C$ is not persistent and
$N_{\mathrm{full}}/|C|\le1/3$.
\end{proposition}

\begin{proof}
If $s=0$ then $t=0$ and $q_i=\alpha/2\le0$ for all $i$, contradicting
$C\ne\varnothing$; hence $s>0$ and $C$ is not persistent.  By
\eqref{eq:gamma} the full fraction is
$(5\alpha/2+s)/(5\alpha/2+3s)$, and
$3(5\alpha/2+s)\le5\alpha/2+3s$ is equivalent to $\alpha\le0$.
\end{proof}

So a counterexample to Conjecture~\ref{conj:gap}, or an equality
case, must have $\alpha>0$; the difficult regime is
$0<\alpha\le2s$ with $s$ small relative to $\alpha$.

The next two results are of different kinds and should not be
confused.  Theorem~\ref{thm:collar} concerns \emph{total} boundary
states (all colorings of a near-triangulation, summed over Kempe
classes, not a single class) under adding a pentagonal collar,
which stays inside the near-triangulation setting.
Proposition~\ref{prop:ear} concerns an abstract boundary state on
an $m$-gon, with no triangulation hypothesis at all, under adding
an ear, which changes the boundary length and therefore leaves the
pentagonal setting; it is not a statement about near-triangulations
or about FK-C.  Neither result by itself implies the per-class
statement: a persistent class could in principle be compensated by
other classes in the total state.  We state them because they
delimit where a counterexample would have to live: in a core with no
collar to peel, in the sense of Section~\ref{sec:reduction}.

\begin{theorem}[Collar transfer]
\label{thm:collar}
Let $G$ be a near-triangulation with pentagonal outer face
$b_0\cdots b_4$, and let $G'$ be obtained by adding a collar: new
boundary vertices $b'_0,\dots,b'_4$ forming the cycle
$b'_0b'_1b'_2b'_3b'_4b'_0$, with $b'_i$ adjacent to $b_i$ and
$b_{i+1}$ (indices mod $5$), embedded outside $G$, so the collar
faces are the triangles
$b'_ib_ib_{i+1}$ and $b'_ib'_{i+1}b_{i+1}$ and $G'$ is again a
near-triangulation, with pentagonal outer face $b'_0\cdots b'_4$
and the old boundary vertices now interior.  The \emph{total
boundary state} of a near-triangulation is the function assigning
to each proper boundary word the number of its extensions to
colorings of the whole graph, summed over all Kempe classes; by
color-permutation symmetry its per-word values depend only on the
type, respectively singleton position, giving total fiber sizes
$q_i^{\mathrm{tot}},t_j^{\mathrm{tot}}$ satisfying FK-C with
parameters obtained by summing the class parameters of
Theorem~\ref{thm:fkc} over all classes (uniqueness in that theorem
makes the total parameters well defined).  Let $(\alpha,\gamma)$
and $(\alpha',\gamma')$ be these total FK parameters for $G$ and
$G'$, and $s=\sum\gamma_i$, $D'=2\sum\gamma'_i-\alpha'$.  Then
\[
  \alpha'=3\alpha+2s,\qquad
  \sum_i\gamma'_i=\frac{5\alpha}{2}+3s,\qquad
  D'=2\alpha+4s\ge\frac{16}{5}s\ge0.
\]
In particular the total state of any near-triangulation with such a
collar satisfies the total-state GAP inequality $D'\ge0$; the proof
uses only pointwise nonnegativity of the total fiber sizes of $G$.
This is a total-state statement, not a per-class one.
\end{theorem}

\begin{proof}
A coloring of $G'$ restricts to a coloring of $G$, and the number
of extensions over the collar depends only on the boundary word $w$
of $G$.  By color permutation and rotation symmetry, the numbers
of extensions whose new boundary word is full, respectively
non-full, depend only on whether $w$ is full or non-full.  For a full word $(r,a,r,b,d)$ the collar colors $v_i$ at $b'_i$ must
avoid the two endpoint colors of the edge $b_ib_{i+1}$, so
$v_0,v_1\in\{b,d\}$, $v_2\in\{a,d\}$, $v_3\in\{r,a\}$,
$v_4\in\{a,b\}$, with $v_i\ne v_{i+1}$ cyclically.  Checking these
$2^5$ choices, the valid extension words are exactly
\[
  (b,d,a,r,a), (d,b,a,r,a), (d,b,a,r,b),\\
  (d,b,d,r,a), (d,b,d,r,b), (d,b,d,a,b),
\]
of which the first four are full and the last two non-full.  For a
non-full word, say $(r,a,r,a,d)$, the avoidance sets are
$v_0,v_1,v_2\in\{b,d\}$, $v_3\in\{r,b\}$, $v_4\in\{a,b\}$, and the
valid extensions are exactly
\[
  (b,d,b,r,a),\ (d,b,d,r,a),\\
  (d,b,d,r,b),\ (d,b,d,b,a),
\]
two full and two non-full.  Both enumerations are short enough to
verify by hand from the displayed avoidance sets.
Hence, writing $N_{\mathrm{full}},N_{\mathrm{nf}}$ for the total
numbers for $G$ and primed letters for $G'$,
\[
  N'_{\mathrm{full}}=4N_{\mathrm{full}}+2N_{\mathrm{nf}},\qquad
  N'_{\mathrm{nf}}=2N_{\mathrm{full}}+2N_{\mathrm{nf}}.
\]
By \eqref{eq:gamma} applied to the total states,
$N_{\mathrm{full}}=24(5\alpha/2+s)$ and $N_{\mathrm{nf}}=48s$, so
$N'_{\mathrm{nf}}=24(5\alpha+6s)$ and
$\sum_i\gamma'_i=N'_{\mathrm{nf}}/48=5\alpha/2+3s$; also
$N'_{\mathrm{full}}=24(10\alpha+8s)
=24(5\alpha'/2+\sum_i\gamma'_i)$, giving $\alpha'=3\alpha+2s$.
Therefore $D'=2(5\alpha/2+3s)-(3\alpha+2s)=2\alpha+4s$.
Pointwise nonnegativity $q_i=\alpha/2+\gamma_i\ge0$ gives
$\gamma_i\ge-\alpha/2$ for all $i$, so $s\ge-5\alpha/2$, i.e.\
$\alpha\ge-2s/5$, and $D'=2\alpha+4s\ge16s/5\ge0$, since
$s=\tfrac12\sum_jt_j\ge0$.
\end{proof}

\begin{proposition}[Ear addition for boundary states; no triangulation hypothesis]
\label{prop:ear}
Let $m\ge3$ and let $E$ be a real-valued function on the proper
boundary words of an $m$-gon (adjacent entries distinct; improper
words are not in the domain).  No graph, embedding, or triangulation
is assumed.  Define the generalized defect
\begin{align*}
  D_m(E)&=\sum_w g_m(|\mathrm{colors}(w)|)\,E(w),\\
  g_m(4)&=-1,\quad g_m(3)=2^{m-3}-1,\quad g_m(2)=2^{m-2}-1,
\end{align*}
where a proper word uses $2$, $3$, or $4$ colors (two colors only
when $m$ is even).  For $m=5$, if $E$ is fiber-constant in the sense
that $E(w)=q_i$ for full words of type $i$ and $E(w)=t_j$ for
non-full words of singleton position $j$---as holds for a single
Kempe class and for a total boundary state---then
$D_5(E)=24\bigl(3\sum_j t_j-\sum_i q_i\bigr)=60D$ in the notation of
\eqref{eq:gamma}.  Fix a boundary edge of the $m$-gon and form the
$(m+1)$-gon boundary state $E'$ by inserting a new boundary vertex
on that edge: $E'$ is the pushforward of $E$ under summing over the
color of the new vertex, i.e.\ each proper word $w$ of length $m$
contributes $E(w)$ to $E'(w')$ for each color of the new vertex
distinct from the two endpoint colors, where $w'$ is $w$ with that
color inserted between the endpoints.  Then
\[
  D_{m+1}(E')=2D_m(E).
\]
In particular the sign of the generalized defect is preserved under
ear addition, and $D_3(E)=0$ for every $E$, since a proper triangle
word uses three colors and $g_3(3)=0$.  For $m\ne5$, $D_m$ is not
the gap defect $D$; ear addition changes the boundary length, so
this proposition does not apply to a near-triangulation as such and
does not preserve the pentagonal FK-C setting.
\end{proposition}

\begin{proof}
For $m=5$ a proper word uses $3$ or $4$ colors, $g_5(3)=3$ and
$g_5(4)=-1$, and there are $24$ words of each type and each
singleton position, giving the displayed identity for
fiber-constant $E$.  For the ear, fix a proper boundary word $w$ of
the $m$-gon and sum over the colors of the new vertex adjacent to
the endpoints of the chosen boundary edge, whose endpoint colors
are distinct by properness.
If $w$ uses $4$ colors, exactly $2$ colors are available for the
new vertex, each giving an $(m+1)$-word still using $4$ colors:
contribution $2g_{m+1}(4)=-2=2g_m(4)$.  If $w$ uses $3$ colors, the
new vertex may take the missing color, giving a $4$-color word,
or the one remaining color distinct from the two endpoint colors,
giving a $3$-color word: contribution
$g_{m+1}(4)+g_{m+1}(3)=-1+(2^{m-2}-1)=2^{m-2}-2=2g_m(3)$.
If $w$ uses $2$ colors, the endpoints use both colors and the new
vertex has $2$ available colors, each giving a $3$-color word:
contribution $2g_{m+1}(3)=2(2^{m-2}-1)=2g_m(2)$.  Summing over $w$
gives $D_{m+1}(E')=2D_m(E)$.
\end{proof}

The ear identity shows that one operation on abstract boundary
states preserves the sign of the generalized defect, but we do not
have a cone of boundary states, defined
by linear relations and nonnegativity, that is preserved by the
operations (fill, chord addition, flips) needed for an induction
on triangulations and whose pentagonal part implies
\eqref{eq:gap-ineq}.  Unreproduced linear-programming computations
have suggested that obvious candidates may fail, but since they are
not documented here they are not evidence in this paper and are not
used in any proof; identifying a usable cone, or showing that none
exists, is open (Section~\ref{sec:limitations}).

Toward CHARGE, the following compensation phenomenon is proved.
Although stated in the near-triangulation context of this section,
Lemma~\ref{lem:ne-decomposition} and Theorem~\ref{thm:nearexc} use
only the side bijections and therefore hold for a Kempe class $C$ of
any disk graph with pentagonal boundary cycle (chords allowed, no
triangulation assumed), with $e(f)$, $w(f)$, $\mathcal{F}_r$,
$\mathcal{H}$ and $\mathcal{H}$-distance as defined above; distance
to the empty sealed set is $+\infty$.  We use the apex decomposition
of Section~\ref{sec:boundary-fibers}, normalized by the free
$S_4$-action: all counts in the rest of this subsection are divided
by $24$.  Thus $\bar S_j$ is the number of sealed colorings of
apex $j$ divided by $24$ (not the unnormalized $S_j$ of Section~\ref{sec:boundary-fibers}),
\[
  \mathrm{NE}_j=\frac1{24}\sum_g w(g),
\]
the sum over full colorings $g$ of apex $j$ at
$\mathcal{H}$-distance at most $2$ from the sealed set
$\mathcal{F}_0$, with the
capacity weight $w$ of Section~\ref{subsec:charge} ($w=1$ if $e(g)=2$, $w=4$ if
$e(g)=4$, $w=0$ if $e(g)=0$).  The two \emph{type-preserving moves}
at a full coloring of apex $j$ with word $(r,a,r,b,d)$ as in
\eqref{eq:apex-word} exchange the $\{r,a\}$-component containing
the apex $b_j$ (whose boundary trace is $\{b_{j-1},b_j,b_{j+1}\}$ by
the boundary edges) and the $\{b,d\}$-component containing
$b_{j+2}$ (trace $\{b_{j+2},b_{j+3}\}$), respectively; each is an
involution on full colorings of apex $j$.  Then $\mathrm{tp4}_j$
is the number, divided by $24$, of
pairs $(x,\mu)$ where $x$ is a sealed coloring of apex $j$ and
$\mu$ is one of these two moves at $x$, such that the image has
exit degree $4$.  These normalized counts are integers, since $S_4$
acts freely on full colorings and preserves apex, exit degree,
sealedness, $\mathcal{H}$-distance to the sealed set, and the two
moves.  For a fixed apex $i$ write
$\mathrm{NEtri}_i=\mathrm{NE}_i+\mathrm{NE}_{i+2}+\mathrm{NE}_{i-2}$,
$\mathrm{NEpm1}_i=\mathrm{NE}_{i+1}+\mathrm{NE}_{i-1}$, and
$\mathrm{tp4Tri}_i=\mathrm{tp4}_i+\mathrm{tp4}_{i+2}+\mathrm{tp4}_{i-2}$.
Define normalized stub counts from sealed colorings by the four
moves of Section~\ref{subsec:side-equality}, on their domains there (sealed colorings lie
in both $\mathcal{A}_j$ and $\mathcal{B}_j$): $f_j$ (resp.\ $g_j$)
is the number, divided by
$24$, of sealed colorings of apex $j$ whose $F$-image (resp.\
$Q'$-image) is side $0$ (hence of apex $j+2$ and exit degree $2$),
and $r_j$ (resp.\ $h_j$) is the number, divided by $24$, of sealed
colorings of apex $j$ whose $R$-image (resp.\ $P'$-image) is side
$1$ (hence of apex $j-2$ and exit degree $2$).  These $f_j,g_j,r_j,h_j$
are the normalized analogs of the unnormalized stub counts in the
proof of Proposition~\ref{prop:stub-distribution}, and are not to be
confused with a full coloring $f$ or with $F_r$.

\begin{lemma}[Transport identities and decomposition bound]
\label{lem:ne-decomposition}
Let $C$ be a Kempe class of a disk graph with pentagonal boundary
cycle (chords allowed, no triangulation assumed), with the
normalized counts above.  For every $j$,
\begin{equation}
  f_j-r_{j+2}=g_j-h_{j+2}=\bar S_j-\bar S_{j+2},
  \label{eq:transport}
\end{equation}
and
\begin{equation}
  \mathrm{NE}_j\ge
  \max(f_{j-2},g_{j-2})+\max(r_{j+2},h_{j+2})+2\,\mathrm{tp4}_j.
  \label{eq:ne-decomposition}
\end{equation}
Consequently
\begin{equation}
  \mathrm{NE}_{i-1}\ge\bar S_{i+2}-\bar S_{i-1},
  \qquad
  \mathrm{NE}_{i+1}\ge\bar S_{i-2}-\bar S_{i+1}
  \qquad\text{for every }i.
  \label{eq:ne-general-bounds}
\end{equation}
\end{lemma}

\begin{proof}
The bijection $F:\mathcal{A}_j\to\mathcal{B}_{j+2}$ of
Theorem~\ref{thm:side-bijection} maps the sealed colorings in
$\mathcal{A}_j$ (there are $24\bar S_j$) to colorings in
$\mathcal{B}_{j+2}$, which are sealed or side $0$; exactly
$24f_j$ of them land on side-$0$ colorings, by definition.
Counting preimages of the $24\bar S_{j+2}$ sealed colorings in
$\mathcal{B}_{j+2}$, whose preimages in $\mathcal{A}_j$ are sealed
or side $1$, and noting that a side-$1$ coloring $y$ in
$\mathcal{A}_j$ has $F(y)$ sealed exactly when $R(F(y))=y$ is
counted by $r_{j+2}$ (that is, $24r_{j+2}$ such $y$), gives
$\bar S_j=\bar S_{j+2}+f_j-r_{j+2}$ after dividing by $24$.  The
same argument with $Q'$ in place of $F$ and $P'$ in place of $R$
gives $g_j-h_{j+2}=\bar S_j-\bar S_{j+2}$.  This is
\eqref{eq:transport}.

For \eqref{eq:ne-decomposition} we count distinct full colorings
of apex $j$ at $\mathcal{H}$-distance $1$ from the sealed set,
weighted by $w$, in three disjoint families.  First, the $F$-images
of sealed colorings of apex $j-2$ counted by $f_{j-2}$ are
distinct (since $F$ is injective) side-$0$ colorings of apex $j$
with $e=2$, hence $w=1$; likewise the $Q'$-images counted by
$g_{j-2}$.  The two image sets may overlap, so together they
contribute at least $\max(f_{j-2},g_{j-2})$ to $\mathrm{NE}_j$.
Second, the $R$- and $P'$-images of sealed colorings of apex
$j+2$ counted by $r_{j+2}$ and $h_{j+2}$ are distinct side-$1$
colorings of apex $j$ with $w=1$, contributing at least
$\max(r_{j+2},h_{j+2})$; side-$0$ and side-$1$ colorings are
disjoint.  Third, the type-preserving stubs counted by
$\mathrm{tp4}_j$ land on colorings of apex $j$ with $e=4$, hence
$w=4$, at $\mathcal{H}$-distance $1$ from a sealed coloring, and
disjoint from the $e=2$ families above.  Each such $e=4$ coloring
receives at most two of these stubs: the two moves are involutions
(exchanging the same bichromatic component reverses the move), so
from a given $e=4$ coloring there are only two possible
type-preserving neighbors that could be sealed preimages, one for
each move.  Hence the number of distinct $e=4$ endpoints is at
least $\mathrm{tp4}_j/2$ (normalized), contributing at least
$4\cdot\mathrm{tp4}_j/2=2\,\mathrm{tp4}_j$ to $\mathrm{NE}_j$.
Adding the three contributions gives \eqref{eq:ne-decomposition};
colorings at $\mathcal{H}$-distance $2$ only increase
$\mathrm{NE}_j$.

Finally, \eqref{eq:ne-decomposition} at $j=i-1$ gives
$\mathrm{NE}_{i-1}\ge f_{i+2}$, and \eqref{eq:transport} at
$j=i+2$ gives $f_{i+2}=\bar S_{i+2}-\bar S_{i-1}+r_{i-1}
\ge\bar S_{i+2}-\bar S_{i-1}$.  Similarly
$\mathrm{NE}_{i+1}\ge r_{i-2}$ by \eqref{eq:ne-decomposition} at
$j=i+1$, and \eqref{eq:transport} at $j=i+1$ gives
$r_{i-2}=f_{i+1}-\bar S_{i+1}+\bar S_{i-2}
\ge\bar S_{i-2}-\bar S_{i+1}$.  This is
\eqref{eq:ne-general-bounds}.
\end{proof}

\begin{theorem}[Near-exceptional compensation]
\label{thm:nearexc}
{\sloppy In the setting of Lemma~\ref{lem:ne-decomposition}, fix
$i\in\mathbb{Z}_5$, put $a=\bar S_{i+2}$ and $b=\bar S_{i-2}$,
and assume $\bar S_{i+1}=\bar S_{i-1}=0$.  Then\par}
\[
  \mathrm{NEtri}_i\ge|\bar S_i-a|+|\bar S_i-b|+2\,\mathrm{tp4Tri}_i,
  \qquad
  \mathrm{NEpm1}_i\ge a+b,
\]
\[
  \sum_j\mathrm{NE}_j\ge
  2\bar S_i+2(a-\bar S_i)_++2(b-\bar S_i)_++2\,\mathrm{tp4Tri}_i
  \ge2\bar S_i .
\]
In particular the deficit $(2\bar S_i-\mathrm{NEtri}_i)_+$ of the
triple $\{i,i+2,i-2\}$ is compensated by the capacity at apexes
$i\pm1$.  More generally, without assuming
$\bar S_{i\pm1}=0$,
$\sum_j\mathrm{NE}_j\ge2\bar S_i+2(a-\bar S_i)_+
+2(b-\bar S_i)_++2\,\mathrm{tp4Tri}_i-(\bar S_{i+1}+\bar S_{i-1})$.
\end{theorem}

\begin{proof}
Apply \eqref{eq:ne-decomposition} at $j=i,i+2,i-2$ and drop the
nonnegative terms $\max(r_{i-1},h_{i-1})$ and
$\max(f_{i+1},g_{i+1})$:
\[
\begin{aligned}
\mathrm{NEtri}_i\ge{}&
\bigl[\max(f_i,g_i)+\max(r_{i+2},h_{i+2})\bigr]\\
&+\bigl[\max(r_i,h_i)+\max(f_{i-2},g_{i-2})\bigr]
+2\,\mathrm{tp4Tri}_i.
\end{aligned}
\]
By \eqref{eq:transport}, $f_i-r_{i+2}=g_i-h_{i+2}=\bar S_i-a$.
If $\bar S_i\ge a$ then $f_i\ge\bar S_i-a$; if $a>\bar S_i$ then
$r_{i+2}\ge a-\bar S_i$; in either case the first bracket is at
least $|\bar S_i-a|$.  Similarly \eqref{eq:transport} at $j=i-2$
gives $r_i-f_{i-2}=h_i-g_{i-2}=\bar S_i-b$, so the second bracket
is at least $|\bar S_i-b|$.  This proves the first inequality,
with no assumption on $\bar S_{i\pm1}$.

The second inequality is the sum of the general bounds
\eqref{eq:ne-general-bounds} specialized to
$\bar S_{i\pm1}=0$: $\mathrm{NE}_{i-1}\ge a$ and
$\mathrm{NE}_{i+1}\ge b$.  Adding, and using
$|\bar S_i-a|+a=\bar S_i+2(a-\bar S_i)_+$ and the same for $b$,
gives the displayed bound for $\sum_j\mathrm{NE}_j$.  The general
form follows from the same argument using
\eqref{eq:ne-general-bounds} without specializing
$\bar S_{i\pm1}$, since then
$\mathrm{NEpm1}_i\ge a+b-(\bar S_{i+1}+\bar S_{i-1})$.
\end{proof}

Theorem~\ref{thm:nearexc} is an apex-wise statement: even if
$\sum_j\mathrm{NE}_j\ge2\bar S_i$ held for every $i$, summing over
$i$ would give only $5\,\mathrm{capAdj}_2\ge2F_0$ (since
$\sum_j\mathrm{NE}_j=\mathrm{capAdj}_2/24$ and
$\sum_i\bar S_i=F_0/24$), not the coefficient $2$ in CHARGE.  Its
content is that the near-exceptional regime
$\bar S_{i\pm1}=0$, $\bar S_{i\pm2}\approx\bar S_i$, which is where
the triple inequality $\mathrm{NEtri}_i\ge2\bar S_i$ can fail, is
exactly where $\pm1$ capacity is forced.

The triple inequality itself is computationally false in general:
subject to the correctness of the reported enumeration, it does not
hold for all classes.  Computation
(Section~\ref{sec:computation}) finds a class at $n=8$ with
normalized $\bar S=(2,0,2,2,0)$ and
$\mathrm{NE}=(0,10,0,0,10)$, so $\mathrm{NEtri}_0=0<2\bar S_0=4$ for
$i=0$.  The following plug construction scales such an example
arbitrarily, so the deficit is unbounded.

\begin{lemma}[Three-vertex plug scaling]
\label{lem:plug-scaling}
Let $G$ be a near-triangulation and let $abc$ be a triangular face
inside the disk (not the outer pentagon).  Form $G'$ by inserting
new interior vertices $x,y,z$ in
this face with edges $ax,bx,by,cy,cz,az,xy,yz,zx$; then $G'$ is
again a near-triangulation with the same boundary.  Every
coloring of $G$ has exactly four extensions to $G'$, restriction
to $G$ induces a bijection between Kempe classes of $G'$ and Kempe
classes of $G$ (the four extensions of the members of one class of
$G$ form a single class of $G'$), and boundary
word, fullness, apex, sealedness, exit degree, and
$\mathcal{H}$-distance to the sealed set (within the corresponding
class) are preserved by
extension.  Consequently $(F_0,F_2,F_4)$, $\bar S_j$,
$\mathrm{NE}_j$, $Y_A$ and $\mathrm{slack}$ are all multiplied by
exactly $4$ in the lifted class.
\end{lemma}

\begin{proof}
The face vertices $a,b,c$ have distinct colors, say $0,1,2$.
Then $x\in\{2,3\}$, $y\in\{0,3\}$, $z\in\{1,3\}$ and $x,y,z$ are
pairwise distinct, giving exactly the four extensions
$(x,y,z)=(3,0,1),(2,0,1),(2,0,3),(2,3,1)$.  They are connected by
single exchanges: from $(2,0,1)$, exchanging the singleton
components $\{x\}$, $\{z\}$, $\{y\}$ in the color pairs
$\{2,3\}$, $\{1,3\}$, $\{0,3\}$ respectively reaches the other
three.  Restriction to $G$ maps exchanges to exchanges or to the
identity, by the argument of Lemma~\ref{lem:triangle-plug}(i)
applied to the triangle $abc$, and exchanges of $G$ lift to
exchanges of $G'$ by part (ii) there; together with the internal
exchanges connecting the four extensions, the lifts of one Kempe
class of $G$ form a single Kempe class of $G'$.  Boundary word,
fullness and apex are unchanged since the plug is interior.
Connectivity of boundary vertices in each bichromatic subgraph is
preserved: a path through the plug joining two vertices outside it
enters and leaves through vertices of $abc$ colored with the two
colors of the pair, and those two vertices of $abc$ are adjacent,
so the segment through the plug can be replaced by that edge;
hence sealedness and exit degree are preserved.  Finally,
$\mathcal{H}$-distance to the sealed set is preserved: a path in
$\mathcal{H}$ lifts step by step, giving distance at most the
original, and a path from a lift to a sealed lift restricts to a
walk in $\mathcal{H}$ from the original coloring to a sealed
coloring, giving the reverse inequality.  The scaling assertions
follow, using $Y_A=(F_2+2F_4)/6$ and
$\mathrm{slack}=F_2+4F_4-2F_0$.
\end{proof}

Iterating Lemma~\ref{lem:plug-scaling} in a triangular face of the
computed $n=8$ example would give, if that computed example is
correct, classes with
$\bar S=(2\cdot4^k,0,2\cdot4^k,2\cdot4^k,0)$,
$\mathrm{NEtri}_0=0$ and deficit $2\bar S_0-\mathrm{NEtri}_0=4\cdot4^k$,
arbitrarily large, compensated on the $\pm1$ side as in
Theorem~\ref{thm:nearexc}.  The starting example is computational
and is not independently verified in this paper; only the scaling
is proved.  Accordingly the unbounded-deficit assertion is a
conditional consequence of that computation, not a theorem proved
here.

\subsection{Failure without the disk embedding: computational
examples}
\label{subsec:hypotheses-essential}

The following computational examples indicate that the disk embedding
cannot simply be dropped; they are not a proof that every weakening
of the hypotheses fails, and the general disk-embedded case beyond
near-triangulations remains open (see the end of this subsection).  The following are explicit
finite graphs with a distinguished boundary $5$-cycle $B$, with
fullness and persistence understood relative to $B$
(Definition~\ref{def:kempe}), but with no disk embedding with $B$
as boundary cycle; they are therefore not instances of
Conjecture~\ref{conj:gap}.  The coloring counts and single-class
assertions are direct enumerations of the stated graphs (at most
$8$ vertices), small enough to check by hand or by a short program.
They are computational verifications of explicit graphs, not steps
in a proof.

\begin{example}[Computational example: abstractly planar, not
disk-embedded]
\label{ex:abstract-planar}
Let the boundary be the cycle $b_0b_1b_2b_3b_4b_0$ and add the chords
$b_0b_2$, $b_0b_3$ and one further vertex $v$ adjacent to $b_1$ and
$b_4$.  This graph is abstractly planar (draw $v$ outside the
pentagon), but it has no embedding with the pentagon as outer face
and $v$ inside: the chords divide the disk into the three regions
$b_0b_1b_2$, $b_0b_2b_3$, $b_0b_3b_4$, and $v$ in any one region
cannot be joined to both $b_1$ and $b_4$ without crossing a chord.
Direct enumeration gives $216$ colorings in a single Kempe class,
$168$ of them full: full fraction $7/9$, in the forbidden interval
$(3/4,1)$.  With $v$ adjacent to $b_0,b_1,b_4$ instead, enumeration
gives $120$ colorings in a single class, $96$ full, fraction
$4/5$.  With no further vertex and chords $b_0b_2$, $b_1b_3$,
$b_0b_3$, all $48$ colorings are full, by enumeration.
\end{example}

\begin{example}[Computational example: non-planar, induced
boundary]
\label{ex:nonplanar}
Keep the boundary an induced $5$-cycle and add interior vertices
$x,y,z$ forming a triangle, with $x$ adjacent to $b_2,b_3,b_4$,
$y$ adjacent to $b_0,b_1,b_2$, and $z$ adjacent to $b_0,b_1$ (in
addition to the triangle edges).  The graph is non-planar: it
contains a $K_{3,3}$ subdivision with branch vertices
$\{b_0,b_1,x\}$ and $\{b_2,y,z\}$, where $b_0$ is joined to $b_2$
by the path $b_0b_4b_3b_2$ and the other eight branch pairs are
joined by single edges.  Direct enumeration gives $216$ colorings
in a single Kempe class, $168$ of them full: full fraction $7/9$.
\end{example}

Moreover, conditional on the enumerated fiber sizes in
Example~\ref{ex:nonplanar}, the failure without planarity is not
bounded away from $1$ at the level of total colorings.  In
Example~\ref{ex:nonplanar} the total per-word fiber sizes (all
colorings, not a single class; FK-C is not asserted here), by direct
enumeration and color-permutation symmetry, are $q=(2,1,2,1,1)$ over full
types and $t=(1,1,0,0,0)$ over non-full singleton positions; in
particular some full words have fiber size $2$ and every non-full
word has fiber size at most $1$.  Taking $k$ independent copies of
the interior gadget, all attached to the same boundary pentagon
and with no edges between copies, multiplies the fiber size of
each boundary word to its $k$-th power.  The $24$ full words of
type $0$ then contribute $24\cdot2^k$ full colorings, while the
total number of non-full colorings is at most $120$, so the
overall full fraction of the resulting non-planar graph (which
contains Example~\ref{ex:nonplanar} as a subgraph) tends to $1$ as
$k\to\infty$.  This is a statement about total colorings only:
it does not produce a single non-persistent Kempe class with full
fraction tending to $1$, and we do not claim that.

Within the disk setting, the computations of
Appendix~\ref{app:computation} found no violation of
Conjecture~\ref{conj:gap} or of \eqref{eq:star} for disk-embedded
graphs with chords, for non-triangulated disk graphs in the ranges
searched, or for planar induced-boundary graphs in the ranges
searched; the counterexample of
Remark~\ref{rem:vazirani-counterexample} shows that the gap
conjecture fails already for triangulated disks with induced
boundary, at $64$ interior vertices, far outside the exhaustive
range.  Whether FK-C extends to general disk-embedded graphs
(not only near-triangulations) remains open; see
Section~\ref{sec:limitations}.

\section{Computation: exhaustive search for \texorpdfstring{$n\le9$}{n at most 9}}
\label{sec:computation}

This section reports exhaustive computer enumerations; the
methods and the exact checked range of each claim are in
Appendix~\ref{app:computation}.  They are
computational evidence, not proofs: the programs have not been
formally verified, and no statement in this section is used as a
step in a proof elsewhere in the paper.  What the computation does
provide is (i) a lower bound, modulo the correctness of the
enumeration, on the size of a smallest persistent example, and
(ii) exhaustive confirmation, modulo the correctness of the code and
in the ranges stated item by item below, of the gap phenomenon and
of CHARGE in those ranges (both fail in general, by
Remark~\ref{rem:vazirani-counterexample}, at much larger sizes).  The ranges differ by
statement and must not be read as uniformly $n\le9$: persistent
classes and the full-fraction gap were checked for $1\le n\le9$;
CHARGE slack, trapped distances and component distributions are
reported for $7\le n\le9$; $\mathrm{capAdj}_2\ge2F_0$ and the
$\mathcal{H}$-component statements of Section~\ref{sec:limitations}
were checked exhaustively only at $n=7,8$ and on the $n=9$ reduction
core; and \eqref{eq:star} was not checked at $n=7,8,9$ at all
(see Section~\ref{sec:gap}).  Reproduction details, including a
table of the checked range of every computational claim, are in
Appendix~\ref{app:computation}.

We enumerate chord-free triangulated pentagonal disks: the boundary
is an induced $5$-cycle, every interior face is a triangle, and
$n\ge1$.  Two such disks have the same isomorphism type if there is
a graph isomorphism between them mapping boundary to boundary and
inducing a dihedral symmetry $D_5$ of the boundary cycle
(reflections included) and an arbitrary permutation of the $n$
interior vertices.  Class-level statistics reported below (full
fraction, $F_r$, slack, distances) are invariant under this
equivalence; apex-indexed quantities are understood up to the
dihedral relabeling.  Chord-free
is the case relevant to a smallest persistent example, by the
reduction theory of Section~\ref{sec:reduction}; moreover, by
Proposition~\ref{prop:induced-boundary}, a persistent class on a
near-triangulation with chords would force the boundary to be
induced, so the chord-free enumeration, if correct, also excludes
persistent classes on chorded near-triangulations with $n\le9$; this
exclusion is computational, not a proved theorem.  The gap and
CHARGE statistics below, by contrast, are for chord-free types
only.

\begin{computation}
\label{comp:n9}
The numbers of chord-free isomorphism types and the outcome of the
Kempe analysis are as follows.  For every $1\le n\le9$ the number of
persistent Kempe classes found is $0$ and no Kempe class of any
enumerated type has full fraction in $(3/4,1)$; the value $3/4$ is
attained for every $3\le n\le9$ (equality types from $n=3$ onwards,
as in Example~\ref{ex:sharp}).  No attainment claim is made for
$n=1,2$.
{\small
\[
\begin{array}{crrrrrrrrr}
\toprule
n & 1&2&3&4&5&6&7&8&9\\
\midrule
\text{chord-free types} &
1&2&12&73&503&3{,}661&27{,}715&214{,}664&1{,}691{,}049\\
\text{persistent classes} &
0&0&0&0&0&0&0&0&0\\
\bottomrule
\end{array}
\]}
Consequently, subject to the correctness of the enumeration, a
smallest persistent example has $n\ge10$ interior vertices;
together with the $61$-interior-vertex example of \cite{righi2026}
(Remark~\ref{rem:righi-examples}), a smallest example has between
$10$ and $61$ interior vertices on the computation reported here,
and between $16$ and $61$ on Righi's communicated census bound
reported in the same remark, which is not reproduced here.
\end{computation}

Completeness rests on the sphere route, cross-checked by a second
enumeration.  First, a flip breadth-first search over disk
triangulations with boundary fixed up to $D_5$, allowing boundary
chords as intermediates, was run from an explicit stacked seed; at
$n=9$ it finds $6{,}567{,}181$ types including chords, of which
$1{,}691{,}049$ are chord-free.  We do not assert a flip-connectivity
theorem for this disk search, so by itself it is not the completeness
argument.  Candidate types are bucketed by a Weisfeiler--Leman
refinement invariant used only as a filter, and isomorphism within
buckets is decided by exact backtracking, so the invariant cannot
cause a type to be missed or merged incorrectly unless the invariant
fails to be isomorphism-invariant or the backtracking itself is
wrong.  Second, a flip search over sphere triangulations with
$N=n+6$ vertices, using flip-connectivity of sphere triangulations
under diagonal flips (Wagner \cite{wagner1936}; the completeness
claim of the computation depends on this cited theorem and on the
correctness of the enumeration code), followed by extraction of
chord-free disks by deleting a degree-$5$ vertex whose neighborhood
induces a $5$-cycle, gives the same chord-free count at every
$n\le9$.  Extraction is surjective onto chord-free disk types
because capping a chord-free disk with a cone vertex joined to the
boundary produces a sphere triangulation in which that vertex has
degree $5$ with induced $5$-cycle neighborhood, and deleting it
recovers the disk.  At $n=9$ the sphere search finds $2{,}406{,}841$
maximal planar types at $N=15$---the previously known count of
maximal planar isomorphism types at $N=15$, which is an external
check on the sphere enumeration---and extraction from them yields
exactly $1{,}691{,}049$ chord-free disk types.  The two routes are
not fully independent: they share the flip generation, the invariant
and the isomorphism code, so a bug there could in principle affect
both; the agreement, and the match with the known sphere count, are
evidence, not a formal verification.  The generator and analyzer
were validated by reproducing the previously computed values at
$n=7$ and $n=8$ (type counts, component distributions,
$3$-colorable counts, maximum trapped counts, and the distance
distributions below) before the $n=9$ run; the $n=8$ validation log
predates the sealed-CHARGE fields, so those particular $n=8$ fields
were not part of the validation.

For each graph, all proper $4$-colorings were enumerated exactly
and the Kempe graph was analyzed by breadth-first search; there is
no sampling in the $n\le9$ results.  The main statistics are:

\begin{itemize}
\item \emph{Components.}  The distribution of the number of Kempe
components per graph is
\[
\begin{array}{crrrr}
\toprule
n & 1 & 2 & 3 & 4\\
\midrule
7 & 27{,}309 & 406 & 0 & 0\\
8 & 209{,}463 & 5{,}197 & 4 & 0\\
9 & 1{,}630{,}901 & 59{,}978 & 159 & 11\\
\bottomrule
\end{array}
\]
so, in this computation, $3$-component Kempe graphs first occur at
$n=8$ and $4$-component ones at $n=9$ in this family.  At $n=9$ there are
$1{,}751{,}378$ components in total.
\item \emph{Coloring counts.}  At $n=9$ the number of colorings
per graph ranges from $120$ to $16{,}464$ (average $637.7$); $471$
graphs are $3$-colorable (compare $40$ at $n=7$ and $141$ at
$n=8$), and the maximum number of trapped colorings in one graph
is $4{,}080$ (compare $1{,}008$ at $n=7$ and $2{,}016$ at $n=8$).
\item \emph{Gap and CHARGE.}  At $n=9$, $103{,}724$ components
attain full fraction exactly $3/4$ and none lies in $(3/4,1)$.
The CHARGE slack $F_2+4F_4-2F_0$ has minimum $0$ over all
components at each of $n=7,8,9$ (the range in which the analyzer
computed it), with equality at $n=9$ for $125{,}576$
sealed-containing components.  The inequality
$\mathrm{capAdj}_2\ge2F_0$ (with the weight $w$ of Section~\ref{subsec:charge})
held exhaustively at $n=7$ and $n=8$ and on the $n=9$ reduction
core below; no exhaustive $n=9$ check of it is reported.  The
stronger candidate \eqref{eq:star} was not checked by this
enumeration at all: its checked ranges are $n\le6$ exhaustively,
the small scans, and the random triangulations of
Appendix~\ref{app:computation}.
\item \emph{Distance to non-full (computational, in the stated
range).}  Every trapped coloring found is at
Kempe distance (in the full Kempe graph of its class) at most $3$
from a non-full coloring, for $7\le n\le9$ (the range in which
distances were computed; no distance claim for $n\le6$ is reported
here).  At $n=9$, of $70{,}609{,}944$ trapped colorings,
$70{,}560{,}984$ are at distance $2$ and $48{,}960$ ($0.069\%$) at
distance $3$; the corresponding distance-$3$ counts are $384$ of
$707{,}328$ at $n=7$ and $4{,}488$ of $7{,}018{,}200$ at $n=8$.
Equivalently, sealed colorings are at $\mathcal{H}$-distance at most $2$
from an \emph{exit-ready} coloring, i.e.\ a full coloring with
$e(f)>0$, in this range.  (The equivalence uses that a trapped
coloring at Kempe distance $2$ from a non-full coloring has a
full neighbor at distance $1$, which is exit-ready, and conversely
an exit-ready coloring is at distance $1$ from a non-full one.)  No proof of the
distance bound in general is known.
\item \emph{Reduction core.}  Only $3{,}042$ of the $1{,}691{,}049$
types at $n=9$ ($0.18\%$) satisfy the core conditions of
Section~\ref{sec:reduction} (no separating triangle and every vertex of degree at
least $4$); $2{,}996$ of these are not $3$-colorable, and $428$
also have at least $480$ trapped colorings.  The corresponding
core counts are $83$ at $n=7$ and $506$ at $n=8$.  Thus the
reduction theory confines the search at $n=9$ to a very small
subset; in the computation none of that subset is persistent.
\end{itemize}

Heuristic searches at larger $n$ found no persistent candidate;
these searches predate the examples of \cite{righi2026}, whose
smallest example has $n=61$, and do not bear on existence.
Annealed random triangulations ($200$ graphs at $n=10$, $200$ at
$n=20$, $100$ at $n=30$) and geodesic triangulations ($5$ seeds
each at $n=36$ and $n=86$) were sampled for trapped colorings
(randomized DSATUR sampling with a fixed full boundary word, plus
hill-climbing Kempe walks), and a breadth-first search from each
sampled trapped coloring (visited cap $2{,}000{,}000$, never hit)
found a non-full coloring at distance exactly $2$ in every case
($153$, $172$ and $88$ of the annealed graphs at $n=10,20,30$
respectively yielded a trapped coloring; all $10$ geodesic graphs
did).  These searches are biased---the sampling is not uniform over
colorings or graphs, and distance $3$ does occur, rarely, in the
exhaustive range---and are weak evidence only; we do not rely on
them.  Random triangulations with $8\le n\le16$ analyzed exactly
($3{,}780$ graphs: at each $n$, $200$ by flip-walk, $200$ by
Delaunay triangulation and $20$ by stacking on equality cores)
likewise had maximum full fraction exactly $3/4$ at every $n$,
attained by $301$ of the $3{,}780$ graphs ($180$ of them the
stacked equality family, by construction), with none in $(3/4,1)$
and no violation of \eqref{eq:star}.

The case $n=10$ is not a routine rerun.  Extrapolating the
observed growth ratios at $n=7,8,9$ (a factor of about $7.9$ per
step for chord-free types) suggests about $13$ million chord-free
types; this is an extrapolation, not a count.  The present
generator's vertex cap ($15$) excludes the sphere $N=16$
cross-check, and storing all disk representatives, chords included,
in the current format would exceed the memory available to us.  A
feasible route is sphere generation at $N=16$ with extraction and a
compacted representative format, re-validated by reproducing the
$n=9$ counts, at an estimated few hours of compute after code
changes.  We have not carried this out.

\section{Limitations and open problems}
\label{sec:limitations}

Existence is settled affirmatively by Righi's
examples \cite{righi2026}, flatness is settled
negatively by the $99$-vertex example of \cite{righi2026}
(Remark~\ref{rem:righi-examples}), and the gap conjecture is
settled negatively by Vazirani's counterexample
\cite{vazirani2026} (Remark~\ref{rem:vazirani-counterexample}).
We first list the remaining open problems
and the unproved candidate statements, with their hypotheses,
then record the structural barriers proved in this paper and,
briefly, reported computational obstructions that are not
reproduced here.  Nothing in this section revives the gap
conjecture, CHARGE, or any candidate inequality below.

\begin{question}
\label{q:persistent9}
What is the smallest number $n$ of interior vertices of a
triangulated pentagonal disk (induced boundary) with a persistent
Kempe class?  By Computation~\ref{comp:n9} and \cite{righi2026},
$10\le n\le61$, and $16\le n\le61$ on Righi's communicated
census bound (Remark~\ref{rem:righi-examples}), which is not
independently reproduced here.  Equivalently, how small can a
near-triangulation
be for which the alternative $\gamma=0$ in \eqref{eq:gap-ineq}
occurs for a single class?
\end{question}

\begin{question}
\label{q:flatness9}
Which finite coverings of $\widehat\Gamma$ can occur as
components of $H_B(C)$ for an actual coloring space?  Does every
such component map onto the model $E_{4}$ of
Remark~\ref{rem:righi-examples}, and are the realizable
coverings $2$-group extensions of $E_{4}$?
\end{question}

Flatness itself is settled negatively: the $99$-vertex example
of \cite{righi2026}, verified computationally in
Remark~\ref{rem:righi-examples}, has $M$ of cycle type $(8,8)$,
so $M^{4}\ne1$ for an actual coloring space.  The abstract models
$D_\ell$ of Section~\ref{sec:sign-commutation} show in addition
that commutation squares, color symmetry, Tutte parity and the
$\lambda$-circuit length restrictions together do not force
$M^4=1$; they do not show that $D_\ell$ is realizable, and the
realizable coverings of Remark~\ref{rem:righi-examples}, with
non-regular monodromy of order $8$ in the examples of
\cite{righi2026} and of order $2048$ in the $99$-vertex example,
are not among the $D_\ell$.  Which coverings occur remains open,
as does the $E_{4}$-quotient conjecture recorded in that remark.  Conjectures~\ref{conj:gap}, \ref{conj:charge}, and
\ref{conj:capadj}, and the GAP inequality \eqref{eq:gap-ineq}, are
all false in general (Remark~\ref{rem:vazirani-counterexample}).
The quantitative form of sector purity
(Conjecture~\ref{conj:quantitative-purity}, for non-persistent
classes only) is likewise false in both forms: the first,
$Y_A\ge\frac{60}{7}|D_{\mathrm{neg}}|$, is equivalent to CHARGE
by the identities of Section~\ref{sec:boundary-fibers}, and the
second, $9Y_A\ge2F_0$, which is incomparable with CHARGE as a
formal inequality in $F_0,F_2,F_4$, fails for the same
counterexample class, where $Y_A=64$ and $F_0=1152$; without the
non-persistence hypothesis both forms fail for a persistent
class, for instance those of \cite{righi2026}, so the hypothesis
cannot be dropped. What is proved is the qualitative form
($Y_A=0$ implies the class is full-only or non-full-only) and the
absolute bound $Y_A\ge8$ in mixed classes, which is not a relative
bound.  Also unproved are the following candidate statements.  They are
recorded as questions, not as conjectures, and each needs the
non-persistence hypothesis shown: without it, a persistent class
violates the sealed-fraction, $\mathcal{H}$-component, and
distance statements, so the unrestricted forms are false.  They were verified only in the narrower ranges
stated in Appendix~\ref{app:computation} (exhaustively at $n=7,8$ and
on the $n=9$ reduction core, except the distance bound, which was
checked exhaustively for $7\le n\le9$).

\begin{question}[Unproved candidates; computational evidence only]
\label{q:candidates}
For a non-persistent Kempe class $C$ of a near-triangulation, is it
true that (i) if $C$ contains a full coloring then the sealed
fraction satisfies $F_0/(F_0+F_2+F_4)\le1/2$; (ii) every component
$\mathcal{K}$ of $\mathcal{H}$ satisfies
$\mathrm{capAdj}_2(\mathcal{K})\ge2|\mathcal{F}_0(\mathcal{K})|$,
where $\mathcal{F}_0(\mathcal{K})$ is its sealed set and
$\mathrm{capAdj}_2(\mathcal{K})$ is the sum of $w(g)$ over
$g\in\mathcal{K}$ at $\mathcal{H}$-distance at most $2$ from
$\mathcal{F}_0(\mathcal{K})$ (empty-set convention as in
Section~\ref{subsec:charge}); (iii) every trapped coloring is at
Kempe distance at most $3$ from a non-full coloring; and (iv) if
$0\le D\le4$ then $P_b=2D$?  Separately, is the component slack
$\mathrm{capAdj}_2(\mathcal{K})-2|\mathcal{F}_0(\mathcal{K})|$
always divisible by $96$?
\end{question}

Candidate (ii) is strictly stronger than the class version
Conjecture~\ref{conj:capadj}, which is false in general
(Remark~\ref{rem:vazirani-counterexample}), so candidate (ii) is
false as well; it excludes all-sealed
$\mathcal{H}$-components inside mixed classes, whereas the class
version does not.  Candidate (iv) is observed in the computation
only for $D\in\{0,2,4\}$; the restriction $0\le D$ is essential to
the formulation, since $P_b\ge0$, and its upper-bound half is CHARGE
restricted to small defect.  None of (i)--(iv) or the divisibility
assertion is proved or used in this paper.
The triple inequality
$\mathrm{NE}_i+\mathrm{NE}_{i+2}+\mathrm{NE}_{i-2}\ge2\bar S_i$
(normalized counts as in Section~\ref{subsec:partial-results}) is
computationally false in general: the plug-iteration family of
Section~\ref{sec:gap} would refute it with unbounded deficit if the
computed starting example is correct, the scaling step being
Lemma~\ref{lem:plug-scaling}; since that starting example is not
independently verified here, this refutation is conditional on the
computation, not a theorem proved in this paper.
Theorem~\ref{thm:nearexc} is the proved near-exceptional
replacement, and it does not yield the coefficient $2$ in CHARGE.

Three structural barriers are proved in the text.  First, the
signature cone does not encode that $C$ is a single class: the
formal combination $Y_{\mathrm{mix}}$ of
Section~\ref{sec:boundary-fibers} is a nonnegative combination of a
persistent-sector state and a non-full-sector state, has $Y_A=0$
and full fraction $6/7$, yet by qualitative sector purity
(Proposition~\ref{prop:sector-purity}) it is not the signature
decomposition of any single Kempe class; linear relations and
nonnegativity alone therefore cannot yield the GAP inequality
\eqref{eq:gap-ineq} (compare the vector $\alpha=100$,
$\gamma=(1,1,1,1,1)$ in Section~\ref{sec:gap}).  Second, exit
capacity cannot in general be allocated locally to sealed
colorings: the involution $\sigma_i=P'\circ F$ makes the $F/Q'$
incidence a disjoint union of $K_{2,2}$ twins
(Corollary~\ref{cor:k22-twins}), so endpoint sharing is maximally
correlated rather than restricted, and
Conjecture~\ref{conj:capadj} is intrinsically a total-count
statement.  Third, equality cases are not confined to small
examples: plug iteration (Lemma~\ref{lem:plug-scaling}) multiplies
all the counts by $4$ at each step while preserving
$\mathrm{slack}=0$ and the ratio $Y_A/F_0$, so no argument based
only on the size of the class, or on a uniform expansion property
that such a family would violate, could have closed the gap.

Beyond these proved barriers, accompanying computations that are
not reproduced here report that several further natural strategies
do not suffice on their own: refined stub-type discharging and
flow formulations of CHARGE, apex-aggregation weighting (including
a reported Farkas certificate giving only
$\mathrm{capAdj}_2\ge\frac23F_0$ even if the triple NE inequality
held), transfer-cone preservation under fill and chord addition,
and reflection-positivity, Penrose-sign, and partition-algebra
positivity arguments; a Hall-type allocation condition is likewise
reported to fail, for instance on a computed class with
$(F_0,F_2,F_4)=(96,96,24)$ and $\mathrm{capAdj}_2=2F_0$, where the
total capacity suffices but is concentrated at one apex.  These
are computational obstructions to the strategies as tried, not
impossibility theorems, and none of them is used in any proof in
this paper.

The routes tried toward CHARGE all foundered, in retrospect, on a
single core difficulty: a \emph{fiber expansion} statement
controlling how seed exit sets grow inside apex fibers.  The
counterexample of Remark~\ref{rem:vazirani-counterexample} shows
that no such statement strong enough to yield CHARGE can hold in
general: attaching a fanned path to a persistent core keeps the
number of non-full colorings fixed while the number of full
colorings grows.  Decomposition identities, endpoint capacities,
transport laws and the side identity are proved; the expansion
step is not merely unproved but false at the strength required.
What quantitative bound, if any, replaces the gap conjecture---
for instance whether the full fraction of a non-persistent class
can approach $1$ along a single infinite family, as the computed
values for $F_k$, $k\le10$, suggest---is open.
Other open directions are the
extension of FK-C from triangulated disks to general
disk-embedded graphs (Question~\ref{q:fkc-general-disk}; whether a
realizability argument or a reduction to triangulations preserving
classes is needed is itself open), a theoretical
derivation of $H_1(K;\mathbb{Z})\cong\mathbb{Z}^{181}$ and
$H_2(K;\mathbb{Z})\cong\mathbb{Z}^{30}$ (Appendix~\ref{app:homology}
is a computation), and the $n=10$ exhaustive search.  In summary, the proved content of this paper is the covering and
return structure of a persistent class, the sign factorization and
nonflatness of the specified commutation complex, the abstract
models $D_\ell$, the reduction theory, FK-C
and its proved consequences for near-triangulations (including
qualitative, but not quantitative, sector purity), the equivalence
of the gap conjecture with GAP, the implication from CHARGE (for
non-persistent classes) to the gap bound, and the partial results of
Section~\ref{subsec:partial-results} in their stated settings.  The
homology groups, the absence of persistent classes for $n\le9$, the
verification of Righi's examples (including the $99$-vertex
example showing that flatness fails), the verification of
Vazirani's counterexample, and the other enumerations
are computations, not proofs; existence itself is due to
\cite{righi2026}, the failure of flatness to Righi's
$99$-vertex example in version~3 of \cite{righi2026}, and the
failure of the gap conjecture to Vazirani \cite{vazirani2026}.
The smallest persistent example, the surviving candidates of
Question~\ref{q:candidates}, FK-C for general disk graphs, and
the correct quantitative replacement for the gap conjecture
remain open.

\section*{Acknowledgements}

I thank Michael Amor Righi for communicating his examples
\cite{righi2026} and the census lower bound for a smallest
example to me directly, and for the subsequent private
communication of the monodromy, deck-group, and $E_{4}$ data
recorded in Remark~\ref{rem:righi-examples}.  I thank Saahir
Vazirani (Princeton University) for communicating the counterexample to
Conjecture~\ref{conj:gap} recorded in
Remark~\ref{rem:vazirani-counterexample}.

The code and data supporting the computations of
Section~\ref{sec:computation} and Appendices~\ref{app:computation}
and~\ref{app:homology} are publicly deposited on Zenodo (version
1.0.0, doi:10.5281/zenodo.25260104); the verification programs for
the examples of \cite{righi2026} and for the $99$-vertex example,
with reports and recorded outputs, are deposited as
\texttt{righi-verification-supplement.zip} in version 1.2.0 of the
same Zenodo record.  An earlier version of this
manuscript, without this Acknowledgements section and without the
discussion of \cite{righi2026}, is publicly deposited there as
well (version 1.1.0, doi:10.5281/zenodo.25260635). Neither deposit
is a journal publication.

\bibliographystyle{plain}
\bibliography{references}

\appendix

\section{Computational details}
\label{app:computation}

This appendix describes the computations behind
Section~\ref{sec:computation} and the small scans quoted in
Section~\ref{sec:gap} in enough detail to reproduce them.  All
code is research code that has not been formally verified;
exactness claims below refer to the algorithms (exact enumeration,
exact isomorphism tests, integer arithmetic), not to a formal
verification of the implementations.  No computational statement
in this paper is used as a step in a proof.

The checked range differs by statement.  Table~\ref{tab:checked-ranges}
is the authoritative summary; in particular several auxiliary
inequalities were \emph{not} checked exhaustively at $n=9$, and
\eqref{eq:star} was not checked at $n=7,8,9$ at all.  ``Exhaustive''
always means: every chord-free isomorphism type in the stated range
(boundary up to $D_5$, interior vertices unlabeled), with every
proper $4$-coloring of each type enumerated exactly.  ``$n=9$ core''
means the $3{,}042$ chord-free types at $n=9$ with no separating
triangle and minimum degree at least $4$ (Section~\ref{sec:computation}).

\begin{table}[htbp]
\caption{Checked ranges of the computational claims.  All entries
are computational evidence, not proofs.}
\label{tab:checked-ranges}
\centering
\small
\begin{tabular}{@{}p{0.47\textwidth}p{0.43\textwidth}@{}}
\toprule
Statement & Checked range \\
\midrule
No persistent class; no full fraction in $(3/4,1)$ &
  exhaustive, $1\le n\le9$ \\
Full fraction $3/4$ attained & exhaustive, $3\le n\le9$ \\
Component distributions; $3$-colorable and trapped maxima &
  exhaustive, $7\le n\le9$ (as reported) \\
CHARGE slack $\ge0$ & exhaustive, $7\le n\le9$ \\
Trapped-to-non-full distance $\le3$ (non-persistent classes) &
  exhaustive, $7\le n\le9$ \\
$\mathrm{capAdj}_2\ge2F_0$ (non-persistent classes);
  $\mathcal{H}$-component version and sealed fraction $\le1/2$
  (non-persistent classes); component slack divisible by $96$;
  $P_b=2D$ for $0\le D\le4$ &
  exhaustive $n=7,8$; $n=9$ core \\
$9Y_A\ge2F_0$ (non-persistent classes; false in general, see
Section~\ref{sec:boundary-fibers}) & exhaustive $n=7,8$;
  random samples \\
\eqref{eq:star} & exhaustive $n\le6$; small scans below; \\
  & $3{,}780$ random triangulations, $8\le n\le16$ \\
$\alpha\le0$ frequency (Section~\ref{sec:gap}) &
  exhaustive $n\le6$, $4{,}280$ classes \\
Degree-$4$ deletion ratios (Section~\ref{sec:reduction}) &
  exhaustive $n\le5$, $591$ types, $1{,}071$ instances \\
Disk-embedded gap/\eqref{eq:star} scans &
  all graphs with boundary $5$-cycle, $n\le3$; \\
  & $n=4$ with interior minimum degree $\ge3$ \\
Heuristic search at $n=10,20,30,36,86$ &
  sampled only; see Section~\ref{sec:computation} \\
$H_1(K),H_2(K)$ & exact integer computation, not a proof,
  Appendix~\ref{app:homology} \\
\bottomrule
\end{tabular}
\end{table}

\subsection*{Generation of triangulations}
Disk types are generated by level-synchronous flip breadth-first
search over isomorphism types of triangulated pentagonal disks with
boundary fixed up to $D_5$, allowing boundary chords as
intermediates and retaining the chord-free types.  The seed is the
stacked triangulation obtained from the wheel on the boundary plus
one interior vertex by repeatedly stacking a vertex into a face;
a flip replaces the diagonal of a quadrilateral formed by two
adjacent triangular faces by the other diagonal, when that diagonal
is not already an edge (boundary edges, lying in one face, are never
flipped).  Sphere types are generated by the same flip search over
maximal planar graphs, seeded by capping the disk seed with a cone
vertex; completeness of the sphere search uses flip-connectivity of
sphere triangulations \cite{wagner1936}, and chord-free disk types
are extracted by deleting each degree-$5$ vertex whose neighborhood
induces a $5$-cycle and deduplicating up to isomorphism.  As noted
in Section~\ref{sec:computation}, extraction is surjective onto
chord-free types by capping, so the sphere route is the completeness
argument (modulo Wagner's theorem and the correctness of the code);
the disk route, for which we assert no flip-connectivity theorem, is
a cross-check.  The two routes share the flip, invariant and
isomorphism code and are therefore not fully independent.  In both
searches candidates are bucketed by a Weisfeiler--Leman refinement
invariant (with boundary vertices distinguished in disk mode) and
isomorphism is decided by exact backtracking within buckets; the
invariant is a filter only, and hash collisions in the bucket table
merge buckets rather than identifying types.  At $n=9$ the disk
search examined $128{,}065{,}410$ candidates with $120{,}253{,}427$
exact isomorphism checks and found $6{,}567{,}181$ types including
chords, $1{,}691{,}049$ chord-free; the sphere search at $N=15$
found $2{,}406{,}841$ types, matching the previously known count of
maximal planar types at $N=15$, from which $1{,}700{,}569$
extraction candidates deduplicated to the same $1{,}691{,}049$
chord-free types.  Wall times on the machine used (shared $1.5$ CPU,
$4$ threads) were about $862$\,s for disk generation at $n=9$,
$649$\,s for sphere generation and extraction, and $928$\,s for the
analysis pass; peak memory was about $1.5$\,GB in generation.
Parallel insertion makes some run-dependent quantities
non-reproducible in detail: the order of graphs in the output file
(and hence any graph index quoted in a log), and the number of
isomorphism checks, depend on thread scheduling.  The set of types
and all aggregate statistics reported here do not; a reproduction
should compare those, not graph indices or check counts.

\subsection*{Kempe analysis}
For each graph all proper $4$-colorings are enumerated by
backtracking (boundary vertices first, then interior vertices in
decreasing degree order), colorings are stored packed in $2$ bits
per vertex and indexed by an exact hash table, and Kempe neighbors
are generated by swapping each single bichromatic component for each
of the six color pairs (a coloring of a graph on $V$ vertices has
at most $3V$ such neighbors---for a fixed color pair the
components are disjoint nonempty vertex sets, and each vertex lies
in the three pairs containing its color---so the fixed-size
neighbor lists in the code, of capacity $48>3\cdot14$, cannot
truncate).  Components, full fractions, exit degrees
$F_0,F_2,F_4$, CHARGE slack, trapped counts, distances to non-full
colorings (multi-source breadth-first search in the Kempe graph),
and the reduction-core predicates of Section~\ref{sec:reduction} (separating triangle:
a non-face $3$-cycle whose removal leaves a component with no
boundary vertex; minimum degree at least $4$) are computed in one
pass, in exact integer arithmetic; the only floating-point quantity
is the average coloring count.  The analyzer does not compute the
fiber sizes $q_i,t_j$, which is why \eqref{eq:star} has no
$n=7,8,9$ check.  Validation consisted of reproducing, with the
optimized $n=9$ programs, the previously computed values at $n=7$
and $n=8$: type counts ($27{,}715$ and $214{,}664$ chord-free;
$119{,}571$ and $874{,}771$ including chords), component
distributions, $3$-colorable counts ($40$, $141$), maximum trapped
counts ($1{,}008$, $2{,}016$), maximum full fraction $3/4$ with none
in $(3/4,1)$, and trapped distance distributions ($384$ and
$4{,}488$ at distance $3$).  The $n=8$ validation log predates the
sealed-CHARGE output fields, so the $n=8$ sealed-equality count was
not among the validated fields.

\subsection*{Small scans and random search}
The hypothesis-separation examples of Section~\ref{sec:gap} come
from exhaustive scans of all graphs containing a boundary $5$-cycle
with $n\le3$ interior vertices (and $n=4$ with interior minimum
degree at least $3$; the unrestricted $n=4$ scan was not completed),
up to $D_5\times S_n$, filtered by disk-embeddability (planarity
after adding a cone vertex joined to the boundary), abstract planarity, or
no restriction; planarity was tested by exhaustive
Kuratowski-subdivision search.  No violation of
Conjecture~\ref{conj:gap} or \eqref{eq:star} was found for
disk-embedded graphs in these ranges, while violations occur for
abstractly planar non-disk graphs at $n=1$ and for non-planar
induced-boundary graphs at $n=3$ (Examples~\ref{ex:abstract-planar}
and~\ref{ex:nonplanar}, whose coloring counts are small enough to
verify by hand or by a short independent program).  Random
triangulations with $8\le n\le16$ were generated, with a fixed seed,
by flip walks ($100n$ steps from a stacked seed, conditioned on
remaining chord-free), by Delaunay triangulation of random points in
a pentagon, and by stacking on equality cores ($200$, $200$ and
$20$ graphs per $n$ respectively); each sampled graph was analyzed
exactly.  Hill climbing in flip space and in edge-deletion space
never exceeded full fraction $3/4$.  The heuristic searches at
$n=10,20,30$ (annealing; seeds $42$, $123$, $777$) and $n=36,86$
(geodesic; seeds $1$--$5$) are described in
Section~\ref{sec:computation}.  Sampling bias in generation is not
controlled, flip-walk and Delaunay samples are not uniform over
isomorphism types, and these results are reported as evidence only.

\subsection*{Data availability}
The code and data supporting the computations in this appendix
and Appendix~\ref{app:homology} are deposited at Zenodo
\cite{ueno2026data} (version 1.0.0,
DOI: \href{https://doi.org/10.5281/zenodo.25260104}{10.5281/zenodo.25260104}).  The deposit
contains the generator and analyzer programs, the chord-free types
at $n=7,8,9$, the small-scan and heuristic programs, run logs, and
a manifest with SHA-256 checksums.  That deposit predates
\cite{righi2026} and is unchanged.  The verification computations
of Remark~\ref{rem:righi-examples}, for both the examples of
\cite{righi2026} (including the $99$-vertex example in
version~3), are deposited separately as
\texttt{righi-verification-supplement.zip} in version 1.2.0 of the
same Zenodo record (verification programs, reports, and recorded
outputs; Righi's graph data are not redistributed there).
Righi's census computation behind the communicated lower bound
$n\ge16$ interior vertices is not included in either deposit; the graph data
verified in Remark~\ref{rem:righi-examples} are Righi's, as cited.
The $n=9$ chord-free types are stored as a binary file of
$153{,}885{,}479$ bytes (about $147$\,MiB): an $8$-byte magic header,
three little-endian $32$-bit integers (number of graphs $1{,}691{,}049$,
vertices $14$, faces $21$), then per graph $14$ adjacency bitmasks
($16$-bit) and $21$ faces as sorted vertex triples ($8$-bit), i.e.\
$91$ bytes per graph.  Its SHA-256 checksum is
\begin{center}
\small\texttt{9c1eb0a8c630e2ea5381cc321ddad80be05e2c33}\allowbreak
\texttt{eae9f301e46f08776edc396c}
\end{center}
(the checksum is of the file as generated in the run reported here;
regenerating with a different thread schedule permutes the graph
order and changes the checksum, while the set of types is the
same).  A converter to text edge lists is kept with the data; the
$n=8$ types are stored as text edge lists.  Typical reproduction
commands are
{\small
\begin{verbatim}
g++ -O3 -march=native -std=c++17 -fopenmp -o gen9 gen9.cpp
g++ -O3 -march=native -std=c++17 -fopenmp -o analyze9 analyze9.cpp
./gen9 disk 9 chordfree_n9.bin 4
./gen9 sphere 15 4
./analyze9 chordfree_n9.bin 4
\end{verbatim}}
The \texttt{-march=native} flag is not needed for correctness and
may be dropped on other machines; it does not affect the results.

\section{Homology of the commutation complex}
\label{app:homology}

The commutation complex $K$ of Section~\ref{sec:sign-commutation} has $1$-skeleton
$\Gamma$ with $120$ vertices and $480$ edges, and $210$ distinct
prescribed commutation squares as $2$-cells.  Its homology was
computed exactly over $\mathbb{Z}$ as follows.  Let $B_2$ be the
$480\times210$ boundary matrix of the squares.  The rank of $B_2$
is $180$ over $\mathbb{Q}$ and modulo every prime $p\le101$ tested.
Contracting a spanning tree of the connected graph $\Gamma$
($119$ edges) gives a complex with one vertex, $361$ loops, and the
$210$ squares attached along the projections of their boundaries;
its $H_1$ is $\mathbb{Z}^{361}$ modulo the image of the projected
boundary matrix, and its $H_2$ is the kernel of that matrix, since
there are no $3$-cells.  Restricting $B_2$ to the $361$
non-spanning-tree edges gives that projected matrix, a
$361\times210$ integer matrix whose Smith normal form, computed
with exact integer arithmetic (SymPy's exact Smith normal form;
recomputed with SymPy~1.12 under Python~3.12, giving the same
result), has $180$ unit diagonal entries ($\pm1$ in the computed
form, i.e.\ invariant factors $1$) and $30$ zeros.  The choice of
spanning tree, and the orientations of edges and squares, affect
the matrix but not its Smith normal form.  Hence $H_1$ is free of
rank $361-180=181$ with no torsion, and the square relations have a
$30$-dimensional space of dependencies:
\[
  H_1(K;\mathbb{Z})\cong\mathbb{Z}^{181},\qquad
  H_2(K;\mathbb{Z})\cong\mathbb{Z}^{30},
\]
with no torsion in either group.  This is an exact computation,
not a theoretical derivation; no closed-form description of these
groups is known.  The enumeration of $\Gamma$ and of the $210$
squares follows the definitions of Section~\ref{sec:sign-commutation} directly (full words,
the eight operations, and the prescribed commuting pairs), and the
rank computation was checked modulo every prime $p\le101$ as above,
but the Smith normal form has not been verified with a second,
independent implementation.  The generating code for $\Gamma$ and
the squares and the matrix $B_2$ in sparse form are included in
the deposit \cite{ueno2026data}.
The infinite order of the rotation loop $L_{w_0}$ in $H_1(K)$ is
proved theoretically in Section~\ref{sec:sign-commutation} and does not depend on this
computation.

\section{Notation}
\label{app:notation}

Indices of boundary positions are read modulo $5$.  A full boundary
word of \emph{type} $i$ has its repeated color in positions
$\{i,i+2\}$ and \emph{apex} $i+1$; a word of apex $j$ has type $j-1$
and repeated positions $\{j-1,j+1\}$
(Section~\ref{sec:preliminaries}).  Accordingly $q_i$ is indexed by
type, $t_j$ by singleton position, and $S_j$, $\bar S_j$,
$\mathrm{NE}_j$ by apex.  Symbols used only inside one proof or
subsection (for instance Tutte's $P$, $\Pi(Z)$, $\Theta$, $g$, $h$ in
Lemma~\ref{lem:tutte-translation}, and the operations $U,V,W,Z$ in
Section~\ref{subsec:commutation}) are defined where they occur and
are not listed here.

\begin{center}
\small
\begin{tabular}{@{}p{0.30\textwidth}p{0.62\textwidth}@{}}
\toprule
Symbol & Meaning\\
\midrule
$G$, $B=b_0\cdots b_4$, $n$ & disk graph (induced boundary or not, as
  stated); boundary cycle; number of interior vertices\\
$A=\{0,1,2,3\}$, $S_4$ & color set, identified with
  $\mathbb{F}_2^2$ when addition is needed; global color permutations
  ($S$ alone is a signature, $S_j$ a sealed count)\\
$C$, $X$, $w$ & a (nonempty) Kempe class; the $120$ full boundary
  words; a boundary word ($w(f)$ below is a weight)\\
$\Gamma$, $\widehat\Gamma$, $\eta$ & boundary-word graph ($120$
  vertices, $8$-regular); its $240$-state parity covering; parity
  coordinate\\
$H_B(C)$, $\mathrm{ev}_B$ & graph on $C$ with only the
  boundary-meeting Kempe edges; boundary restriction
  $H_B(C)\to\Gamma$\\
$\varphi$; $F,R,P',Q'$ & boundary rotation on words (period $20$);
  the four moves: $F,R$ inverse rotation steps and $P',Q'$ the
  complementary operations (Sections~\ref{sec:coverings}
  and~\ref{subsec:side-equality}; domains as stated there)\\
$\pi$, $Q$, $M$ & color permutation from five rotation steps; fiber
  over a fixed base word; normalized return $M=\pi^{-1}F^5$ on $Q$
  (depends on the base word; its cycle type does not)\\
$J_G(c)$, $J(c)$ & Tutte component count
  $\sum_{\{x,y\}}k(G_c[x,y])$\\
$\sigma_G(c)$, $\chi$, $s_m(w)$ & Penrose-type sign; antisymmetric
  color-pair sign \eqref{eq:chi} (not the FK-C $\alpha$); boundary
  sign product (Section~\ref{subsec:penrose-sign})\\
$K$, $L_w$, $\omega_p$ & commutation complex ($1$-skeleton $\Gamma$;
  not an $\mathcal{H}$-component $\mathcal{K}$); twenty-step rotation
  loop at $w$; cocycle weight of Theorem~\ref{thm:nonflatness}\\
$D_\ell$, $\widetilde F$, $\widetilde M$ & abstract $\ell$-sheeted
  covering models of $\Gamma$ and their lifted rotation and return
  (Section~\ref{subsec:finite-models}; $D_\ell$ is not the defect $D$)\\
$q_i$, $t_j$ & per-word fiber sizes in $C$: full word of type $i$
  (apex $i+1$); non-full word with singleton position $j$\\
$\alpha$, $\beta_i$, $\gamma_i$, $s$ & FK-C parameters:
  $q_i=\alpha+\beta_i$, $t_j=\alpha+\beta_{j+1}+\beta_{j+2}$;
  $\gamma_i=\beta_i+\alpha/2$; $s=\sum_i\gamma_i$ (not a signature
  sign)\\
$D$, $D_{\mathrm{neg}}$, $D_{\mathrm{pos}}$ & defect $2s-\alpha$;
  its negative- and positive-signature parts.  $D\ge0$ (or
  $\gamma=0$) is the GAP inequality, which is unproved\\
$N_{\mathrm{full}}$, $N_{\mathrm{nf}}$ & numbers of full / non-full
  colorings in $C$; $N_{\mathrm{full}}(S)$, $N_{\mathrm{nf}}(S)$ are
  instead numbers of compatible patterns for a signature $S$\\
\bottomrule
\end{tabular}
\end{center}

\begin{center}
\small
\begin{tabular}{@{}p{0.30\textwidth}p{0.62\textwidth}@{}}
\toprule
Symbol & Meaning\\
\midrule
$H$, $\mathrm{lab}(e)$, $\psi_i$, $\psi$ & dual graph of a
  near-triangulation (not $\mathcal{H}$ or $H_B(C)$); Tait label
  $c(u)+c(v)$ of an edge $e=uv$ (not $\varphi$); boundary differences
  $c(b_i)+c(b_{i+1})$ and the pattern they form\\
$S_k(c)$, $Y_S$ & signature of $c$ for excluded label $k$; signature
  weight $Y_{C,k,S}$ for the fixed class $C$ (independent of $k$)\\
$N_s$, $N_b$, $Y_A$, $P_a$, $P_b$ & signature type sums
  \eqref{eq:type-sums} for fixed $C$; in particular
  $Y_A=(F_2+2F_4)/6$\\
$A_{\mathrm{nf}}$, $B_{\mathrm{nf}}$ & $A$- / $B$-type minority
  incidences of non-full colorings (not the sets
  $\mathcal{A}_i,\mathcal{B}_i$)\\
$e(f)$; $\mathcal{F}_r$, $F_r$ & exit degree of a full coloring $f$;
  $\mathcal{F}_r$ is the \emph{set} of full colorings in $C$ with
  $e(f)=r\in\{0,2,4\}$ and $F_r=|\mathcal{F}_r|$ its \emph{number}\\
$w(f)$ & capacity weight: $1$ if $e(f)=2$, $4$ if $e(f)=4$, $0$ if
  $e(f)=0$ (not the exit degree $e(f)$)\\
$\mathcal{H}$ & subgraph of the Kempe graph induced by the full
  colorings (not the dual $H$, not $H_B(C)$)\\
$\mathrm{slack}$, $\mathrm{capAdj}_2$, $\mathrm{farCap}$ &
  $F_2+4F_4-2F_0$; $\sum w(g)$ over full $g$ within
  $\mathcal{H}$-distance $2$ of $\mathcal{F}_0$
  ($\mathrm{capAdj}_2\ge2F_0$ is conjectured only for
  non-persistent classes); the complementary sum at distance $\ge3$.  $\mathrm{capAdj}_2(\mathcal{K})$ is the
  analogous sum inside an $\mathcal{H}$-component $\mathcal{K}$\\
$S_j$, $\bar S_j$ & sealed colorings of apex $j$ in $C$:
  unnormalized count $S_j$, and $\bar S_j=S_j/24$\\
$U_i$, $V_i$; $\mathcal{A}_i$, $\mathcal{B}_i$ & side-$0$ / side-$1$
  $e=2$ colorings of apex $i$; the sets of apex-$i$ full colorings
  with $\{a,b\}$, respectively $\{a,d\}$, connected\\
$\sigma_i$, $\tau_i$ & involutions $P'\circ F$ and $R\circ Q'$ on
  $\mathcal{A}_i$ (equal, fixed-point-free; $\sigma_i$ is not
  $\sigma_G$)\\
$m(v)$, $N_k^0$, $N_k^1$ & sealed-stub count of an $e=2$ coloring
  $v$; numbers of side-$0$ / side-$1$ colorings with $m=k$\\
$\mathrm{NE}_j$, $\mathrm{tp4}_j$ & normalized (divided by $24$)
  near capacity at apex $j$; normalized type-preserving $e=4$ stub
  count at apex $j$\\
$\mathrm{NEtri}_i$, $\mathrm{NEpm1}_i$, $\mathrm{tp4Tri}_i$ &
  $\mathrm{NE}_i+\mathrm{NE}_{i+2}+\mathrm{NE}_{i-2}$;
  $\mathrm{NE}_{i+1}+\mathrm{NE}_{i-1}$;
  $\mathrm{tp4}_i+\mathrm{tp4}_{i+2}+\mathrm{tp4}_{i-2}$\\
$f_j,g_j,r_j,h_j$ & normalized sealed-stub counts of
  Section~\ref{subsec:partial-results} ($\tilde f_j,\tilde r_j$ in
  Proposition~\ref{prop:stub-distribution} are unnormalized)\\
$q_i^{\mathrm{tot}},t_j^{\mathrm{tot}}$; $D_m(E)$ & total boundary
  state fiber sizes (summed over classes); generalized defect of an
  abstract boundary state $E$ on an $m$-gon ($D_5(E)=60D$ when
  fiber-constant; $D_m$ is not $D$ for $m\ne5$)\\
$B_5$, $D_5$, $B_2$ & coloring count cone of
  \cite{dvorak-lidicky2022}; dihedral group of the boundary;
  square boundary matrix of Appendix~\ref{app:homology} (none is the
  boundary $B$ or the defect $D$)\\
\bottomrule
\end{tabular}
\end{center}
\end{document}